\documentclass[11pt]{article}
\usepackage[a4paper,margin=26mm]{geometry}
\usepackage{amsmath,amssymb,amsthm,mathtools,microtype,needspace}
\usepackage[T1]{fontenc}
\usepackage{lmodern}
\usepackage[hidelinks]{hyperref}
\hypersetup{pdftitle={Pathwise nonuniqueness among nonnegative solutions to the density SPDE of super-Brownian motion},
  pdfauthor={Pei-Sen Li and Zhenyao Sun}, pdfsubject={Research manuscript},
  pdfkeywords={Konno--Shiga equation, stochastic heat equation, pathwise nonuniqueness, super-Brownian motion, white noise}}
\numberwithin{equation}{section}
\newtheorem{theorem}{Theorem}[section]
\newtheorem{definition}[theorem]{Definition}
\newtheorem{lemma}[theorem]{Lemma}
\newtheorem{proposition}[theorem]{Proposition}
\theoremstyle{remark}
\newtheorem{remark}[theorem]{Remark}
\theoremstyle{plain}
\newcommand{\E}{\mathbb E}
\newcommand{\R}{\mathbb R}
\newcommand{\F}{\mathcal F}
\newcommand{\PP}{\mathbb P}
\newcommand{\Q}{\mathbb Q}
\newcommand{\ind}{\mathbf 1}
\newcommand{\e}{\mathrm e}
\renewcommand{\d}{\mathop{}\!\mathrm d}
\newcommand{\tem}{C_{\rm tem}}
\newcommand{\pair}[2]{\langle #1,#2\rangle}
\newcommand{\norm}[1]{\lVert #1\rVert}
\newcommand{\step}[1]{\par\smallskip\noindent\emph{Step #1.}\enspace}
\title{Pathwise nonuniqueness among nonnegative solutions\\
to the density SPDE of super-Brownian motion}
\author{Pei-Sen Li\thanks{\raggedright E-mail: \href{mailto:peisenli@bit.edu.cn}{\nolinkurl{peisenli@bit.edu.cn}}.}
\and Zhenyao Sun\thanks{\raggedright E-mail: \href{mailto:zhenyao.sun@gmail.com}{\nolinkurl{zhenyao.sun@gmail.com}}.}}
\date{\vspace{-0.6em}\normalsize School of Mathematics and Statistics,
Beijing Institute of Technology, Beijing, China}
\begin{document}
\makeatletter
\let\standardfnsymbol\@fnsymbol
\renewcommand{\@fnsymbol}[1]{%
  \ifcase#1\or\textdagger\or\textdaggerdbl\or\textasteriskcentered
  \else\standardfnsymbol{#1}\fi}
\maketitle
\let\@fnsymbol\standardfnsymbol
\makeatother

\begin{abstract}
We consider nonnegative solutions to the stochastic partial
differential equation $\partial_t u=\frac12\partial_{xx}u+\sqrt{u}\,\dot W$,
which governs the density of one-dimensional super-Brownian motion, where
$\dot W$ is a space-time white noise. Although Laplace duality ensures
uniqueness in law among nonnegative solutions, we prove that pathwise
uniqueness fails for some tent-shaped initial condition.
The proof couples two regularized approximations driven by the same
white noise. On selected short time intervals, we add small
symmetric local drifts with independent random signs to separate the two
copies while preserving the law of each. As the length of these intervals
tends to zero, the added drift terms vanish, leaving two solutions of the
original equation driven by the same white noise. Yet the
expected space-time integral of the squared difference between the two
limiting solutions is strictly positive.
\end{abstract}

\section{Introduction}\label{sec:intro}

\subsection{Background and main results}\label{sec:background}

We consider the one-dimensional stochastic heat equation
\begin{equation}\label{eq:spde}
 \partial_t u_t(x)=\tfrac12\partial_{xx}u_t(x)+\sqrt{u_t(x)}\,\dot W(t,x),
 \qquad t>0,\quad x\in\R,
\end{equation}
where $\dot W$ is space-time Gaussian white noise and the initial
function $u_0$ is nonnegative. Konno and Shiga
\cite[Theorem~1.4]{KS} and Reimers \cite{Reimers} showed that the
density of a one-dimensional super-Brownian motion (the
high-density scaling limit of critical branching Brownian motion; see
\cite{Dawson1993,Etheridge2000,Perkins2002}) is a nonnegative solution
of \eqref{eq:spde}. Uniqueness in law for \eqref{eq:spde}
among nonnegative solutions is classical and follows from Laplace
duality \cite{KS,Perkins2002}.

By contrast, pathwise uniqueness is typically much more
delicate. For one-dimensional SDEs and for stochastic heat equations
driven by suitably colored noise, pathwise uniqueness holds
for $1/2$-H\"older diffusion coefficients (Yamada and Watanabe
\cite{YW}; Mytnik, Perkins and Sturm \cite[Theorem~1.6]{MPS};
see also Rippl and Sturm \cite{RS} for singular colored noises). By
analogy, it had long been hoped that the same would hold for
the square-root coefficient in \eqref{eq:spde}.

Several closely related problems are now well understood. When solutions
may take both signs in
$\partial_t u=\tfrac12\partial_{xx}u+|u|^\gamma\dot W$
($0<\gamma\le1$), pathwise uniqueness holds for $\gamma>3/4$ (Mytnik and
Perkins \cite[Theorem~1.2]{MP}) and at the critical exponent
$\gamma=3/4$ (Li, Xiong and Yang \cite[Theorem~1.2]{LXY}), whereas
Mueller, Mytnik and Perkins \cite[Theorem~1.1]{MMP} proved pathwise
nonuniqueness for $0<\gamma<3/4$ (including $\gamma=1/2$) by
constructing a nontrivial signed solution with zero initial data.
Within the nonnegative class, pathwise nonuniqueness was
previously known with an external immigration term $\psi\in C_c(\R)$
($\psi\ge0$, $\psi\not\equiv0$): for
$\partial_t u=\tfrac12\partial_{xx}u+\psi+u^p\dot W$ starting from
$u_0=0$, Burdzy, Mueller and Perkins \cite[Theorem~2]{BMP} proved
pathwise nonuniqueness for $0<p<1/2$ (with $\psi$ smooth), and Chen
\cite[Theorem~1]{Chen} established it at $p=1/2$. In another
direction, Xiong \cite[Theorem~1.3]{Xiong} established pathwise
uniqueness for a related SPDE governing the distribution function of
one-dimensional super-Brownian motion. For the density equation
\eqref{eq:spde} itself, however, the following question remained
open, as noted in several monographs and lecture notes (Dawson
\cite[p.~144]{Dawson1993}, Perkins \cite[p.~217]{Perkins2002}, Xiong
\cite[p.~21]{XiongBook}, and Li \cite[p.~201]{Li2022}):

\smallskip\noindent
\emph{Does pathwise uniqueness hold among nonnegative solutions of
\eqref{eq:spde}?}
\par\smallskip

In this paper, we answer this question in the negative: pathwise
uniqueness fails among nonnegative solutions of \eqref{eq:spde}.
To state the main result precisely, set
\[
 |v|_\lambda\coloneqq\sup_{x\in\R}\e^{-\lambda|x|}|v(x)|,\qquad
 \tem\coloneqq\bigl\{v\in C(\R):|v|_\lambda<\infty\text{ for every }\lambda>0\bigr\},
\]
and equip $\tem$ with the topology induced by these seminorms. All
filtered probability spaces $(\Omega,\F,(\F_t)_{t\ge0},\PP)$ considered
below satisfy the usual conditions. For a space-time Gaussian white
noise $W$ with intensity $\d t\,\d x$ on such a space, we require that
its restriction to $[0,t]\times\R$ is $\F_t$-measurable and its
increments after time $t$ are independent of $\F_t$. For
$1\le p\le\infty$, we write $\norm{\cdot}_p$ for the $L^p(\R,\d x)$ norm
and $\pair{u}{v}\coloneqq\int_\R u(x)v(x)\,\d x$ whenever
$uv\in L^1(\R,\d x)$. For a measure $\mu$ and a $\mu$-integrable test
function $\phi$, we write $\pair{\mu}{\phi}\coloneqq\int\phi\,\d\mu$.
For a Borel set $I\subset\R$, we write $v(I)\coloneqq\int_I v(x)\,\d x$
when the integral exists. The total mass of a nonnegative integrable
density $v$ is $\norm{v}_1=\pair{v}{1}$, and that of a finite nonnegative
measure $\mu$ on $\R$ is $\mu(\R)$.

\begin{definition}[Solutions and pathwise uniqueness]\label{def:solution}
Let $u_0\in C_c(\R)$ be deterministic and nonnegative. A \emph{solution}
of \eqref{eq:spde} with initial function $u_0$ is a nonnegative
predictable random field $u=(u_t(x))_{t\ge0,\,x\in\R}$ on some filtered
probability space carrying a space-time Gaussian white noise $W$, such
that $(t\mapsto u_t)\in C(\R_+;\tem)$ almost surely and, for each
$\phi\in C_c^\infty(\R)$, the following identity holds almost surely for
all $t\ge0$:
\begin{equation}\label{eq:weak}
 \pair{u_t}{\phi}
 =\pair{u_0}{\phi}+\tfrac12\int_0^t\pair{u_s}{\phi''}\,\d s
  +\int_0^t\!\int_\R\phi(x)\sqrt{u_s(x)}\,W(\d s,\d x).
\end{equation}
We say that \emph{pathwise uniqueness} holds if any two solutions on the
same filtered probability space, driven by the same white noise and with
the same initial function, are indistinguishable.
\end{definition}

\begin{theorem}\label{thm:main}
Let $u_0(x)=(1-|x|)^+$ for $x\in\R$. There exist a filtered
probability space carrying a space-time Gaussian white noise $W$ and
two solutions $u^1,u^2$ of \eqref{eq:spde} with initial function $u_0$,
driven by $W$, satisfying $\E\sup_{s\le T}|u^j_s|_\lambda^p<\infty$ for all
$T,\lambda>0$, $1\le p<\infty$ and $j=1,2$, such that
\begin{equation}\label{eq:main}
 \E\int_1^3\!\int_{-3}^3 |u^1_t(x)-u^2_t(x)|^2\,\d x\,\d t>0 .
\end{equation}
In particular, pathwise uniqueness fails for \eqref{eq:spde} with
this initial function.
\end{theorem}

\subsection{Proof strategy}\label{sec:strategy}

We replace the non-Lipschitz coefficient $\sqrt z$ by the Lipschitz
approximation $\sigma_\eta(z)\coloneqq\sqrt{z^++\eta}-\sqrt\eta$
($\eta>0$) and consider
\begin{equation}\label{eq:intro-reg}
 \partial_t U^\eta=\tfrac12\partial_{xx}U^\eta+\sigma_\eta(U^\eta)\dot W,
 \qquad U^\eta_0=u_0 .
\end{equation}
Because \eqref{eq:intro-reg} is pathwise unique
(Lemma~\ref{lem:comparison}\ref{item:regular-existence}), two copies of
$U^\eta$ driven by the same $W$ coincide. To separate the copies, we add
random drifts that preserve their marginal laws. For $\varepsilon=2^{-N}$
with $N\to\infty$, we choose $\eta_\varepsilon\downarrow0$ and construct
nonnegative processes $X^{1,\varepsilon}$ and $X^{2,\varepsilon}$
satisfying
\begin{equation}\label{eq:approx-pair}
 \partial_t X^{j,\varepsilon}=\tfrac12\partial_{xx}X^{j,\varepsilon}
     +\sigma_{\eta_\varepsilon}(X^{j,\varepsilon})\dot W+F^{j,\varepsilon},
 \qquad X^{j,\varepsilon}_0=u_0,\quad j=1,2,
\end{equation}
where the auxiliary drift terms $F^{1,\varepsilon}$ and $F^{2,\varepsilon}$
are chosen to satisfy two competing requirements as $\varepsilon\downarrow0$:
\begin{enumerate}
\item[(i)] the pair $(X^{1,\varepsilon},X^{2,\varepsilon})$ converges
subsequentially in law to two solutions $u^1,u^2$ of \eqref{eq:spde}
driven by the \emph{same} white noise~$W$;
\item[(ii)] for a constant $c>0$ independent of $\varepsilon$, the two
approximations remain uniformly separated:
\begin{equation}\label{eq:intro-sep}
 \E\int_1^3\!\int_{-3}^3\bigl|X_t^{1,\varepsilon}(x)-X_t^{2,\varepsilon}(x)\bigr|^2\,\d x\,\d t
 \ge c>0 .
\end{equation}
\end{enumerate}
Once (i) and (ii) hold, Theorem~\ref{thm:main} follows by passing to a
subsequential limit.

We now briefly describe the construction of the nonnegative processes
$X^{1,\varepsilon}$ and $X^{2,\varepsilon}$. Let $\mathcal U$ be a
sequence of i.i.d.\ uniform random variables on $[0,1]$, independent
of~$W$. For each $1\le i\le(4\varepsilon)^{-1}$ and $j\in\{1,2\}$, let
$\mathcal A_i^j$ denote the selection event at time
$s_i\coloneqq1+4(i-1)\varepsilon$, according to the selection rule in
Proposition~\ref{prop:select} using the shared randomness $\mathcal U$.
Let $(e_i^1)_i$ and $(e_i^2)_i$ be independent sequences of i.i.d.\ fair
signs ($\pm1$), independent of $(W,\mathcal U)$. We set
\[
 F_t^{j,\varepsilon}\coloneqq
 \sum_{i=1}^{(4\varepsilon)^{-1}}
 \ind_{\mathcal A_i^j}\ind_{[s_i,s_i+\varepsilon]}(t)
 b_t^{e_i^j}\sigma_{\eta_\varepsilon}(X_t^{j,\varepsilon}).
\]
Here $b^{+1}\ge0$ and $b^{-1}\le0$ are random drift fields whose
construction is described below (see \eqref{eq:noise}).

On $\mathcal A_i^j$, absorbing $F^{j,\varepsilon}$ into the driving noise
gives
\[
 \sigma_{\eta_\varepsilon}(X^{j,\varepsilon})\dot W
 +\underbrace{b^{e_i^j}\sigma_{\eta_\varepsilon}(X^{j,\varepsilon})}_{F^{j,\varepsilon}}
 =\sigma_{\eta_\varepsilon}(X^{j,\varepsilon})\bigl(\dot W+b^{e_i^j}\bigr).
\]
By Girsanov's theorem, we choose $b^{+1}$ and $b^{-1}$ so that,
conditionally on the history before~$s_i$, $\dot W+b^{e_i^j}$ has the law
of a space-time white noise on $[s_i,s_i+\varepsilon]$. Opposite coin
flips ($e_i^1=+1$ versus $e_i^2=-1$) push $X^{1,\varepsilon}$ and
$X^{2,\varepsilon}$ apart, while at the same time:
\begin{enumerate}
\item[(a)] each copy $X^{j,\varepsilon}$ has the exact path law of
$U^{\eta_\varepsilon}$ (Lemma~\ref{lem:law});
\item[(b)] the contribution of $F^{j,\varepsilon}$ to the weak
formulation tends to zero as $\varepsilon\downarrow0$
(Lemma~\ref{lem:vanish}): for each $\phi\in C_c^\infty(\R)$,
\begin{equation}\label{eq:intro-drift}
 \E\sup_{t\ge0}\left|\int_0^t\pair{F_s^{j,\varepsilon}}{\phi}\,\d s\right|^2
 =O(\varepsilon)\longrightarrow0 .
\end{equation}
\end{enumerate}
Since $X^{1,\varepsilon}$ and $X^{2,\varepsilon}$ share $W$ in
\eqref{eq:approx-pair} and $\sigma_{\eta_\varepsilon}\to\sqrt{\,\cdot\,}$,
properties~(a) and~(b) allow us to pass to a joint subsequential limit
$(u^1,u^2,W)$ solving \eqref{eq:spde} (Lemma~\ref{lem:limit}),
establishing~(i).

We now explain how (ii) is established. Since the two processes share $W$
and $\mathcal U$, their difference arises solely from their independent
sign sequences. For each~$i$, let $X^{i,\pm}$ be obtained from
$X^{1,\varepsilon}$ by replacing $e_i^1$ with $\pm1$, and define
\[
 \Delta_i\coloneqq
 \E\bigl[X^{i,+}-X^{i,-}\mid W,\mathcal U,e_1^1,\ldots,e_{i-1}^1\bigr].
\]
By the orthogonality of Doob martingale differences
(Proposition~\ref{prop:separation}),
\[
 \E\norm{X^{1,\varepsilon}-X^{2,\varepsilon}}_{L^2([1,3]\times[-3,3])}^2
 =\tfrac12\sum_i\E\norm{\Delta_i}_{L^2([1,3]\times[-3,3])}^2.
\]
The above decomposition reduces the problem to two estimates.

First, using the Laplace duality of super-Brownian motion and spectral
estimates for a killed Ornstein--Uhlenbeck operator
(Section~\ref{sec:select}), we show that sufficiently many perturbation
windows are retained:
\[
 \varepsilon\sum_i\PP(\mathcal A_i^1)\ge c_1
\]
for some $c_1>0$ independent of $\varepsilon$.

Second, using an entropy estimate for the mass difference under a
size-biased measure (Sections~\ref{sec:growth}\mbox{--}\ref{sec:proof}),
we show that the effect of a single sign flip persists despite subsequent
perturbations:
\[
 \E\norm{\Delta_i}_{L^2([1,3]\times[-3,3])}^2
 \ge c'\,\varepsilon\,\PP(\mathcal A_i^1)
\]
for some $c'>0$ independent of $\varepsilon$ and~$i$.

Summing over $i$ yields \eqref{eq:intro-sep} with $c=c_1c'/2$,
completing the proof of Theorem~\ref{thm:main}.

\subsection{Relation to previous work}\label{sec:related}

The construction of nonunique solutions to stochastic heat equations
depends crucially on the class of solutions under consideration. In the
signed setting, Mueller, Mytnik and Perkins \cite{MMP} construct a
nontrivial solution starting from zero, thereby establishing not only
pathwise nonuniqueness but also nonuniqueness in law. This approach is
not available for the density equation \eqref{eq:spde}, for which
uniqueness in law holds among nonnegative solutions and the zero initial
condition admits only the trivial solution.

More closely related to the present work are the constructions of Burdzy,
Mueller and Perkins \cite{BMP} and Chen \cite{Chen} for nonnegative
solutions with immigration. In particular, Chen establishes pathwise
nonuniqueness in the square-root case by splitting the immigration into
interlaced immigrant processes and coupling them through a continuous
decomposition of the driving noise. In the absence of immigration,
however, one must generate separation using the mass already present in
the system. Our construction achieves this through randomly signed local
drifts that preserve the marginal laws of the approximating processes.
The problem is then to identify suitable regions in which to introduce
these perturbations and to ensure that their effects persist under the
subsequent evolution.

This leads naturally to the study of super-Brownian motion near its zero
set. Mueller, Mytnik and Perkins \cite{Boundary} identified a close
connection between the small positive values of its density and the
principal eigenvalue $-\ell$ of a killed Ornstein--Uhlenbeck operator,
where $\ell\in(1/2,1)$. This spectral exponent also appears in the theory
of boundary local time and determines the Hausdorff dimension $2-2\ell$
of the zero-set boundary at each fixed time $t>0$, on the event of
survival at time~$t$ \cite{Hughes,HP}. In the present work, the same
principal eigenvalue $-\ell$ is used to locate sufficiently many
low-density regions in space-time while controlling the clustering of the
selected perturbations. The resulting selection rule provides the link
between the fine structure of super-Brownian motion and our construction
of pathwise nonunique solutions.

Our result concerns pathwise uniqueness rather than uniqueness in law.
For further results on uniqueness in law for nonnegative stochastic heat
equations, we refer the reader to the recent breakthrough by Mytnik and
Weinberger \cite{MW} and the references therein.

\subsection{Organization of the rest of the paper}\label{sec:org}

The rest of the paper is organized as follows.
Section~\ref{sec:regularized} establishes the basic properties of the
regularized equations and identifies their limit via Laplace duality.
Section~\ref{sec:select} constructs the selection rule for the
perturbation intervals. Section~\ref{sec:growth} develops the
law-preserving coupling and establishes the multiscale growth estimate
for the mass difference. Section~\ref{sec:proof} proves that the
separation persists under subsequent perturbations and passes to the
common-noise limit, completing the proof of Theorem~\ref{thm:main}.

\section{Regularized equations and Laplace duality}\label{sec:regularized}

Throughout the rest of the paper, we fix the initial function
$u_0(x)=(1-|x|)^+$ from Theorem~\ref{thm:main}. Let $(P_t)_{t\ge0}$
denote the heat semigroup on $\R$ for $\tfrac12\partial_{xx}$, with
$P_0v\coloneqq v$ and $P_tv\coloneqq p_t*v$ for $t>0$, where
$p_t(x)\coloneqq(2\pi t)^{-1/2}\e^{-x^2/(2t)}$.
Spatial integrals without explicit limits are taken over
$\R$. By \cite[Theorem~2.1]{Shiga}, the
weak formulation \eqref{eq:weak} of \eqref{eq:spde} is equivalent to the
mild equation
\[
 u_t(x)=(P_tu_0)(x)
  +\int_0^t\!\int p_{t-s}(x-y)\sqrt{u_s(y)}\,W(\d s,\d y),
\]
holding almost surely for every $t\ge0$ and $x\in\R$.

For $\eta>0$, a bounded predictable field $\mathfrak b$, and a
predictable source $S$, consider the regularized stochastic heat
equation
\begin{equation}\label{eq:regularized}
 \partial_t X=\tfrac12\partial_{xx}X+\sigma_\eta(X)\dot W
              +\mathfrak b\sigma_\eta(X)+S,\qquad X_0=v .
\end{equation}
Here $v\in C_b(\R)\cap L^1(\R)$ is deterministic, and $S$ has bounded
space-time support and uniformly bounded pointwise moments of every
finite order (these bounds may depend on $\eta$). In mild
form, \eqref{eq:regularized} reads
\[
 \begin{aligned}
 X_t(x)&=(P_tv)(x)
  +\int_0^t\!\int p_{t-s}(x-y)
   \bigl(\mathfrak b_s(y)\sigma_\eta(X_s(y))+S_s(y)\bigr)\,\d y\,\d s\\
 &\quad+\int_0^t\!\int p_{t-s}(x-y)\sigma_\eta(X_s(y))\,W(\d s,\d y).
 \end{aligned}
\]
Recall that $\sigma_\eta(z)=\sqrt{z^++\eta}-\sqrt\eta$. For all
$z,w\ge0$, we have the elementary identities and bounds
\begin{equation}\label{eq:sigma}
 \sigma_\eta(z)^2=z-2\sqrt\eta\,\sigma_\eta(z),\qquad
 |\sigma_\eta(z)-\sigma_\eta(w)|^2\le |z-w|.
\end{equation}

Throughout the estimates below, letters
$c,C$ denote positive finite constants whose values may change from line
to line; constants in uniform estimates may depend on $u_0$.

\Needspace{5\baselineskip}
\begin{lemma}\label{lem:comparison}
For the regularized equation \eqref{eq:regularized}, the following assertions hold.
\begin{enumerate}
\renewcommand{\theenumi}{(\roman{enumi})}
\renewcommand{\labelenumi}{\theenumi}
\item\label{item:regular-existence}
There is a unique continuous predictable
mild solution with bounded pointwise moments of every finite order on
finite time intervals and $\E\int_0^T\norm{X_t}_2^2\,\d t<\infty$ for
every finite $T$.
\item\label{item:regular-order}
For the same $\mathfrak b$ and $W$, if $v^1\ge v^2$
and $S^1\ge S^2$, then almost surely $X_t^1(x)\ge X_t^2(x)$ for all
$t\ge0$ and $x\in\R$.
\item\label{item:regular-integrability}
If $\mathfrak b=S=0$ and $v\ge0$, then
$X_t\in C_b(\R)\cap L^1(\R)$ almost surely at each fixed $t>0$.
\end{enumerate}
\end{lemma}

\begin{proof}
\ref{item:regular-existence}\enspace
Fix $T>0$ and define the weighted $L^2$ norm
$\norm X_a^2\coloneqq\E\int_0^T\e^{-at}\norm{X_t}_2^2\,\d t$ for $a>0$.
Let $\Phi(X)$ denote the right-hand side of the mild equation. Since
$v\in L^2(\R)$, $\sigma_\eta(0)=0$, and $S$ has compact support with
bounded second moments, we have $\norm{\Phi(0)}_a<\infty$. Moreover,
because $\sigma_\eta$ is globally Lipschitz and $\mathfrak b$ is
bounded, with $D_s\coloneqq X_s-Y_s$,
Minkowski's integral inequality, the $L^2$-contractivity of $P_{t-s}$,
and Young's convolution inequality on $\R_+$ (with
$\int_0^\infty\e^{-ar/2}\,\d r=2/a$) bound the drift contribution via
\[
 \E\int_0^T\e^{-at}\left(\int_0^t\norm{D_s}_2\,\d s\right)^2\d t
 =\E\int_0^T\left(\int_0^t\e^{-a(t-s)/2}\e^{-as/2}\norm{D_s}_2\,\d s\right)^2\d t
 \le \frac{4}{a^2}\norm{X-Y}_a^2 .
\]
For the stochastic convolution, the white-noise isometry and
$\int p_r(x-y)^2\,\d x=(4\pi r)^{-1/2}$ together with Tonelli's theorem
give a prefactor proportional to $\int_0^\infty\e^{-ar}r^{-1/2}\,\d r$.
Combining the two bounds yields
\[
 \norm{\Phi(X)-\Phi(Y)}_a^2
 \le C_{\eta,\mathfrak b}\left(a^{-2}+\int_0^\infty\e^{-ar}r^{-1/2}\,\d r\right)
       \norm{X-Y}_a^2 .
\]
For $a$ sufficiently large, the prefactor is strictly less than one, so
Picard iteration gives a unique predictable mild solution. By the
Burkholder--Davis--Gundy inequality, the same contraction holds in
$\sup_{t\le T,\,x\in\R}\e^{-at}\norm{X_t(x)}_{L^p(\PP)}^2$ for every
$p\ge2$, yielding $\sup_{t\le T,\,x\in\R}\E|X_t(x)|^p<\infty$.

To verify joint continuity, recall the standard squared heat-kernel
difference bounds, valid for all $r,h>0$ and $x,y\in\R$:
\begin{equation}\label{eq:kernel-diff}
 \begin{aligned}
 \int\bigl(p_r(x-z)-p_r(y-z)\bigr)^2\,\d z
 &\le C\min\bigl(r^{-1/2},|x-y|^2r^{-3/2}\bigr),\\
 \int\bigl(p_{r+h}(z)-p_r(z)\bigr)^2\,\d z
 &\le C\min\bigl(r^{-1/2},h^2r^{-5/2}\bigr).
 \end{aligned}
\end{equation}
Denoting the stochastic convolution in the mild equation by $I_t(x)$,
applying the Burkholder--Davis--Gundy inequality together with
\eqref{eq:kernel-diff} and the pointwise $L^p$ bounds gives, for every
$p\ge2$ and $s,t\in[0,T]$,
\[
 \norm{I_t(x)-I_s(y)}_{L^p(\PP)}
 \le C_{p,T,\eta}\bigl(|x-y|^{1/2}+|t-s|^{1/4}\bigr).
\]
Since $v\in C_b(\R)$, $(t,x)\mapsto(P_tv)(x)$ is continuous on
$[0,T]\times\R$, and the $L^1$ heat-kernel increment bounds give
temporal and spatial $L^p(\PP)$ increments of orders $|t-s|^{1/4}$ and
$|x-y|^{1/2}$ for the drift convolution as well. Kolmogorov's continuity
criterion on compact rectangles therefore yields a jointly continuous
modification. Furthermore, Picard iteration with predictable simple
approximations shows that $X_t$ is measurable with respect to $v$ and
the restriction of $(W,\mathfrak b,S)$ to $[0,t]\times\R$.

\par\smallskip\noindent\ref{item:regular-order}\enspace
Set $D\coloneqq X^1-X^2$ and define the bounded predictable multiplier
\[
 \beta\coloneqq
 \begin{cases}
  \bigl(\sigma_\eta(X^1)-\sigma_\eta(X^2)\bigr)/D,&D\ne0,\\
  0,&D=0.
 \end{cases}
\]
Choose $\alpha\ge\norm{\mathfrak b\beta}_\infty$ and put
$Z_t\coloneqq\e^{\alpha t}D_t$, which solves
\[
 \partial_t Z=\tfrac12\partial_{xx}Z+\beta Z\dot W
          +(\alpha+\mathfrak b\beta)Z+\e^{\alpha t}(S^1-S^2),
 \qquad Z_0=v^1-v^2 .
\]
Starting from $Z^0\coloneqq0$, define $Z^{n+1}$ inductively by Picard
iteration from~$0$ for the linear equation obtained by replacing $Z$ in
the drift $(\alpha+\mathfrak b\beta)Z$ with $Z^n$. By the contraction
argument in~\ref{item:regular-existence}, with $a>0$ sufficiently large, the same Picard
sequence converges both in $\norm{\cdot}_a$ and in the weighted
pointwise $L^2(\PP)$ norm
$\sup_{t\le T,\,x\in\R}\e^{-at}\E|\cdot|^2$, so inductively
$\E\int_0^T\norm{Z_t^{n+1}}_2^2\,\d t<\infty$ and
$\sup_{t\le T,\,x\in\R}\E|Z_t^{n+1}(x)|^2<\infty$. With
$\rho(x)\coloneqq\exp(-\sqrt{1+x^2})\le1$, since $\int\rho\,\d x<\infty$
it follows that $\sup_{t\le T}\E\int|Z_t^{n+1}(x)|^2\rho(x)\,\d x<\infty$.
Moreover, whenever $Z^n\ge0$ almost everywhere, $v^1-v^2$ and
$(\alpha+\mathfrak b\beta)Z^n+\e^{\alpha t}(S^1-S^2)$ are nonnegative
and square-integrable against $\rho$. Hence $Z^{n+1}$ lies in the
uniqueness class of \cite[Proposition~2.1(i)]{LXY}, which together with
Fubini's theorem inductively yields $Z^{n+1}\ge0$ almost everywhere. Writing
$\Delta^{n+1}\coloneqq Z^{n+1}-Z^n$, the white-noise isometry and
$L^2$-contractivity of $P_r$ yield
\[
 \norm{\Delta^{n+1}}_a
 \le C_\beta\left(\int_0^\infty\e^{-ar}r^{-1/2}\,\d r\right)^{1/2}
     \norm{\Delta^{n+1}}_a
     +C_{\alpha,\mathfrak b,\beta}\,a^{-1}\norm{\Delta^n}_a .
\]
Choosing $a$ large enough that the first prefactor is at most $1/4$ and
$C_{\alpha,\mathfrak b,\beta}\,a^{-1}\le1/4$, we obtain
$\norm{\Delta^{n+1}}_a\le\tfrac12\norm{\Delta^n}_a$. Hence $Z^n$
converges in $\norm{\cdot}_a$ to a limit satisfying the mild equation
for $Z$, so $\norm{Z^n-Z}_a\to0$ by uniqueness. Closedness of the
nonnegative cone and joint continuity then imply $X^1_t(x)\ge X^2_t(x)$
for all $t\ge0$ and $x\in\R$ almost surely.

\par\smallskip\noindent\ref{item:regular-integrability}\enspace
When $\mathfrak b=S=0$ and $v\ge0$, comparison with
the zero solution gives $X\ge0$, whence $\E X_t=P_tv$
and $\E\norm{X_t}_1=\norm{v}_1<\infty$; in particular, $X_t\in L^1(\R)$ almost surely.
For $p>4$, put $H_t(x)\coloneqq\norm{X_t(x)}_{L^p(\PP)}^2$. Using
$\sigma_\eta(0)=0$, the Lipschitz bound on $\sigma_\eta$,
$(P_tv)^2\le\norm v_\infty P_tv$, $p_r^2\le (2\pi r)^{-1/2}p_r$, and the
Burkholder--Davis--Gundy and Minkowski inequalities
(in $L^p(\PP)$ and $L^{p/2}(\PP)$, respectively), we obtain
\[
 H_t\le 2\norm v_\infty P_tv
 +C_{p,\eta}\int_0^t(t-s)^{-1/2}P_{t-s}H_s\,\d s .
\]
By the semigroup property $P_{t-s}P_s=P_t$ and the Beta
integral $\int_0^t(t-s)^{-1/2}s^{(n-1)/2}\,\d s
=t^{n/2}\Gamma(1/2)\Gamma((n+1)/2)/\Gamma(1+n/2)$, the $n$th iterate of
this integral operator on $P_sv$ carries the prefactor
$(C_{p,\eta}\Gamma(1/2))^n t^{n/2}/\Gamma(1+n/2)$, which is summable in
$n$ on $[0,T]$ (and the $n$th remainder vanishes as
$n\to\infty$ because $H_s$ is uniformly bounded on $[0,T]\times\R$ by
\ref{item:regular-existence}), yielding $H_t\le C_{T,p,\eta,v}P_tv$.

Fix $t>0$ and set $a_n\coloneqq\sup_{x\in[n,n+1]}(P_tv)(x)$ for
$n\in\mathbb Z$. Since $\sum_{n\in\mathbb Z}\sup_{x\in[n,n+1]}p_t(x-y)$
is bounded uniformly in $y$, Tonelli's theorem gives
$\sum_{n\in\mathbb Z}a_n\le C_t\norm v_1<\infty$.
For $x,y\in[n,n+1]$, the bound $H_t\le C_{T,p,\eta,v}P_tv$
gives $\E|X_t(x)-X_t(y)|^p\le C a_n^{p/2}$, while the spatial increment
bound from \ref{item:regular-existence} (together with
$\norm{(P_tv)'}_\infty\le C_t\norm v_\infty$) gives
$\E|X_t(x)-X_t(y)|^p\le C_t|x-y|^{p/2}$. Taking the geometric mean of
these two bounds yields
\[
 \E|X_t(x)-X_t(y)|^p\le C_t a_n^{p/4}|x-y|^{p/4},
 \qquad x,y\in[n,n+1].
\]
Since $p>4$ (so $p/4>1$), Kolmogorov's continuity estimate
bounds $\E\sup_{x\in[n,n+1]}|X_t(x)|^p$ by $C_t(a_n^{p/2}+a_n^{p/4})$,
which is summable over $n\in\mathbb Z$ because
$\sum_{n\in\mathbb Z}a_n<\infty$ implies $a_n\to0$. Thus
$X_t\in C_b(\R)$ almost surely.
\end{proof}

\begin{remark}[Restarting with random initial profiles]\label{rem:restart}
In Sections~\ref{sec:growth} and~\ref{sec:proof}, we repeatedly apply
Lemma~\ref{lem:comparison} on $[t_0,\infty)$ starting from a
deterministic restart time $t_0\ge0$ (specifically, a grid time $s_i$ or
a window endpoint $s_i+\varepsilon$), with respect to a $\sigma$-field
$\mathcal G$ of past information independent of the future white-noise
increments $W|_{[t_0,\infty)\times\R}$. If the initial profile $v$ is
$\mathcal G$-measurable and belongs to $C_b(\R)\cap L^1(\R)$ almost
surely, then conditionally on $\mathcal G$ the profile $v$ is
deterministic and the shifted increments form a fresh independent
space-time white noise, so Lemma~\ref{lem:comparison} applies directly
under the conditional law (provided $S$ satisfies the support and
conditional moment bounds). Equivalently, on the full probability space
one may localize to the $\mathcal G$-measurable events
$\Omega_M\coloneqq\{\norm v_\infty+\norm v_1\le M\}$ ($M\ge1$) and solve
from $v\ind_{\Omega_M}$ (and, for comparing two initial
profiles $v^1,v^2$, localize to
$\widetilde\Omega_M\coloneqq\{\norm{v^1}_\infty+\norm{v^1}_1+\norm{v^2}_\infty+\norm{v^2}_1\le M\}$
and solve from $v^1\ind_{\widetilde\Omega_M}$ and
$v^2\ind_{\widetilde\Omega_M}$). On $\Omega_M$, we have
$\E\norm{v\ind_{\Omega_M}}_2^2\le M^2<\infty$, and on
$\widetilde\Omega_M$, with $\rho(x)=\exp(-\sqrt{1+x^2})$,
\[
 \E\int|(v^1-v^2)(x)|^2\ind_{\widetilde\Omega_M}\rho(x)\,\d x
 \le M^2\int\rho(x)\,\d x<\infty,
\]
which verifies the weighted $L^2(\R,\rho(x)\,\d x)$ integrability
hypothesis of \cite[Proposition~2.1(i)]{LXY} used in
Lemma~\ref{lem:comparison}\ref{item:regular-order}. By pathwise uniqueness, the localized
solutions agree on $\Omega_M\subset\Omega_{M'}$ (respectively,
on $\widetilde\Omega_M\subset\widetilde\Omega_{M'}$) and paste over $M\ge1$
to yield well-posedness and comparison. If $v\ge0$ and
$\mathfrak b=S=0$, Lemma~\ref{lem:comparison}\ref{item:regular-integrability}
gives $X_t\in C_b(\R)\cap L^1(\R)$ almost surely at each fixed $t>t_0$.
\end{remark}

\begin{lemma}\label{lem:mass}
Let $X$ be a nonnegative continuous mild solution of \eqref{eq:regularized} on
$[0,T]$ satisfying $\E\int_0^T\norm{X_s}_2^2\,\d s<\infty$ and
$\int_0^T\norm{\mathfrak b_s\sigma_\eta(X_s)+S_s}_1\,\d s<\infty$ almost
surely.
\begin{enumerate}
\renewcommand{\theenumi}{(\roman{enumi})}
\renewcommand{\labelenumi}{\theenumi}
\item\label{item:mass-balance}
Almost surely, for all $0\le t\le T$,
\begin{equation}\label{eq:mass}
 \norm{X_t}_1=\norm{v}_1+\int_0^t\!\int \bigl(\mathfrak b_s\sigma_\eta(X_s)+S_s\bigr)\,\d y\,\d s
          +\int_0^t\!\int\sigma_\eta(X_s(y))\,W(\d s,\d y).
\end{equation}
\item\label{item:mass-martingales}
When $\mathfrak b=S=0$, both $\norm{X_t}_1$ and the total mass $\norm{X_t^1-X_t^2}_1$
of any two such nonnegative solutions $X^1\ge X^2$ driven by the same
white noise are continuous nonnegative martingales whose quadratic
variation rates are bounded by their respective masses.
\item\label{item:mass-moments}
Any continuous
nonnegative martingale $(M_t)_{t\in[0,T]}$ with deterministic
$M_0<\infty$ and $\d[M]_t\le M_t\,\d t$ satisfies
$\E\sup_{t\le T}M_t^p\le C_{p,T,M_0}$ for every $p\ge1$, with a
constant \mbox{$C_{p,T,M_0}<\infty$} depending only on $p,T,M_0$.
\end{enumerate}
\end{lemma}

\begin{proof}
\ref{item:mass-balance}\enspace
Choose an even cutoff $\chi\in C_c^\infty(\R)$ with $0\le\chi\le1$,
equal to $1$ near $0$ and nonincreasing on $[0,\infty)$, and set
$\chi_R(y)\coloneqq\chi(y/R)$. Integrating the mild equation against
$\chi_R$ via stochastic Fubini gives
\[
 \begin{aligned}
 \pair{X_t}{\chi_R}&=\pair{v}{\chi_R}+\tfrac12\int_0^t \pair{X_s}{\chi_R''}\,\d s
  +\int_0^t\!\int\chi_R(y)
   \bigl(\mathfrak b_s\sigma_\eta(X_s)+S_s\bigr)\,\d y\,\d s\\
 &\quad+\int_0^t\!\int\chi_R(y)\sigma_\eta(X_s(y))\,W(\d s,\d y).
 \end{aligned}
\]
Since $\norm{\chi_R''}_2=O(R^{-3/2})$ and
$\E\int_0^T\norm{X_s}_2^2\,\d s<\infty$, the heat term vanishes
uniformly on $[0,T]$ as $R\to\infty$ by Cauchy--Schwarz. The drift term
converges uniformly on $[0,T]$ by dominated convergence, while
$\sigma_\eta(X)^2\le C_\eta X^2$ implies
\[
 \E\int_0^T\!\int\bigl(1-\chi_R(y)\bigr)^2\sigma_\eta(X_s(y))^2\,\d y\,\d s
 \longrightarrow0 ,
\]
so the stochastic integrals converge uniformly in probability on $[0,T]$
by Doob's inequality. Passing along a subsequence gives almost sure
uniform convergence on $[0,T]$, while $\pair{X_t}{\chi_R}\uparrow\norm{X_t}_1$ at
every $t$, yielding \eqref{eq:mass}.

\par\smallskip\noindent\ref{item:mass-martingales}\enspace
When $\mathfrak b=S=0$,
\eqref{eq:mass} and \eqref{eq:sigma} show directly that $\norm{X_t}_1$ and
$\norm{X_t^1-X_t^2}_1$ are continuous nonnegative martingales with quadratic
variation rates $\int\sigma_\eta(X_t(y))^2\,\d y\le\norm{X_t}_1$ and
$\int\bigl(\sigma_\eta(X_t^1(y))-\sigma_\eta(X_t^2(y))\bigr)^2\,\d y\le\norm{X_t^1-X_t^2}_1$,
respectively.

\par\smallskip\noindent\ref{item:mass-moments}\enspace
Take $p\ge2$ and $n>M_0$, and stop $M$ at
$\tau_n\coloneqq\inf\{t\in[0,T]:M_t\ge n\}$. The
Burkholder--Davis--Gundy inequality and $\d[M]_t\le M_t\,\d t$ give
\[
 \E\sup_{t\le T}M_{t\wedge\tau_n}^p
 \le C_p M_0^p+C_p T^{p/2}\E\sup_{t\le T}M_{t\wedge\tau_n}^{p/2}.
\]
Absorbing the last expectation via Young's inequality and letting
$n\to\infty$ by Fatou's lemma bounds $\E\sup_{t\le T}M_t^p$ for $p\ge2$;
H\"older's inequality then covers $1\le p<2$.
\end{proof}

\Needspace{12\baselineskip}
To identify the $\eta\downarrow0$ limit of the drift-free regularized
equation via Laplace duality, we will test candidate limit fields
against time-reversed solutions of a nonlinear heat equation.
For $T\in(0,\infty)$, let $C^{1,\infty}([0,T]\times\R)$ denote the space of
real-valued functions $\psi$ on $[0,T]\times\R$ such that $\partial_t\psi$
and $\partial_x^k\psi$ ($k\ge0$) are continuous on $[0,T]\times\R$. Set
\begin{equation}\label{eq:time-test-class}
 \mathcal T_T\coloneqq\Bigl\{\psi\in C^{1,\infty}([0,T]\times\R) :
  \sup_{[0,T]\times\R}\bigl(|\psi|+|\partial_x\psi|
  +|(\partial_t+\tfrac12\partial_{xx})\psi|\bigr)<\infty\Bigr\}.
\end{equation}

\begin{lemma}\label{lem:time-test}
Let $T<\infty$ and let $U=(U_t(x))_{t\in[0,T],\,x\in\R}$ be a
nonnegative continuous random field with $\sup_{r\le T}\E\norm{U_r}_1<\infty$.
For any deterministic $\psi\in\mathcal T_T$, set
\[
 M_t(\psi)\coloneqq\pair{U_t}{\psi_t}-\pair{U_0}{\psi_0}
 -\int_0^t\pair{U_r}{(\partial_r+\tfrac12\partial_{xx})\psi_r}\,\d r .
\]
Suppose that for every time-independent $\phi\in C_c^\infty(\R)$,
$M(\phi)$ is a continuous martingale with quadratic variation
$\int_0^t\pair{U_r}{\phi^2}\,\d r$. Then for deterministic $\psi,\vartheta\in\mathcal T_T$,
$M(\psi)$ and $M(\vartheta)$ have continuous martingale modifications with
covariation $\int_0^t\pair{U_r}{\psi_r\vartheta_r}\,\d r$; in
particular, $\pair{U_t}{\psi_t}$ admits a continuous semimartingale
modification with drift
$\int_0^t\pair{U_r}{(\partial_r+\tfrac12\partial_{xx})\psi_r}\,\d r$.
\end{lemma}

\begin{proof}
Fix $R>0$ and put $\psi_r^R\coloneqq\chi_R\psi_r$, where
$\chi_R(y)=\chi(y/R)$ is a smooth cutoff with $0\le\chi\le1$, equal to
$1$ on $[-1,1]$ and supported in $[-2,2]$. Along a partition
$0=r_0<r_1<\cdots<r_n=r$, we telescope
\[
 \pair{U_r}{\psi_r^R}-\pair{U_0}{\psi_0^R}
 =\sum_{k=0}^{n-1}\bigl(\pair{U_{r_{k+1}}}{\psi_{r_k}^R}-\pair{U_{r_k}}{\psi_{r_k}^R}\bigr)
  +\sum_{k=0}^{n-1}\pair{U_{r_{k+1}}}{\psi_{r_{k+1}}^R-\psi_{r_k}^R}.
\]
Applying the static martingale decomposition to each
$\psi_{r_k}^R\in C_c^\infty(\R)$ in the first sum and using continuity of
$U$ and $\partial_r\psi_r^R$ on $[0,T]\times[-2R,2R]$, the drift terms
converge uniformly on $[0,T]$ as the mesh tends to zero to
$\int_0^r \pair{U_v}{(\partial_v+\tfrac12\partial_{xx})\psi_v^R}\,\d v$. By
polarization of the static brackets,
$\d[M(\phi),M(\vartheta)]_v=\pair{U_v}{\phi\vartheta}\,\d v$ for
$\phi,\vartheta\in C_c^\infty(\R)$. Uniform convergence of the piecewise
constant tests on $[0,T]\times[-2R,2R]$, $\sup_{v\le T}\E\norm{U_v}_1<\infty$,
and Doob's inequality imply that the partition martingales converge in
$L^2$ of the uniform norm on $[0,T]$ to a continuous martingale
$M_r^R(\psi)$, with covariation
$\d[M^R(\psi),M^R(\vartheta)]_v=\pair{U_v}{\psi_v^R\vartheta_v^R}\,\d v$.

To let $R\to\infty$, observe that
\[
 (\partial_v+\tfrac12\partial_{xx})\psi_v^R
 =\chi_R(\partial_v+\tfrac12\partial_{xx})\psi_v
  +\chi_R'\partial_x\psi_v+\tfrac12\chi_R''\psi_v .
\]
Since $\norm{\chi_R'}_\infty=O(R^{-1})$ and
$\norm{\chi_R''}_\infty=O(R^{-2})$, the expected time integral of the
last two terms is $O(R^{-1}+R^{-2})\to0$, whereas the first term
converges in $L^1(\PP)$ uniformly in $r\in[0,T]$ by dominated
convergence. Likewise, Doob's inequality gives
\[
 \E\sup_{r\le T}\bigl|M_r^R(\psi)-M_r^{R'}(\psi)\bigr|^2
 \le 4\E\int_0^T \pair{U_v}{(\chi_R-\chi_{R'})^2\psi_v^2}\,\d v
 \longrightarrow0
\]
as $R,R'\to\infty$. Since $\pair{U_r}{\psi_r^R}\to \pair{U_r}{\psi_r}$ in $L^1(\PP)$
at each fixed $r\in[0,T]$, the limiting martingale is a
continuous modification of $M(\psi)$, and polarization with
dominated convergence identifies the limiting covariation.
\end{proof}

\Needspace{5\baselineskip}
\begin{lemma}\label{lem:regular}
Let $U^\eta$ solve \eqref{eq:regularized} with initial function $v=u_0$
and $\mathfrak b=S=0$. Then the following assertions hold.
\begin{enumerate}
\renewcommand{\theenumi}{(\roman{enumi})}
\renewcommand{\labelenumi}{\theenumi}
\item\label{item:regular-limit}
The fields $U^\eta$ are nonnegative and converge in law in
$C(\R_+;\tem)$ to a process $U$ as $\eta\downarrow0$.
\item\label{item:regular-moments}
For all $T,\lambda>0$ and $1\le p<\infty$,
$\sup_{\eta>0}\E\sup_{s\le T}|U^\eta_s|_\lambda^p<\infty$ and
$\E\sup_{s\le T}|U_s|_\lambda^p<\infty$.
\item\label{item:regular-laplace}
For every nonnegative $\phi\in C_c^\infty(\R)$
and $0\le s<t$,
\begin{equation}\label{eq:laplace}
 \E\bigl[\e^{-\pair{U_t}{\phi}}\mid\F_s^U\bigr]
 =\exp\bigl\{-\pair{U_s}{V_{t-s}(\phi)}\bigr\},\qquad
 V_r(\phi)=P_r\phi-\tfrac12\int_0^r P_{r-v}\bigl(V_v(\phi)^2\bigr)\,\d v ,
\end{equation}
where $(\F_s^U)_{s\ge0}$ is the filtration generated by $U$.
\end{enumerate}
\end{lemma}

\begin{proof}
\emph{Step 1.}\enspace We establish uniform moment bounds and tightness
in $C(\R_+;\tem)$.

By Lemma~\ref{lem:comparison}\ref{item:regular-order}, $U^\eta\ge0$ and $\E U_t^\eta=P_tu_0$.
By Lemma~\ref{lem:mass}\ref{item:mass-martingales}--\ref{item:mass-moments},
$\norm{U_t^\eta}_1$ is a continuous nonnegative
martingale starting at $\norm{u_0}_1$ with $\d[\norm{U^\eta}_1]_t\le\norm{U_t^\eta}_1\,\d t$.
Consequently, for every $T>0$ and $p\ge1$,
$\sup_{\eta>0}\E\sup_{s\le T}\norm{U_s^\eta}_1^p<\infty$. Using $\sigma_\eta(z)^2\le z$ in the mild equation for
$U^\eta$, the Burkholder--Davis--Gundy and Minkowski inequalities give,
for every $p\ge2$,
\[
 \norm{U_t^\eta(x)}_{L^p(\PP)}
 \le P_tu_0(x)+C_p\left(\int_0^t\!\int p_{t-s}^2(x-y)
           \norm{U_s^\eta(y)}_{L^{p/2}(\PP)}\,\d y\,\d s\right)^{1/2}.
\]
Iterating over powers of two produces pointwise $L^p(\PP)$ bounds
uniform in $\eta>0$ and $(t,x)\in[0,T]\times\R$. For the stochastic
convolution $I^\eta_t(x)\coloneqq U_t^\eta(x)-P_tu_0(x)$, combining
these uniform pointwise bounds with \eqref{eq:kernel-diff} yields, for
all $p\ge2$ and $s,t\in[0,T]$,
\[
 \norm{I_t^\eta(x)-I_s^\eta(y)}_{L^p(\PP)}
 \le C_{p,T}\bigl(|x-y|^{1/2}+|t-s|^{1/4}\bigr)
\]
uniformly in $\eta>0$. Fix $T,\lambda>0$ and take $p>8$, so that the
space-time increment exponent $p/4$ exceeds the dimension~$2$.
On $B_n\coloneqq[0,T]\times[n,n+1]$, $n\in\mathbb Z$,
divide each side into $2^m$ equal parts and let $D_m$ be the largest
absolute increment of $I^\eta$ along a grid edge. There are $O(2^{2m})$
edges, so the increment bound gives
\[
 \norm{D_m}_{L^p(\PP)}\le C_{p,T}\,2^{2m/p}2^{-m/4}.
\]
Successive dyadic approximations can be joined by at most two edges at
each level, as in the proof of \cite[Theorem~3.23]{Kallenberg2002}.
Since $I_0^\eta=0$, continuity gives $\sup_{B_n}|I^\eta|\le2\sum_{m\ge0}D_m$.
Minkowski's inequality and $p>8$ now yield
\[
 \sup_{\eta>0}\sup_{n\in\mathbb Z}
 \Big\|\sup_{B_n}|I^\eta|\Big\|_{L^p(\PP)}
 \le C_{p,T}\sum_{m\ge0}2^{-m(1/4-2/p)}<\infty .
\]
Because $|x|\ge(|n|-1)^+$ on $[n,n+1]$, summing with exponential weights
yields
\[
 \E\sup_{s\le T}|I_s^\eta|_\lambda^p
 \le \sum_{n\in\mathbb Z}\e^{-p\lambda(|n|-1)^+}
     \E\sup_{(s,x)\in[0,T]\times[n,n+1]}|I_s^\eta(x)|^p
 \le C_{p,T,\lambda}<\infty
\]
uniformly in $\eta>0$. H\"older's inequality extends this bound to all
$1\le p<\infty$; adding the deterministic bounded term $P_tu_0$ yields
$\sup_{\eta>0}\E\sup_{s\le T}|U_s^\eta|_{\lambda}^p<\infty$ for all
$T,\lambda>0$ and $1\le p<\infty$.

To deduce tightness of $(U^\eta)_{\eta>0}$ in $C(\R_+;\tem)$, fix
$T>0$ and $0<\nu<\lambda$. For every $R>0$, we have the spatial tail bound
\[
 \sup_{s\le T,\,|x|>R}\e^{-\lambda|x|}|U_s^\eta(x)|
 \le \e^{-(\lambda-\nu)R}\sup_{s\le T}|U_s^\eta|_\nu .
\]
By Markov's inequality and
$\sup_{\eta>0}\E\sup_{s\le T}|U_s^\eta|_\nu<\infty$, the left-hand side
tends to~$0$ in probability uniformly in $\eta>0$ as $R\to\infty$.
Meanwhile, on each compact rectangle $[0,T]\times[-R,R]$, the uniform
$L^p$ increment bound for $I^\eta$ ($p>8$) and the common continuous
deterministic term $P_tu_0$ yield tightness of
$(U^\eta|_{[0,T]\times[-R,R]})_{\eta>0}$ in $C([0,T]\times[-R,R])$
\cite[Corollary~16.9]{Kallenberg2002}, giving uniform local boundedness
and equicontinuity with probability arbitrarily close to~$1$. For the
countable family of seminorms $v\mapsto\sup_{s\le m}|v_s|_{1/m}$
($m\ge1$) generating the topology of $C(\R_+;\tem)$, intersecting
compact subsets of $C([0,m]\times[-R_{m,k},R_{m,k}])$ with events
controlling the spatial tails outside $[-R_{m,k},R_{m,k}]$ by $2^{-k}$
(for $R_{m,k}\uparrow\infty$ chosen so the excluded probabilities are
summable over $m,k\ge1$) produces sets of probability arbitrarily close
to~$1$ uniformly in $\eta>0$. By a diagonal Arzel\`a--Ascoli argument
across $(m,k)$ together with the uniform $2^{-k}$ tail bounds, these
sets are relatively compact in $C(\R_+;\tem)$, proving tightness of
$(U^\eta)_{\eta>0}$.

\step{2} We identify the limit law and prove \eqref{eq:laplace}.

Let $U$ be any subsequential limit in law of $(U^\eta)_{\eta>0}$ in
$C(\R_+;\tem)$. For compactly supported continuous cutoffs
$0\le\chi_R\uparrow1$, the map
$v\mapsto\sup_{s\le T}|\pair{v_s}{\chi_R}|^p$ is continuous on $C(\R_+;\tem)$.
Lower semicontinuity under weak convergence followed by monotone
convergence as $R\to\infty$ gives
\begin{equation}\label{eq:limit-mass}
 \E\sup_{s\le T}\norm{U_s}_1^p
 \le \sup_{\eta>0}\E\sup_{s\le T}\norm{U_s^\eta}_1^p<\infty,\qquad p\ge1 .
\end{equation}
The same argument applied to
$v\mapsto\sup_{s\le T,\,|x|\le R}\e^{-p\lambda|x|}|v_s(x)|^p$ yields
$\E\sup_{s\le T}|U_s|_\lambda^p<\infty$ for all $T,\lambda>0$ and
$1\le p<\infty$, and the uniform pointwise moment bounds pass to the
limit to give $\E U_s(x)=P_su_0(x)$.

For $\phi\in C_c^\infty(\R)$, set
\[
 M_t^{\eta,\phi}\coloneqq \pair{U_t^\eta}{\phi}-\pair{u_0}{\phi}
 -\tfrac12\int_0^t \pair{U_r^\eta}{\phi''}\,\d r,
 \qquad
 M_t^\phi\coloneqq \pair{U_t}{\phi}-\pair{u_0}{\phi}
 -\tfrac12\int_0^t \pair{U_r}{\phi''}\,\d r .
\]
Then $M^{\eta,\phi}$ is a continuous martingale with
$[M^{\eta,\phi}]_t=\int_0^t\pair{\sigma_\eta(U_r^\eta)^2}{\phi^2}\,\d r$.
By \eqref{eq:sigma}, $0\le v-\sigma_\eta(v)^2\le2\sqrt\eta\sqrt v$ for
$v\ge0$, whence
\[
 \E\left|\int_0^t\pair{\sigma_\eta(U_r^\eta)^2-U_r^\eta}{\phi^2}\,\d r\right|
 \le 2\sqrt\eta\int_0^t\E\pair{\sqrt{U_r^\eta}}{\phi^2}\,\d r\longrightarrow0
\]
as $\eta\downarrow0$. Testing the martingale identities for
$M_t^{\eta,\phi}$ and $(M_t^{\eta,\phi})^2-[M^{\eta,\phi}]_t$ against
bounded continuous cylinder functions of the past, using the uniform
higher-moment bounds for uniform integrability, and applying a monotone
class argument shows that $M^\phi$ is a continuous $(\F_t^U)$-martingale
with $[M^\phi]_t=\int_0^t \pair{U_r}{\phi^2}\,\d r$.

Finally, fix nonnegative $\phi\in C_c^\infty(\R)$ and $t>0$. The
integral equation for $V_r(\phi)$ in \eqref{eq:laplace} admits a unique
nonnegative mild solution satisfying
$0\le V_r(\phi)\le P_r\phi\le\norm\phi_\infty$ (by local contraction in
$L^\infty(\R)$ and Feynman--Kac positivity). Putting
$\psi_r\coloneqq V_{t-r}(\phi)$ for $0\le r\le t$, we have
\[
 0\le\psi_r\le\norm\phi_\infty,\qquad
 (\partial_r+\tfrac12\partial_{xx})\psi_r=\tfrac12\psi_r^2,
\]
and $\partial_x\psi_r$ is uniformly bounded on $[0,t]\times\R$ by
$\partial_x P_v\phi=P_v\phi'$ and $\norm{\partial_x p_v}_1\le Cv^{-1/2}$.
These bounds give $\psi\in\mathcal T_t$ by
\eqref{eq:time-test-class}. Lemma~\ref{lem:time-test} then shows that
$\pair{U_r}{\psi_r}$ has drift $\tfrac12 \pair{U_r}{\psi_r^2}\,\d r$ and quadratic
variation $\pair{U_r}{\psi_r^2}\,\d r$, so It\^o's formula implies that
$\exp\{-\pair{U_r}{V_{t-r}(\phi)}\}$ ($0\le r\le t$) is a bounded
$(\F_r^U)$-martingale. Taking conditional expectations given $\F_s^U$
yields \eqref{eq:laplace}. Since \eqref{eq:laplace} uniquely determines
all finite-dimensional distributions of $U$, the full family $U^\eta$
converges in law as $\eta\downarrow0$.
\end{proof}

\section{Selection of the perturbation intervals}\label{sec:select}

In this section we construct the randomized selection rule that
produces sufficiently many low-density perturbation windows, supplying the
multiscale screening bounds used in Section~\ref{sec:growth} and the
parabolic packing bound used in Section~\ref{sec:proof}.

For an integer $N\ge2$, define the dyadic scales $h_j\coloneqq 2^{-j}$
($0\le j\le N$), $\varepsilon\coloneqq h_N$, and $q\coloneqq \varepsilon^{-1/2}$. Consider
the grid of start times $s_i\coloneqq 1+4(i-1)\varepsilon$ for
$1\le i\le(4\varepsilon)^{-1}$. For $a>0$, set
\[
 B_j^a(v,x)\coloneqq h_j^{-1}\int \e^{-a(y-x)^2/h_j}v(y)\,\d y ,
 \qquad 0\le j\le N .
\]
Equip space-time with the parabolic metric
$d((s,x),(t,y))\coloneqq\max\{\sqrt{|s-t|},|x-y|\}$. Let
$\mathcal U=(\mathcal U_i)_i$ be a sequence of independent uniform
random variables on $[0,1]$, independent of $W$.
At each grid time $s_i$, a selection rule uses only the current field $v$,
the uniform variable $\mathcal U_i$, and the previously selected points.
It selects at most one point $P_i=(s_i,x_i)$ with $|x_i|\le1$.
Let $\mathcal A_i$ denote the event of selection at $s_i$.

\begin{proposition}\label{prop:select}
Fix $b>0$ and $\beta\in(2,4-2\ell)$, where $\ell\in(1/2,1)$ is given in
Lemma~\ref{lem:kernel}. There exists a measurable selection rule
for which the following properties hold with constants $c_0,C_0,c_1,K_0>0$
independent of $\varepsilon$ and $\eta$.
\begin{enumerate}
\item[(i)] On $\mathcal A_i$, with $x=x_i$,
\begin{equation}\label{eq:screen}
 \begin{aligned}
 v([x-\sqrt{\varepsilon},x+\sqrt{\varepsilon}])&\ge c_0\varepsilon,\qquad B_N^b(v,x)\le C_0,\\
 \sum_{j=0}^k B_j^b(v,x)&\le C_0(k+1),\qquad 0\le k\le N .
 \end{aligned}
\end{equation}
\item[(ii)] If the field and $\mathcal U$ have the joint law of
$(U^\eta,\mathcal U)$, then for every sufficiently small $\varepsilon$ there
exists a deterministic $\eta_0(\varepsilon)>0$ such that for all
$0<\eta\le\eta_0(\varepsilon)$,
\begin{equation}\label{eq:frequency}
 \varepsilon\sum_i\PP(\mathcal A_i)\ge c_1 .
\end{equation}
\item[(iii)] For every realization and each selected point $P_i$,
\begin{equation}\label{eq:packing}
 \sum_{j>i:\,P_j\ {\rm selected},\ d(P_j,P_i)\le r}\varepsilon\le C_{K_0}r^\beta,
 \qquad r>0 .
\end{equation}
\end{enumerate}
\end{proposition}

To construct the selection rule, given the current field $v$ at time
$s_i$, we use $\mathcal U_i$ and the generalized inverse of the
distribution function to propose a point $x\in[-1,1]$ with
subprobability density
\begin{equation}\label{eq:proposal}
 \frac{L(v,x)}{1+J(v)}\,\zeta(v,x),\qquad
 L(v,x)\coloneqq q^{2\ell}v(x)\e^{-qv(x)},\qquad
 J(v)\coloneqq\int_{-1}^1 L(v,y)\,\d y ,
\end{equation}
assigning the remaining probability to no proposal. Here $\zeta(v,x)$
is a product of continuous piecewise linear cutoffs taking values in
$[0,1]$, supported on the screening region \eqref{eq:screen} and equal
to one whenever \eqref{eq:screen} holds with $2c_0$ in place of $c_0$
and $C_0/2$ in place of $C_0$. A proposed point $P_i=(s_i,x_i)$ is
selected if and only if
\begin{equation}\label{eq:rule}
 \sum_{j<i:\,P_j\ {\rm selected}}\varepsilon\,d(P_i,P_j)^{-\beta}\le K_0 .
\end{equation}

To analyze the low-density weights $L(U_t,x)$ in \eqref{eq:proposal}, we
differentiate the Laplace functional of the limiting field $U$ from
Lemma~\ref{lem:regular}\ref{item:regular-limit} with respect to point-mass initial data.
Following Mueller, Mytnik and Perkins \cite[Sections~1 and~2]{Boundary},
we first extend \eqref{eq:laplace} to finite nonnegative measures and
compute the resulting strength derivatives.
Write $K^V_{v,s}$ for the Feynman--Kac propagator of
$\partial_s u=\tfrac12\partial_{xx}u-V_s u$ from time $v$ to time $s$,
where $0\le v\le s$.

\begin{lemma}\label{lem:measure-laplace}
Let $\mu$ be a finite nonnegative measure on $\R$.
\begin{enumerate}
\renewcommand{\theenumi}{(\roman{enumi})}
\renewcommand{\labelenumi}{\theenumi}
\item\label{item:measure-potential}
For every $s>0$, the
potentials $V_s(P_\vartheta\mu)$ converge in $L^1(\R)$ and uniformly on
$\R$ as $\vartheta\downarrow0$ to a continuous function $V_s(\mu)$
satisfying
\[
 V_s(\mu)=P_s\mu-\tfrac12\int_0^s P_{s-v}\bigl(V_v(\mu)^2\bigr)\,\d v,
 \qquad 0\le V_s(\mu)\le P_s\mu .
\]
\item\label{item:measure-laplace}
For every $0\le r<t$, almost surely,
\[
 \E\bigl[\e^{-\pair{\mu}{U_t}}\mid\F_r^U\bigr]
 =\exp\bigl\{-\pair{U_r}{V_{t-r}(\mu)}\bigr\}.
\]
\item\label{item:measure-derivatives}
For fixed $x_1,\ldots,x_d\in\R$ and
$\alpha=(\alpha_1,\ldots,\alpha_d)\in[0,\infty)^d$, put
$V_s\coloneqq V_s(\sum_{i=1}^d\alpha_i\delta_{x_i})$. Then for every $s>0$, the
partial derivatives of $V_s$ with respect to $\alpha$ exist in
$L^1(\R)\cap L^\infty(\R)$ (as right derivatives at $\alpha_i=0$) and
satisfy
\begin{equation}\label{eq:derivatives}
 D_s^i\coloneqq\partial_{\alpha_i}V_s=K^V_{0,s}\delta_{x_i},\qquad
 -\partial_{\alpha_i\alpha_j}V_s=\int_0^s K^V_{r,s}(D_r^i D_r^j)\,\d r .
\end{equation}
\end{enumerate}
\end{lemma}

\begin{proof}
\ref{item:measure-potential}\enspace
For nonnegative $\phi\in L^1(\R)\cap L^\infty(\R)$, local Picard
contraction in $L^\infty(\R)$ and Feynman--Kac positivity yield a unique
nonnegative mild solution $V_s(\phi)$ satisfying
$0\le V_s(\phi)\le P_s\phi$ for all $s\ge0$. For two such initial
functions $\phi_1,\phi_2$, the difference
$w_s\coloneqq V_s(\phi_1)-V_s(\phi_2)$ solves
\[
 (\partial_s-\tfrac12\partial_{xx})w_s
 =-\tfrac12\bigl(V_s(\phi_1)+V_s(\phi_2)\bigr)w_s ,
\]
so Feynman--Kac contraction gives
$\norm{V_s(\phi_1)-V_s(\phi_2)}_1\le\norm{\phi_1-\phi_2}_1$ and
$\norm{V_s(\phi_1)-V_s(\phi_2)}_\infty\le\norm{\phi_1-\phi_2}_\infty$.
Setting $\mu_\vartheta\coloneqq P_\vartheta\mu$ for $\vartheta>0$, we
have $0\le V_r(\mu_\vartheta)\le P_r\mu_\vartheta$ and
$\norm{P_r\mu_\vartheta}_2^2\le(4\pi r)^{-1/2}\mu(\R)^2$, whence
\[
 \norm{V_s(\mu_\vartheta)-P_s\mu_\vartheta}_1
 \le\tfrac12\int_0^s\norm{P_r\mu_\vartheta}_2^2\,\d r
 \le C\mu(\R)^2\sqrt s .
\]
For $0<a<s$, $L^1$-contraction on $[a,s]$ and the triangle inequality at
time $a$ give
\[
 \norm{V_s(\mu_\vartheta)-V_s(\mu_{\vartheta'})}_1
 \le\norm{V_a(\mu_\vartheta)-V_a(\mu_{\vartheta'})}_1
 \le\norm{P_a(\mu_\vartheta-\mu_{\vartheta'})}_1+2C\mu(\R)^2\sqrt a .
\]
Letting $\vartheta,\vartheta'\downarrow0$ and then $a\downarrow0$ shows
that $V_s(\mu_\vartheta)$ converges in $L^1(\R)$ to a limit $V_s(\mu)$.
Restarting the difference equation at $s/2$ upgrades this convergence to
$L^\infty(\R)$ by heat smoothing. Since $0\le V_r(\mu_\vartheta)\le P_r\mu_\vartheta$
provides the integrable majorants $Cr^{-1/2}$ in $L^1(\R)$ and
$C(s-r)^{-1/2}r^{-1/2}$ in $L^\infty(\R)$, dominated convergence gives
the mild equation and $0\le V_s(\mu)\le P_s\mu$.

\par\smallskip\noindent\ref{item:measure-laplace}\enspace
For smooth nonnegative $\phi\in L^1(\R)$ vanishing at infinity, choosing
smooth compactly supported cutoffs $0\le\chi_n\le1$ with
$\norm{\chi_n\phi-\phi}_\infty\to0$, the $L^\infty$-contraction
$\norm{V_{t-r}(\chi_n\phi)-V_{t-r}(\phi)}_\infty\le\norm{\chi_n\phi-\phi}_\infty$
and $\E\norm{U_t}_1+\E\norm{U_r}_1<\infty$ pass \eqref{eq:laplace} from
$\chi_n\phi\in C_c^\infty(\R)$ to $\phi$, and hence to $\mu_\vartheta$.
On the terminal side, $P_\vartheta U_t(y)\to U_t(y)$ almost surely by
continuity and tempered growth; the uniform pointwise second-moment
bound on $U_t$ and Jensen's inequality yield convergence in $L^1(\PP)$,
so integrating against $\mu$ gives $\pair{\mu_\vartheta}{U_t}\to \pair{\mu}{U_t}$ in
$L^1(\PP)$. On the initial side, $\E U_r=P_ru_0\le\norm{u_0}_\infty$ and
$V_{t-r}(\mu_\vartheta)\to V_{t-r}(\mu)$ in $L^1(\R)$ imply
$\pair{U_r}{V_{t-r}(\mu_\vartheta)}\to \pair{U_r}{V_{t-r}(\mu)}$ in $L^1(\PP)$.
Because $z\mapsto\e^{-z}$ is $1$-Lipschitz on $\R_+$ and conditional
expectation contracts in $L^1(\PP)$, letting $\vartheta\downarrow0$
proves the measure-data Laplace identity.

\par\smallskip\noindent\ref{item:measure-derivatives}\enspace
Put $\mu_\alpha\coloneqq\sum_{k=1}^d\alpha_k\delta_{x_k}$ and note that
the kernel of $K^V_{v,s}$ lies between
$\exp\{-\int_v^s\norm{V_r}_\infty\,\d r\}p_{s-v}$ and $p_{s-v}$. Fix
$i\in\{1,\ldots,d\}$ and $h\ne0$ with $\alpha+he_i\in[0,\infty)^d$, and
set $V_s^h\coloneqq V_s(\mu_\alpha+h\delta_{x_i})$ and
$A_s^h\coloneqq\tfrac12(V_s^h+V_s)$. For $0<a<s$, restarting the mild
equations at time $a$ shows that
$(V_s^h-V_s)/h=K^{A^h}_{a,s}[(V_a^h-V_a)/h]$. Since
$\norm{V_a^h-P_a(\mu_\alpha+h\delta_{x_i})}_1=O(\sqrt a)$
by the proof of~\ref{item:measure-potential} and
$\int_0^a\norm{A_r^h}_\infty\,\d r\le C\sqrt a$, letting $a\downarrow0$
for fixed $h\ne0$ gives
\[
 \frac{V_s^h-V_s}{h}=K^{A^h}_{0,s}\delta_{x_i},\qquad
 0\le K^{A^h}_{0,s}\delta_{x_i}\le p_s(\cdot-x_i).
\]
In particular, $\int_0^s\norm{A_r^h-V_r}_\infty\,\d r\le C|h|\sqrt s$,
so Feynman--Kac comparison yields
$(V_s^h-V_s)/h\to K^V_{0,s}\delta_{x_i}=D_s^i$ in
$L^1(\R)\cap L^\infty(\R)$ as $h\to0$. Next, fix
$j\in\{1,\ldots,d\}$ and $h\ne0$ with $\alpha+he_j\in[0,\infty)^d$, and
set $D_r^{i,h}\coloneqq K^{V^h}_{0,r}\delta_{x_i}$ with
$V_r^h\coloneqq V_r(\mu_\alpha+h\delta_{x_j})$. Applying variation of
constants on $[a,s]$ ($0<a<s$) and letting $a\downarrow0$ (using
$\norm{D_a^{i,h}-D_a^i}_1\le C|h|\sqrt a$) gives
\[
 \frac{D_s^{i,h}-D_s^i}{h}
 =-\int_0^s K^{V^h}_{r,s}\left(\frac{V_r^h-V_r}{h}\,D_r^i\right)\d r .
\]
Since $\norm{p_r(\cdot-x_j)p_r(\cdot-x_i)}_1\le Cr^{-1/2}$ and heat
smoothing supplies the $L^\infty(\R)$ majorant
$C(s-r)^{-1/2}r^{-1/2}$, dominated convergence as $h\to0$ establishes
the second identity in \eqref{eq:derivatives}.
\end{proof}

Write $V_s^q\coloneqq V_s(q\delta_0)$, $K^q_{v,s}\coloneqq K^{V^q}_{v,s}$,
and $D_s^q\coloneqq K^q_{0,s}\delta_0$. Following Mueller,
Mytnik and Perkins \cite{Boundary}, where the limiting self-similar
profile $V_1^\infty$ and the spectral exponent $\ell\in(1/2,1)$ are
established, we give a self-contained derivation in our normalization
that yields the four killed heat-kernel bounds below.

\begin{lemma}\label{lem:kernel}
For $s>0$, set $V_s^\infty\coloneqq\lim_{q\to\infty}V_s^q$.
Let $-\ell$ be the largest
eigenvalue of $\tfrac12\partial_{xx}-\tfrac x2\partial_x-V_1^\infty$ in standard
Gaussian $L^2$. Then $1/2<\ell<1$. Moreover, for all $q,s>0$,
\begin{subequations}\label{eq:kernel}
\begin{align}
 \norm{K^q_{v,s}\delta_y}_\infty
 &\le Cs^{-1/2}\min\bigl\{1,\bigl((v+q^{-2}+y^2)/s\bigr)^\ell\bigr\},
  \qquad 0\le v\le s/2, \label{eq:kernel-upper}\\
 D_s^q(z)&\le Cs^{-1/2}\min\bigl\{1,(q^2s)^{-\ell}\bigr\}\e^{-c z^2/s},
 \label{eq:kernel-derivative-upper}\\
 D_s^q(z)&\ge c_Rs^{-1/2}(q^2s)^{-\ell},
                 \qquad q^2s\ge4,\quad |z|\le R\sqrt s . \label{eq:kernel-derivative-lower}
\end{align}
\end{subequations}
In addition, if $q^{-2}\le v\le2q^{-2}$, $|y|\le q^{-1}$, $s\ge4v$ and
$|z|\le R\sqrt s$, then
$(K^q_{v,s}\delta_y)(z)\ge c_Rs^{-1/2}(v/s)^\ell$.
\end{lemma}

\begin{proof}
\emph{Step 1.}\enspace We construct the limiting profile $V_1^\infty$ and prove that
$1/2<\ell<1$.

By parabolic scaling, $sV_s^q(\sqrt s\,x)=V_1^{q\sqrt s}(x)$. Fix
$1/4<d<1/2$ and consider $u(s,x)\coloneqq Cs^{-1}\e^{-dx^2/s}$. Direct
differentiation gives
\[
 (\partial_s-\tfrac12\partial_{xx})u+\tfrac12 u^2
 =\frac{u}{s}\left(-1+d+(d-2d^2)\frac{x^2}{s}+\frac{C}{2}\e^{-dx^2/s}\right).
\]
Since $d-2d^2>0$, the expression in parentheses is nonnegative for all
$(s,x)$ once $C$ is chosen sufficiently large, so $u$ is a
supersolution of $\partial_s V=\tfrac12\partial_{xx}V-\tfrac12 V^2$.
Because $d<1/2$, we also have $V_s^q(x)\le qp_s(x)\le u(s,x)$ for all
$x\in\R$ when $s>0$ is small enough (depending on $q$), so comparison
gives $V_s^q(x)\le Cs^{-1}\e^{-dx^2/s}$ for all $s>0$ and $x\in\R$. By
monotonicity in $q$ and heat smoothing at positive times, the limit
$V_1^\infty$ is smooth, even, and satisfies
\[
 \tfrac12\partial_{xx} V_1^\infty
 +\tfrac{x}{2}\partial_x V_1^\infty
 +V_1^\infty-\tfrac12(V_1^\infty)^2=0,\qquad
 0<V_1^\infty(x)\le C\e^{-d x^2}.
\]
Positivity follows by comparison with a finite point source.
Multiplying the ODE by $2\e^{x^2/2}$ gives
\[
 \partial_x\bigl(\e^{x^2/2}\partial_x V_1^\infty\bigr)
 =\e^{x^2/2}\bigl((V_1^\infty)^2-2V_1^\infty\bigr).
\]
Because $V_1^\infty$ is even and smooth, $\partial_x V_1^\infty(0)=0$.
Integrating from $0$ to $x$ therefore introduces no integration constant,
and since $0<V_1^\infty(y)\le C\e^{-dy^2}$ with $\tfrac12-d>0$, the
function $y\mapsto\e^{(1/2-d)y^2}$ is nondecreasing on $[0,|x|]$, giving
\[
 |\partial_x V_1^\infty(x)|
 \le C'\e^{-x^2/2}\int_0^{|x|}\e^{(1/2-d)y^2}\,\d y
 \le C'|x|\e^{-dx^2},\qquad x\in\R .
\]
Substituting this bound into the ODE and differentiating once more yield
$|\partial_x^j V_1^\infty(x)|\le C(1+|x|)^j\e^{-dx^2}$ for $j=1,2,3$.

Let $\pi(x)\coloneqq(2\pi)^{-1/2}\e^{-x^2/2}$ and
$\mathcal L_{\mathrm{OU}}\coloneqq\tfrac12\partial_{xx}-\tfrac x2\partial_x$. For $G=V_1^\infty$ and
$G=V_1^\infty/2$, let $(T_r^G)_{r\ge0}$ be the semigroup of $\mathcal L_{\mathrm{OU}}-G$ on $L^2(\pi)$.
The free Ornstein--Uhlenbeck transition density $q_r(y,x)$ at time
$r>0$ has mean $\e^{-r/2}y$ and variance $1-\e^{-r}$; its relative
kernel $k_r(y,x)\coloneqq q_r(y,x)/\pi(x)$ is symmetric and satisfies
\[
 \iint k_r(y,x)^2\,\pi(y)\pi(x)\,\d y\,\d x=(1-\e^{-r})^{-1}<\infty .
\]
Since the Feynman--Kac bridge weight lies in $[\e^{-r\norm G_\infty},1]$
and is invariant under time reversal, each $T_r^G$ ($r>0$) is
self-adjoint, compact, and positivity improving in $L^2(\pi)$. Hence
its top eigenvalue is simple with a strictly positive eigenfunction and
a spectral gap (replacing a sign-changing function by its absolute value
strictly increases $\pair{T_r^G g}{g}_{L^2(\pi)}$). Direct substitution
yields
\[
 \begin{aligned}
 \bigl(\mathcal L_{\mathrm{OU}}-\tfrac12V_1^\infty\bigr)
 \frac{V_1^\infty}{\pi}
 &=-\tfrac12\frac{V_1^\infty}{\pi},\\
 \bigl(\mathcal L_{\mathrm{OU}}-V_1^\infty\bigr)
 \frac{\partial_x V_1^\infty}{\pi}
 &=-\frac{\partial_x V_1^\infty}{\pi}.
 \end{aligned}
\]
To verify that $f\in\{V_1^\infty/\pi,\,\partial_x V_1^\infty/\pi\}$ lies in the $L^2(\pi)$-domain of $\mathcal L_{\mathrm{OU}}-G$ (for $G=V_1^\infty/2$ and $G=V_1^\infty$, respectively), note that the derivative bounds give
\[
 \bigl(|f(x)|^2+|f'(x)|^2+|(\mathcal L_{\mathrm{OU}}f)(x)|^2\bigr)\pi(x)
 \le C(1+|x|)^8\e^{-(2d-1/2)x^2},
\]
which is integrable on $\R$ because $d>1/4$ implies $2d-1/2>0$. For a
smooth cutoff $\chi_R(x)=\chi(x/R)$ with $0\le\chi\le1$, $\chi=1$ on
$[-1,1]$, and $\operatorname{supp}\chi\subset[-2,2]$, set
$f_R\coloneqq\chi_R f\in C_c^\infty(\R)$. Then
\[
 \mathcal L_{\mathrm{OU}}f_R
 =\chi_R\mathcal L_{\mathrm{OU}}f+\chi_R' f'
  +\bigl(\tfrac12\chi_R''-\tfrac x2\chi_R'\bigr)f .
\]
Since $\norm{\chi_R'}_\infty=O(R^{-1})$, $\norm{\chi_R''}_\infty=O(R^{-2})$,
and $|x\chi_R'(x)|\le C\ind_{\{R\le|x|\le2R\}}$, dominated convergence in
$L^2(\pi)$ gives $f_R\to f$ and
$(\mathcal L_{\mathrm{OU}}-G)f_R\to(\mathcal L_{\mathrm{OU}}-G)f$ in
$L^2(\pi)$ as $R\to\infty$. Because each $f_R\in C_c^\infty(\R)$ belongs
to the generator domain (with vanishing boundary terms) and the
generator is closed, $f$ belongs to
the generator domain and satisfies the eigenvalue identity in
$L^2(\pi)$. Since $V_1^\infty/\pi>0$ while $\frac{\partial_x V_1^\infty}{\pi}$ is nonzero and odd,
$-1/2$ is the top eigenvalue of $\mathcal L_{\mathrm{OU}}-V_1^\infty/2$ and $-\ell>-1$. Letting
$\phi_1>0$ be the normalized principal eigenfunction of $\mathcal L_{\mathrm{OU}}-V_1^\infty$ in
$L^2(\pi)$, we obtain
\[
 -\ell=\pair{(\mathcal L_{\mathrm{OU}}-V_1^\infty)\phi_1}{\phi_1}_{L^2(\pi)}
      =\pair{(\mathcal L_{\mathrm{OU}}-V_1^\infty/2)\phi_1}{\phi_1}_{L^2(\pi)}
       -\tfrac12\int V_1^\infty\phi_1^2\pi\,\d x
      <-\tfrac12 ,
\]
so $1/2<\ell<1$.

\step{2} We show that the killing rate $V_1^{q\sqrt s}$ is comparable
to $V_1^\infty$ in logarithmic time.

For a solution $u_s$ of $\partial_s u=\tfrac12\partial_{xx}u-V_s^q u$,
putting $s=\e^r$ and $h_r(x)\coloneqq\e^{r/2}u_{\e^r}(\e^{r/2}x)$,
the chain rule and the scaling relation $sV_s^q(\sqrt s\,x)=V_1^{q\sqrt s}(x)$
give
\[
 \partial_r h_r
 =\tfrac12\partial_{xx}h_r+\tfrac x2\partial_x h_r+\tfrac12 h_r
  -V_1^{q\sqrt s}h_r .
\]
Setting $\tilde u_r(x)\coloneqq h_r(x)/\pi(x)$ and using $\pi'=-x\pi$,
$\pi''=(x^2-1)\pi$ cancels the zero-order and cross terms to yield
\[
 \partial_r\tilde u_r=(\mathcal L_{\mathrm{OU}}-V_1^{q\sqrt s})\tilde u_r .
\]
We claim that
\[
 \sup_{q>0}\int_{q^{-2}}^\infty\norm{V_1^\infty-V_1^{q\sqrt s}}_\infty\,\frac{\d s}{s}<\infty .
\]
By scaling, it suffices to take $q=1$. Monotonicity on compact sets and
the uniform Gaussian bound give $V_1^{\sqrt s}\uparrow V_1^\infty$ uniformly on
$\R$ as $s\to\infty$. Set $w_s\coloneqq V_s^\infty-V_s^1$ and fix
$0<\vartheta<\ell-1/2$. For $s\ge s_0$ large, the rescaled killing rate
for $w$ satisfies $\tfrac12(V_1^\infty+V_1^{\sqrt s})\ge V_1^\infty-\vartheta$,
and $\tilde w_{\log s_0}\in L^2(\pi)$ (since
$0\le w_{s_0}(y)\le C s_0^{-1}\e^{-dy^2/s_0}$ with $d>1/4$). Comparing with
$\e^{r(\mathcal L_{\mathrm{OU}}-V_1^\infty+\vartheta)}$ and
applying Cauchy--Schwarz to the probability density $\pi$ yields, with
$r=\log(s/2)$,
$\norm{w_{s/2}}_1=\int|\tilde w_r(x)|\pi(x)\,\d x\le\norm{\tilde w_r}_{L^2(\pi)}\le Cs^{-\ell+\vartheta}$.
Applying the free heat bound on $[s/2,s]$ yields
\[
 \norm{V_1^\infty-V_1^{\sqrt s}}_\infty
 =s\norm{w_s}_\infty
 \le s\norm{p_{s/2}}_\infty\norm{w_{s/2}}_1
 \le Cs^{1/2-\ell+\vartheta}.
\]
Integrating over $s\ge1$ proves the claim. Thus from time $q^{-2}$
onwards, the Feynman--Kac weights for $V_s^q$ and $V_s^\infty$ are
comparable uniformly in $q$.

\step{3} We deduce \eqref{eq:kernel} and the point-to-point lower bound.

Put $a\coloneqq 2(v+q^{-2}+y^2)$. If $a>s/2$, then $(a/s)^\ell\ge2^{-\ell}$
and $\norm{K^q_{v,s}\delta_y}_\infty\le\norm{p_{s-v}}_\infty\le Cs^{-1/2}$.
Assume now that $a\le s/2$, and factor
$K^q_{v,s}=K^q_{s/2,s}K^q_{a,s/2}K^q_{v,a}$. At time $a$, we have
$K^q_{v,a}\delta_y\le p_{a-v}(\cdot-y)$, whose rescaled relative
density $\tilde h_0(x)\coloneqq\sqrt a\,p_{a-v}(\sqrt a\,x-y)/\pi(x)$
comes from the Gaussian density $\sqrt a\,p_{a-v}(\sqrt a\,x-y)$ of
mean $m\coloneqq y/\sqrt a\in[-1,1]$ and variance $\sigma^2\coloneqq(a-v)/a\in[1/2,1]$;
since $-\sigma^{-2}+\tfrac12\le-\tfrac12<0$, the Gaussian integral
$\norm{\tilde h_0}_{L^2(\pi)}^2=\int\bigl(\sqrt a\,p_{a-v}(\sqrt a\,x-y)\bigr)^2\pi(x)^{-1}\,\d x$
is bounded uniformly, giving $\norm{\tilde h_0}_{L^2(\pi)}\le C$. By Step~2 and the spectral bound
$\norm{T_r^{V_1^\infty}}_{L^2(\pi)\to L^2(\pi)}=\e^{-\ell r}$ with
$r=\log(s/(2a))$, the rescaled relative density $\tilde h_r$ of
$K^q_{v,s/2}\delta_y$ satisfies
\[
 \norm{K^q_{v,s/2}\delta_y}_1
 \le\norm{\tilde h_r}_{L^2(\pi)}
 \le C(a/s)^\ell .
\]
Applying $\norm{K^q_{s/2,s}g}_\infty\le\norm{p_{s/2}}_\infty\norm g_1$
gives \eqref{eq:kernel-upper}. For $D_s^q$ (where
$v=0$, $y=0$, $a=2q^{-2}$), if $q^2s\le4$ we use $D_s^q\le p_s$, while
for $q^2s>4$ Cauchy--Schwarz on $[s/2,s]$ gives
\[
 \begin{aligned}
 D_s^q(z)
 &\le\int p_{s/2}\bigl(z-\sqrt{s/2}\,x\bigr)\tilde h_r(x)\pi(x)\,\d x\\
 &\le\norm{\tilde h_r}_{L^2(\pi)}
     \left(\int p_{s/2}\bigl(z-\sqrt{s/2}\,x\bigr)^2\pi(x)\,\d x\right)^{1/2}
  \le Cs^{-1/2}(q^2s)^{-\ell}\e^{-cz^2/s},
 \end{aligned}
\]
which proves \eqref{eq:kernel-derivative-upper}.

For the lower bounds, let $k_r^{V_1^\infty}$ be the relative kernel of $T_r^{V_1^\infty}$.
Put $I=[-1,1]$ and $r_0=1/2$. The free OU kernel is continuous and
strictly positive, and the Feynman--Kac bridge weight is bounded below
by $\e^{-r_0\norm{V_1^\infty}_\infty}$. Thus $k_{r_0}^{V_1^\infty}\ge d_R>0$ on
$[-R,R]\times I$ and $I\times[-R,R]$. For $r\ge\log4$, let $u=r-2r_0>0$.
Restricting both intermediate points in the semigroup integral to $I$
and projecting onto the principal eigenfunction gives, for $|x|,|y|\le R$,
\[
 k_r^{V_1^\infty}(x,y)\ge d_R^2\pair{\ind_I}{T_u^{V_1^\infty}\ind_I}_{L^2(\pi)}
 =d_R^2\norm{T_{u/2}^{V_1^\infty}\ind_I}_{L^2(\pi)}^2
 \ge d_R^2\e^{-\ell u}\pair{\ind_I}{\phi_1}_{L^2(\pi)}^2
 \ge c_R\e^{-\ell r} .
\]
Since $V_v^q\le qp_v$, we have
$\int_0^{q^{-2}}\norm{V_v^q}_\infty\,\d v\le C$ and consequently
$D_{q^{-2}}^q(z)\ge\e^{-C}p_{q^{-2}}(z)=\e^{-C}q\pi(qz)$. Its rescaled
relative density at time $q^{-2}$ is thus uniformly bounded away from zero on
$I$. For $q^2s\ge4$, apply the preceding compact-endpoint estimate at
$r=\log(q^2s)$, multiply by $\pi(z/\sqrt s)/\sqrt s$, and use the
comparison of killing weights in Step~2. This gives
\eqref{eq:kernel-derivative-lower}. For $q^{-2}\le v\le2q^{-2}$ and
$|y|\le q^{-1}$ the rescaled initial point is $y/\sqrt v\in I$.
The same estimate at $r=\log(s/v)$, with the same rescaling and weight
comparison, proves the point-to-point lower bound.
\end{proof}

Set $L_t(x)\coloneqq L(U_t,x)$, where $L$ is defined in
\eqref{eq:proposal}. Combining Lemma~\ref{lem:measure-laplace} with the
kernel estimates of Lemma~\ref{lem:kernel}, we obtain one- and two-time
moment bounds for the low-density weights $L_t(x)$.

\begin{lemma}\label{lem:points}
For $1\le t\le2$, $|x|\le1$ and all sufficiently large $N$, we have
\begin{equation}\label{eq:single}
 c\le \E L_t(x)\le C,\qquad \E J(U_t)^2\le C ,
\end{equation}
and
\begin{equation}\label{eq:mixed}
 \begin{aligned}
 \E[L_t(x)U_t(z)]&\le C(q^{-1}+|z-x|),\qquad z\in\R,\\
 \E[L_t(x)U_t(z)]&\ge c\sqrt{\varepsilon},\qquad |z-x|\le\sqrt{\varepsilon} .
 \end{aligned}
\end{equation}
Moreover, for all $0<u\le2-t$ and $|y|\le1$,
\begin{equation}\label{eq:twotime}
 \E[L_t(x)L_{t+u}(y)]\le C u^{-\ell}\bigl(\sqrt{\varepsilon}+|x-y|+\sqrt u\bigr).
\end{equation}
\end{lemma}

\begin{proof}
By spatial translation and Lemma~\ref{lem:measure-laplace}\ref{item:measure-laplace}--\ref{item:measure-derivatives}, we have
$\E L_t(x)=q^{2\ell}\e^{-\pair{u_0}{V_t^q}}\pair{u_0}{D_t^q}$ in coordinates centered at
$x$. The first estimate in \eqref{eq:single} therefore follows from
\eqref{eq:kernel-derivative-upper}--\eqref{eq:kernel-derivative-lower}
and $0\ne u_0\ge0$. For the second estimate in
\eqref{eq:single}, apply \eqref{eq:derivatives}
to $V_t=V_t(q\delta_x+q\delta_y)$ to obtain, for $x\ne y$,
\[
 \E[L_t(x)L_t(y)]
 =q^{4\ell}\e^{-\pair{u_0}{V_t}}\left\{\pair{u_0}{D_t^1}\pair{u_0}{D_t^2}
  +\int_0^t \pair{u_0}{K^V_{r,t}(D_r^1 D_r^2)}\,\d r\right\}.
\]
By monotonicity of the killing rate, $D_r^1\le D_r^q(\cdot-x)$ and
$D_r^2\le D_r^q(\cdot-y)$, so $q^{4\ell}\pair{u_0}{D_t^1}\pair{u_0}{D_t^2}\le C$ by
\eqref{eq:kernel-derivative-upper}. In the integral, every integration point $w\in\R$
satisfies $|w-x|\ge|x-y|/2$ or $|w-y|\ge|x-y|/2$. Since
$\min\{1,(q^2r)^{-\ell}\}\le(q^2r)^{-\ell}$ for all $r>0$,
\eqref{eq:kernel-derivative-upper} bounds the distant factor by
$q^{2\ell}D_r^1(w)\le Cr^{-1/2-\ell}\e^{-c|x-y|^2/r}$ when
$|w-x|\ge|x-y|/2$ (and symmetrically for $D_r^2(w)$ when
$|w-y|\ge|x-y|/2$). Applying $K^V_{r,t}D_r^i=D_t^i$ together with
$q^{2\ell}\pair{u_0}{D_t^i}\le C$ on the remaining factor, and substituting
$u=|x-y|^2/r$ (noting $\ell>1/2$), gives
\[
 q^{4\ell}\int_0^t \pair{u_0}{K^V_{r,t}(D_r^1 D_r^2)}\,\d r
 \le C\int_0^t r^{-1/2-\ell}\e^{-c|x-y|^2/r}\,\d r
 \le C|x-y|^{1-2\ell} .
\]
Since $\ell<1$, integrating over $(x,y)\in[-1,1]^2$ yields
$\E J(U_t)^2\le C$.

To prove \eqref{eq:mixed}, translate $x$ to $0$ and put
$E_r^z\coloneqq K^q_{0,r}\delta_z$. Differentiating the measure-data
Laplace identity of Lemma~\ref{lem:measure-laplace}\ref{item:measure-laplace}
in the strengths at
$0$ and $z$ via \eqref{eq:derivatives} gives
\[
 \E[L_t(0)U_t(z)]
 =q^{2\ell}\e^{-\pair{u_0}{V_t^q}}
 \left\{\pair{u_0}{D_t^q}\pair{u_0}{E_t^z}+
         \int_0^t \pair{u_0}{K^q_{r,t}(D_r^q E_r^z)}\,\d r\right\}.
\]
By \eqref{eq:kernel-upper}, splitting the integral at $r_0\coloneqq q^{-2}+z^2$
yields
\[
 \int_0^t\norm{E_r^z}_\infty\,\d r
 \le C\int_0^{r_0}r^{-1/2}\,\d r
    +C r_0^\ell\int_{r_0}^\infty r^{-1/2-\ell}\,\d r
 \le C(q^{-1}+|z|),
\]
and likewise $\pair{u_0}{E_t^z}\le C(q^{-1}+|z|)$. Using $K^q_{r,t}D_r^q=D_t^q$
and $q^{2\ell}\pair{u_0}{D_t^q}\le C$ gives the upper bound in \eqref{eq:mixed}.
For the lower bound, restrict the space-time integral to
$\varepsilon\le r\le2\varepsilon$, $|y|\le\sqrt{\varepsilon}$. Since
$\int_0^{2\varepsilon}\norm{V_v^q}_\infty\,\d v\le C$, we have
$D_r^q(y)\ge c/\sqrt{\varepsilon}$ and $E_r^z(y)\ge c/\sqrt{\varepsilon}$ on this region,
while Lemma~\ref{lem:kernel} gives $\pair{u_0}{K^q_{r,t}\delta_y}\ge c\varepsilon^\ell$.
Hence, for $|z|\le\sqrt{\varepsilon}$,
\[
 \E[L_t(0)U_t(z)]
 \ge c \varepsilon^{-\ell}\int_\varepsilon^{2\varepsilon}\!\int_{|y|\le\sqrt{\varepsilon}}
     \frac{c}{\varepsilon}\cdot \varepsilon^\ell\,\d y\,\d r
 \ge c'\sqrt{\varepsilon} .
\]

Finally, for \eqref{eq:twotime}, conditioning on $\F_t^U$ and applying Lemma~\ref{lem:measure-laplace}\ref{item:measure-laplace}--\ref{item:measure-derivatives} and
\eqref{eq:kernel-derivative-upper} gives
\[
 \E[L_{t+u}(y)\mid\F_t^U]
 \le q^{2\ell}\pair{U_t}{D_u^q(\cdot-y)}
 \le C u^{-\ell}\pair{U_t}{p_{Cu}(\cdot-y)}.
\]
Multiplying by $L_t(x)$, taking expectations, and applying
\eqref{eq:mixed} with
$|z-x|\le|x-y|+|z-y|$ and $q^{-1}=\sqrt{\varepsilon}$ gives
\[
 \E[L_t(x)L_{t+u}(y)]
 \le Cu^{-\ell}\int\bigl(q^{-1}+|x-y|+|z-y|\bigr)p_{Cu}(z-y)\,\d z
 \le Cu^{-\ell}\bigl(\sqrt{\varepsilon}+|x-y|+\sqrt u\bigr),
\]
proving \eqref{eq:twotime}.
\end{proof}

To ensure that the multiscale Gaussian cutoffs in \eqref{eq:screen}
discard only a small fraction of low-density proposals, we next bound
exponential moments of the local averages $B_j^b(U_t,x)$ weighted by
$L_t(x)$.

\begin{lemma}\label{lem:exponential}
For every fixed $b>0$, there exist constants $\lambda,C>0$ such that,
uniformly for $1\le t\le2$, $|x|\le1$, $N\ge2$ and $0\le k\le N$, the
averages $B_j\coloneqq B_j^b(U_t,x)$ satisfy
\begin{equation}\label{eq:exponential}
 \E\left[L_t(x)\exp\left\{\lambda\sum_{j=0}^k B_j\right\}\right]
 \le C\e^{C(k+1)},\qquad
 \E\bigl[L_t(x)\e^{\lambda B_k}\bigr]\le C .
\end{equation}
\end{lemma}

\begin{proof}
\emph{Step 1.}\enspace We construct a dominating weight for the killed
propagator $K^q$.

Translate the center~$x$ to~$0$ (translating $u_0$ accordingly
does not change $\norm{u_0}_1$ or $\norm{u_0}_\infty$), set
$a\coloneqq h_k\ge q^{-2}$, and put
$G(y)\coloneqq\sum_{j=0}^k h_j^{-1}\e^{-by^2/h_j}\le C_b/(a+y^2)$.
Define $\Psi_s(y)\coloneqq(a+s+y^2)^{-1}$. We claim that
\begin{equation}\label{eq:weights}
 K^q_{0,s}\Psi_0\le C\Psi_s,\qquad
 \int_0^s K^q_{v,s}(\Psi_v^2)\,\d v\le C\Psi_s .
\end{equation}
For $0\le r\le1$ and $p>0$, the free heat semigroup satisfies
\[
 P_r[(1+|\cdot|^2)^{-p}](z)\le C_p(1+z^2)^{-p}.
\]
This follows from $(1+z^2)/(1+y^2)\le2(1+|z-y|^2)$ and the
Gaussian moment bound. For $s\le a$, comparison with the free heat kernel
and rescaling to $a$ and $a+v$ give the first and second bounds,
respectively. For $s>a$, choose $1/2<\ell'<\ell$ and set
$\theta'\coloneqq\ell'/\ell\in(0,1)$. For $0\le v\le s/2$, raising
\eqref{eq:kernel-upper} (with $q^{-2}\le a$) to the power $\theta'$ and
the free heat bound $K^q_{v,s}\delta_y\le p_{s-v}(\cdot-y)$ to the power
$1-\theta'$ yields the kernel upper bound
\[
 Cs^{-1/2}\e^{-c(z-y)^2/s}
          \min\bigl\{1,\bigl((a+v+y^2)/s\bigr)^{\ell'}\bigr\}.
\]
On the central region $|y|\le\sqrt s$, we
have $\e^{-c(z-y)^2/s}\le C\e^{-c'z^2/s}$ (since
$z^2\le2(z-y)^2+2y^2\le2(z-y)^2+2s$); multiplying the kernel bound by
$\Psi_0(y)=(a+y^2)^{-1}$ (for $v=0$) and by $\Psi_v(y)^2=(a+v+y^2)^{-2}$
(for $0\le v\le s/2$, where
$\int_{|y|\le\sqrt s}(a+v+y^2)^{\ell'-2}\,\d y\le C(a+v)^{\ell'-3/2}$
since $\ell'<1$) and using $\ell'>1/2$ yields
\[
 \int_{|y|\le\sqrt s}(a+y^2)^{\ell'-1}\,\d y\le Cs^{\ell'-1/2},
 \qquad \int_0^{s/2}(a+v)^{\ell'-3/2}\,\d v\le Cs^{\ell'-1/2},
\]
so the prefactor $s^{-1/2-\ell'}s^{\ell'-1/2}=s^{-1}$
cancels $\ell'$ and bounds both central contributions by
$Cs^{-1}\e^{-c'z^2/s}\le C\Psi_s(z)$ (as $a+s\le2s$). On the
complementary region, $|y|>\sqrt s$ implies $\Psi_0(y)\le2\Psi_s(y)$ and
$\Psi_v(y)^2\le Cs^{-1}\Psi_s(y)$, while $v\ge s/2$ implies
$\Psi_v(y)^2\le Cs^{-1}\Psi_s(y)$; applying the free heat semigroup bound
above at scale $a+s$ (with $s-v\le s<a+s$) yields
$P_{s-v}\Psi_s\le C\Psi_s$ and gives the same upper bound $C\Psi_s(z)$.
This proves \eqref{eq:weights}.

\step{2} We construct a signed backward test.

For sufficiently small $\lambda>0$ (uniformly in $q,k$), the integral
equation
\begin{equation}\label{eq:signed-H}
 H_s=\lambda K^q_{0,s}G+\tfrac12\int_0^s K^q_{v,s}(H_v^2)\,\d v
\end{equation}
has a bounded nonnegative solution with $H_s\le A\lambda \Psi_s$ on
$0\le s\le2$. Indeed, take $A$ so that $CC_b\le A/2$, and then
$\lambda$ so small that $CA^2\lambda/2\le A/2$. The iterates from zero
increase and stay below $A\lambda \Psi_s$ by \eqref{eq:weights}; monotone
convergence gives the integral equation and bound.

Put $V_s\coloneqq V_s^q-H_s$ and $D_s\coloneqq K^V_{0,s}\delta_0$, now
allowing a signed killing rate. Its spatial supremum norm is integrable
near zero since $V_s^q\le qp_s$ and $H$ is bounded, so Feynman--Kac
yields $D_s>0$ and
\[
 D_s^q\le D_s\le D_s^q\exp\left\{\int_0^s\norm{H_v}_\infty\,\d v\right\}.
\]
Restarting the mild equations for $(V^q,H,D)$ on interior slabs
$[s_0,2]$ ($0<s_0<2$) expresses them as free heat evolutions with polynomial
sources; heat smoothing with $\norm{\partial_xp_s}_1\le Cs^{-1/2}$
iteratively yields bounded continuous spatial derivatives of all orders
and continuous time derivatives on $[s_1,2]$ for
every $s_1\in(s_0,2)$, with
\[
 (\partial_s-\tfrac12\partial_{xx})V_s=-\tfrac12 V_s^2,\qquad
 (\partial_s-\tfrac12\partial_{xx})D_s=-V_s D_s .
\]

Fix $1\le t\le2$ and set $v_r\coloneqq V_{t-r}$ and
$d_r\coloneqq D_{t-r}$. For every $0<\vartheta<t$,
we have $v,d\in\mathcal T_{t-\vartheta}$ by
\eqref{eq:time-test-class}. Lemma~\ref{lem:time-test} shows that
$\pair{U_r}{v_r}$ and
$\pair{U_r}{d_r}$ have drifts $\tfrac12 \pair{U_r}{v_r^2}\,\d r$ and
$\pair{U_r}{v_rd_r}\,\d r$, brackets $\pair{U_r}{v_r^2}\,\d r$ and $\pair{U_r}{d_r^2}\,\d r$,
and covariation $\pair{U_r}{v_rd_r}\,\d r$.
Write $A_r\coloneqq\pair{U_r}{v_r}$ and
$B_r\coloneqq\pair{U_r}{d_r}$. The drift term in $\d A_r$ is
$\tfrac12\,\d[A]_r$, so $\e^{-A}$ is a local martingale. In It\^o's product rule for
$\e^{-A}B$ the remaining drift is
\[
 \e^{-A_r}\pair{U_r}{v_rd_r}\,\d r-\e^{-A_r}\,\d[A,B]_r=0 .
\]
Thus $\e^{-A}B$ is a nonnegative local martingale and hence a
supermartingale, giving
\[
 \E\bigl[\e^{-\pair{U_{t-\vartheta}}{V_\vartheta}}\pair{U_{t-\vartheta}}{D_\vartheta}\bigr]
 \le \e^{-\pair{u_0}{V_t}}\pair{u_0}{D_t}.
\]
We now pass to the terminal limit
$\vartheta\downarrow0$. Since $0\le V_v^q\le qp_v$ and $H$ is uniformly
bounded on $[0,2]$, we have
$\int_0^\vartheta(\norm{V_v^q}_\infty+\norm{H_v}_\infty)\,\d v\to0$ as
$\vartheta\downarrow0$. By the Feynman--Kac representations of $V_\vartheta^q$
(with killing rate $\tfrac12 V^q$) and $D_\vartheta=K^V_{0,\vartheta}\delta_0$
(with signed killing rate $V=V^q-H$), it follows that
\[
 V_\vartheta^q=\bigl(1+o(1)\bigr)qp_\vartheta,\qquad
 D_\vartheta=\bigl(1+o(1)\bigr)p_\vartheta
\]
with uniform relative errors as $\vartheta\downarrow0$. Moreover,
the same Feynman--Kac bound gives
$\norm{K_{0,\vartheta}^q G-P_\vartheta G}_\infty\to0$,
$G\in C_b(\R)$ is uniformly continuous (so $\norm{P_\vartheta G-G}_\infty\to0$),
and the integral term in \eqref{eq:signed-H} has $L^\infty$ norm
$O(\vartheta)$, whence $\norm{H_\vartheta-\lambda G}_\infty\to0$.

To pass the pairings against $U_{t-\vartheta}$ to the limit, note first
that for any realization $U\in C(\R_+;\tem)$ and $\nu>0$, splitting the
integral at $|y|=\delta$ gives
\[
 \bigl|\pair{U_{t-\vartheta}}{p_\vartheta}-U_t(0)\bigr|
 \le\sup_{|y|\le\delta}|U_{t-\vartheta}(y)-U_t(0)|
   +\bigl(\sup_{r\le t}|U_r|_\nu+|U_t(0)|\bigr)
    \int_{|y|>\delta}\e^{\nu|y|}p_\vartheta(y)\,\d y .
\]
Letting $\vartheta\downarrow0$ and then $\delta\downarrow0$ yields
$\pair{U_{t-\vartheta}}{p_\vartheta}\to U_t(0)$ almost surely; by the
uniform relative errors above, $\pair{U_{t-\vartheta}}{V_\vartheta^q}\to qU_t(0)$
and $\pair{U_{t-\vartheta}}{D_\vartheta}\to U_t(0)$ almost surely as well.
For the signed perturbation $H_\vartheta$, the triangle inequality gives
\[
 \bigl|\pair{U_{t-\vartheta}}{H_\vartheta}-\lambda\pair{U_t}{G}\bigr|
 \le\norm{H_\vartheta-\lambda G}_\infty\norm{U_{t-\vartheta}}_1
    +\lambda\bigl|\pair{U_{t-\vartheta}}{G}-\pair{U_t}{G}\bigr|.
\]
By \eqref{eq:limit-mass}, $\sup_{r\le t}\E\norm{U_r}_1<\infty$, so the
first term tends to~$0$ in $L^1(\PP)$ as $\vartheta\downarrow0$. For the
second term, choose a smooth cutoff $\chi_R(y)=\chi(y/R)$ with
$0\le\chi\le1$, $\chi=1$ on $[-1,1]$, and
$\operatorname{supp}\chi\subset[-2,2]$. Since $0\le G(y)\le C_b/(a+y^2)$,
we have
\[
 \sup_{r\le t}\E\bigl|\pair{U_r}{(1-\chi_R)G}\bigr|
 \le\frac{C_b}{a+R^2}\,\sup_{r\le t}\E\norm{U_r}_1\longrightarrow0
 \qquad\text{as }R\to\infty .
\]
For each fixed $R>0$, path continuity of $U$ in $\tem$ gives
$\pair{U_{t-\vartheta}}{\chi_R G}\to\pair{U_t}{\chi_R G}$ almost surely,
while $|\pair{U_{t-\vartheta}}{\chi_R G}|\le\norm G_\infty\sup_{r\le t}\norm{U_r}_1\in L^1(\PP)$
by \eqref{eq:limit-mass}; dominated convergence therefore implies
$\pair{U_{t-\vartheta}}{\chi_R G}\to\pair{U_t}{\chi_R G}$ in $L^1(\PP)$.
Combining the cutoff tail and compact-support limits shows that
$\pair{U_{t-\vartheta}}{H_\vartheta}\to\lambda\pair{U_t}{G}$ in $L^1(\PP)$.
Extracting a subsequence $\vartheta_n\downarrow0$ along which this
convergence holds almost surely, multiplying by $q^{2\ell}$, and
applying Fatou's lemma to the nonnegative integrands
$\e^{-\pair{U_{t-\vartheta_n}}{V_{\vartheta_n}}}\pair{U_{t-\vartheta_n}}{D_{\vartheta_n}}$
yields
\begin{equation}\label{eq:signed-test}
 \E\bigl[L_t(0)\e^{\lambda \pair{U_t}{G}}\bigr]
 \le q^{2\ell}\e^{-\pair{u_0}{V_t}}\pair{u_0}{D_t}.
\end{equation}

\step{3} We bound the right-hand side uniformly in the scales.

Since $t\ge1$, the bound
$H_s\le A\lambda \Psi_s$ gives $\pair{u_0}{H_t}\le A\lambda\norm{u_0}_1$, while
$\int_0^t\norm{H_s}_\infty\,\d s\le A\lambda\log(1+t/a)\le C\lambda(k+1)$.
Together with $q^{2\ell}\pair{u_0}{D_t^q}\le C$ from
\eqref{eq:kernel-derivative-upper},
\eqref{eq:signed-test} proves the first estimate in \eqref{eq:exponential}.

For the single scale $a=h_k$, use $G(y)=a^{-1}\e^{-by^2/a}$ and replace
$\Psi_s$ by $\Psi_s^*(y)=a^\zeta(a+s+y^2)^{-1-\zeta}$ with
$0<\zeta<\ell'-1/2$. Its initial value dominates a constant multiple
of $G$, and \eqref{eq:weights} holds with $\Psi^*$ in place of $\Psi$: the two
central integrals in Step~1 are bounded by
$Ca^\zeta s^{\ell'-1/2-\zeta}$ (using $(\Psi_v^*)^2\le \Psi_v^*\Psi_v$ for the
second), while the free heat kernel estimates remain valid with the
increased exponent. The same construction gives $H_s\le A\lambda \Psi_s^*$
(decreasing $\lambda$ if necessary). Now
$\int_0^t\norm{\Psi_s^*}_\infty\,\d s\le1/\zeta$ is independent of $k$.
Equation \eqref{eq:signed-test} and the same bound on $q^{2\ell}\pair{u_0}{D_t^q}$
give the second estimate in \eqref{eq:exponential}.
\end{proof}

\begin{proof}[Proof of Proposition~\ref{prop:select}]
Assertion (i) holds immediately because $\zeta$ is supported on the
region \eqref{eq:screen}. For (iii), if the sum in \eqref{eq:packing}
is nonempty, let $P_l$ be its last selected point. By the triangle
inequality, $P_i$ and every preceding point $P_j$ in the sum lie within
parabolic distance $2r$ of $P_l$. Applying the selection criterion
\eqref{eq:rule} at $P_l$ therefore bounds the sum in \eqref{eq:packing}
by $K_0(2r)^\beta$.

It remains to prove~(ii). We first bound the proposal probability from
below under $(U,\mathcal U)$. At any grid time $t=s_i$, define the measure
$\d\mu\coloneqq L_t(x)\,\d x\,\d\PP$ on $[-1,1]\times\Omega$ and set
$T\coloneqq U_t([x-\sqrt{\varepsilon},x+\sqrt{\varepsilon}])/\varepsilon$. By Lemmas~\ref{lem:points}
and \ref{lem:exponential},
\[
 \pair{\mu}{1}\le C,\qquad \pair{\mu}{T}\ge c,\qquad \pair{\mu}{T^2}\le C ,
\]
where the last bound uses $T\le\e^b B_N$. Choosing $c_0$ sufficiently
small, Cauchy--Schwarz gives $\mu\{T\ge2c_0\}\ge c'>0$. By
\eqref{eq:exponential} and Markov's inequality, the $\mu$-measure of
the event that an upper bound in \eqref{eq:screen} fails with $C_0/2$
in place of $C_0$ is at most
\[
 C\e^{-\lambda C_0/2}
       +C\sum_{k\ge0}\e^{-(\lambda C_0/2-C)(k+1)} .
\]
Moreover, $\mu\{J(U_t)>A\}\le \E J(U_t)^2/A\le C/A$ by
\eqref{eq:single}. Choosing $C_0$ and $A$ sufficiently large, we obtain
\[
 \PP(\text{a proposal occurs at }t)
 =\int\frac{\zeta(U_t,x)}{1+J(U_t)}\,\d\mu
 \ge \frac{c'}{2(1+A)} .
\]

Next, we establish a pathwise lower bound
on the number of accepted points and express its expectation in terms of
one- and two-time proposal densities. Denote the subprobability proposal
density in \eqref{eq:proposal} by
\[
 p(v,x)\coloneqq\frac{L(v,x)}{1+J(v)}\,\zeta(v,x),\qquad x\in[-1,1],
\]
and let $N_{\mathrm{acc}}\coloneqq\sum_i\ind_{\mathcal A_i}$ and
$N_{\mathrm{prop}}\coloneqq\sum_i\ind_{\{\text{a proposal occurs at }s_i\}}$
be the numbers of accepted and proposed points, respectively. Write
$P_i'=(s_i,x_i')$ when a proposal occurs at time $s_i$. Every rejected
proposal $P_j'$ violates \eqref{eq:rule}, so its weighted cost over
earlier accepted points exceeds~$K_0$, and a fortiori its cost over all
earlier proposed points exceeds~$K_0$:
\[
 \ind_{\{P_j'\text{ is rejected}\}}
 \le K_0^{-1}\sum_{i<j:\,P_i',P_j'\text{ proposed}}
     \varepsilon\,d(P_i',P_j')^{-\beta}.
\]
Summing over $j$ and multiplying by $\varepsilon$ gives the pathwise
lower bound
\begin{equation}\label{eq:pathwise-acc}
 \varepsilon N_{\mathrm{acc}}
 \ge \varepsilon N_{\mathrm{prop}}
     -K_0^{-1}\sum_{i<j:\,P_i',P_j'\text{ proposed}}
      \varepsilon^2 d(P_i',P_j')^{-\beta},
\end{equation}
valid for any nonnegative field $V$ independent of $\mathcal U$. Conditionally on
$V$, proposals at distinct grid times $s_i$ are independent with spatial
subprobability densities $p(V_{s_i},\cdot)$ on $[-1,1]$, so taking
expectations yields
\[
 \E[\varepsilon N_{\mathrm{prop}}]=\E[\Phi_{\mathrm{prop}}(V)],
 \qquad
 \E\!\left[\sum_{i<j:\,P_i',P_j'\text{ proposed}}
           \varepsilon^2 d(P_i',P_j')^{-\beta}\right]
 =\E[\Phi_{\mathrm{pair}}(V)],
\]
where, on the closed nonnegative cone
$C(\R_+;\tem^+)\coloneqq\{v\in C(\R_+;\tem):v\ge0\}$,
\[
 \begin{aligned}
 \Phi_{\mathrm{prop}}(v)
 &\coloneqq\varepsilon\sum_i\int_{-1}^1 p(v_{s_i},x)\,\d x,\\
 \Phi_{\mathrm{pair}}(v)
 &\coloneqq\varepsilon^2\sum_{i<j}
           \int_{-1}^1\!\int_{-1}^1
           d\bigl((s_i,x),(s_j,y)\bigr)^{-\beta}\,
           p(v_{s_i},x)\,p(v_{s_j},y)\,\d x\,\d y .
 \end{aligned}
\]

We bound $\E[\Phi_{\mathrm{pair}}(U)]$ uniformly in $\varepsilon$. Since
$p(U_{s_i},x)\le L_{s_i}(x)$, for every $0<r\le1$, whenever
$d((s_i,x),(s_j,y))\le r$ with $i<j$ we have $|x-y|\le r$ and
$\sqrt{\varepsilon}+\sqrt{4(j-i)\varepsilon}\le2r$. Applying
\eqref{eq:twotime} therefore gives
\[
 \begin{aligned}
 &\varepsilon^2\sum_{i<j}\E\!\left[\int_{-1}^1\!\int_{-1}^1
   \ind_{\{d((s_i,x),(s_j,y))\le r\}}\,p(U_{s_i},x)\,p(U_{s_j},y)\,\d x\,\d y\right]\\
 &\qquad\le Cr^2\left(\varepsilon\sum_i 1\right)
            \left(\varepsilon\sum_{1\le l\le r^2/(4\varepsilon)}
            (4l\varepsilon)^{-\ell}\right)
  \le C' r^{4-2\ell}.
 \end{aligned}
\]
Pairs with $d((s_i,x),(s_j,y))>1$ contribute at most
$\varepsilon^2(4\varepsilon)^{-2}=1/16$ to $\Phi_{\mathrm{pair}}(U)$.
On the dyadic shells $2^{-n-1}<d\le2^{-n}$ ($n\ge0$), multiplying the
preceding bound by $2^{(n+1)\beta}$ and summing using $\beta<4-2\ell$
yields $\E[\Phi_{\mathrm{pair}}(U)]\le C_*$ for a constant $C_*<\infty$
independent of $\varepsilon$. On the other hand, the proposal bound
above and $\varepsilon\sum_i 1=1/4$ give
$\E[\Phi_{\mathrm{prop}}(U)]\ge c'/(8(1+A))$. Choosing $K_0$ large
enough that $C_*/K_0\le c'/(16(1+A))$ and setting
$c_1\coloneqq c'/(32(1+A))$, we obtain
\[
 \E[\Phi_{\mathrm{prop}}(U)]-K_0^{-1}\E[\Phi_{\mathrm{pair}}(U)]
 \ge 2c_1 .
\]

Finally, fix $\varepsilon>0$. On $\tem^+\coloneqq\{w\in\tem:w\ge0\}$, we
have $0\le L(w,x)\le q^{2\ell-1}\e^{-1}$ and $J(w)\ge0$, so
$w\mapsto p(w,x)$ is continuous on $\tem^+$ uniformly in $x\in[-1,1]$
with $0\le\int_{-1}^1 p(w,x)\,\d x\le1$. Because the grid has finitely
many points and every pair with $i<j$ satisfies
$d((s_i,x),(s_j,y))\ge\sqrt{s_j-s_i}\ge2\sqrt{\varepsilon}>0$ (hence
$d^{-\beta}\le(2\sqrt{\varepsilon})^{-\beta}$), both
$\Phi_{\mathrm{prop}}$ and $\Phi_{\mathrm{pair}}$ are bounded continuous
functionals on the closed cone $C(\R_+;\tem^+)$, in which $U^\eta$ and
$U$ take values almost surely. By
Lemma~\ref{lem:regular}\ref{item:regular-limit},
$\E[\Phi_{\mathrm{prop}}(U^\eta)]\to\E[\Phi_{\mathrm{prop}}(U)]$ and
$\E[\Phi_{\mathrm{pair}}(U^\eta)]\to\E[\Phi_{\mathrm{pair}}(U)]$ as
$\eta\downarrow0$. Taking expectations in \eqref{eq:pathwise-acc} for
$(U^\eta,\mathcal U)$ therefore gives
\[
 \varepsilon\sum_i\PP(\mathcal A_i)
 =\E[\varepsilon N_{\mathrm{acc}}]
 \ge \E[\Phi_{\mathrm{prop}}(U^\eta)]
     -K_0^{-1}\E[\Phi_{\mathrm{pair}}(U^\eta)]
 \ge c_1
\]
for all $0<\eta\le\eta_0(\varepsilon)$, establishing
\eqref{eq:frequency}.
\end{proof}

\section{Local noise decomposition and growth of the difference}\label{sec:growth}

Using the low-density windows selected in
Section~\ref{sec:select}, we now construct the law-preserving local
perturbations and track the multiscale growth of the mass difference
created by a single sign flip.

Fix $b_2\in(0,1/8)$ and choose $0<b<b_1<b_2$ satisfying
$b_1\le b_2/(1+2b_2)$ and $b\le b_1/(1+2b_1)$. By the explicit
convolution formula for Gaussian kernels, for every $h>0$ and
$0\le v\le h$,
\[
 P_v\bigl(\e^{-b_2\,\cdot^2/h}\bigr)\le\e^{-b_1\,\cdot^2/h},\qquad
 P_v\bigl(\e^{-b_1\,\cdot^2/h}\bigr)\le\e^{-b\,\cdot^2/h}.
\]
Fix also $\beta\in(2,4-2\ell)$, where $\ell\in(1/2,1)$ is given in
Lemma~\ref{lem:kernel}, and apply Proposition~\ref{prop:select} with
these parameters $b$ and $\beta$.

Let $(e_i)_i$ be a sequence of independent fair signs ($\pm1$),
independent of $(W,\mathcal U)$. For $s_i\le r\le s_i+\varepsilon$, set
\[
 \mathcal G_i(r)\coloneqq\sigma\bigl(\mathcal U,e_1,\ldots,e_{i-1},
                               W|_{[0,r]\times\R}\bigr).
\]
We construct $\widetilde U$ inductively across the grid intervals by
solving \eqref{eq:regularized} with $v=u_0$ and $S=0$. At each grid time
$s_i$, apply the rule of Proposition~\ref{prop:select} to
$\widetilde U_{s_i}$. On the selection event $\mathcal A_i$, write
$(s,x)\coloneqq P_i$ and $e\coloneqq e_i$, and set
$\mathfrak b\coloneqq b^e$ on $[s,s+\varepsilon]$; elsewhere set $\mathfrak b=0$.
Fix $D_*>0$ and put $\lambda_*\coloneqq1/(2D_*)$. Choose a nonnegative
function $w\in C_c^\infty(\R)$, supported on $[-2,2]$, strictly
positive on $[-1,1]$, and normalized by $\norm w_2=1$. Putting
$w_\varepsilon(y)\coloneqq \varepsilon^{-1/4}w((y-x)/\sqrt{\varepsilon})$, define
\begin{equation}\label{eq:noise}
 \begin{aligned}
 W^e(\d t,\d y)&\coloneqq W(\d t,\d y)+b^e_t(y)\,\d t\,\d y,\qquad
 C_t^e\coloneqq\int_s^t\!\int w_\varepsilon(y)\,W^e(\d v,\d y),\\
 b^e_t(y)&\coloneqq\frac{e\lambda_* w_\varepsilon(y)}
                  {\sqrt{\varepsilon}\bigl(1+e\lambda_* C_t^e/\sqrt{\varepsilon}\bigr)}
                 \quad (s\le t\le\nu),\qquad b^e_t(y)\coloneqq0\quad(t>\nu),
 \end{aligned}
\end{equation}
where the stopping time $\nu$ is given by
\[
 \nu\coloneqq(s+\varepsilon)\wedge\inf\left\{t\in[s,s+\varepsilon]:
 |C_t^e|\ge D_*\sqrt{\varepsilon}\ \text{or}\
 \int_s^t\!\int w_\varepsilon(y)\sigma_\eta(\widetilde U_v(y))\,\d y\,\d v
                                      \ge D_*\varepsilon^{3/2}\right\},
\]
with the convention $\inf\varnothing=\infty$. Set
$F\coloneqq\mathfrak b\sigma_\eta(\widetilde U)$.

\begin{lemma}\label{lem:law}
The process $\widetilde U$ is well defined and $(\widetilde U,\mathcal U)$
has the same law as $(U^\eta,\mathcal U)$. Moreover, on $\mathcal A_i$
we have $e_i F\ge0$ on $[s_i,s_i+\varepsilon]$ and
\begin{equation}\label{eq:variation}
 \int_s^{s+\varepsilon}\!\int |F_v(y)|\,\d y\,\d v\le \varepsilon .
\end{equation}
\end{lemma}

\begin{proof}
\emph{Step 1.}\enspace We construct the coupled pair $(\widetilde U,C^e)$
on a selected interval $[s,s+\varepsilon]$ and verify
\eqref{eq:variation}.

Condition on $\mathcal G_i(s)$ and fix $e\in\{-1,1\}$. Let
$B_t\coloneqq\int_s^t\!\int w_\varepsilon(y)\,W(\d v,\d y)$ and consider the
one-dimensional SDE without stopping,
\[
 \d C_t^\circ=\d B_t
 +\frac{e\lambda_*}{\sqrt{\varepsilon}\,\max\{1/2,\,1+e\lambda_* C_t^\circ/\sqrt{\varepsilon}\}}\,\d t,
 \qquad C_s^\circ=0 .
\]
Its drift is bounded and Lipschitz, so $C^\circ$ has a unique strong
solution; the clipping $\max\{1/2,\,1+e\lambda_* C_t^\circ/\sqrt{\varepsilon}\}$ keeps the unstopped multiplier
\[
 b^\circ_t(y)\coloneqq\frac{e\lambda_* w_\varepsilon(y)}
  {\sqrt{\varepsilon}\,\max\{1/2,\,1+e\lambda_* C_t^\circ/\sqrt{\varepsilon}\}}
\]
bounded and predictable. Let $U^\circ$ solve
\eqref{eq:regularized} with $S=0$ and multiplier $b^\circ$ via
Lemma~\ref{lem:comparison}\ref{item:regular-existence} and Remark~\ref{rem:restart}. Define $\nu$ by applying the
two stopping tests to $(C^\circ,U^\circ)$, and let $\widetilde U$ solve
\eqref{eq:regularized} on $[s,s+\varepsilon]$ with $S=0$ and the bounded
predictable multiplier $b^\circ_v\ind_{\{v\le\nu\}}$.

Observe that if $X^1,X^2$ solve \eqref{eq:regularized} on
$[s,s+\varepsilon]$ from the same initial state with $S=0$ and bounded
predictable multipliers $\mathfrak b^1,\mathfrak b^2$ that agree on
$\{v\le\sigma\}$ for a stopping time $\sigma\in[s,s+\varepsilon]$, then
stopping the convolutions in the mild difference at $\sigma$ and setting
$J(t)\coloneqq\E[\ind_{\{t\le\sigma\}}\norm{X^1_t-X^2_t}_2^2]$ gives
\[
 J(t)\le C_{\varepsilon,\eta}\int_s^t\bigl(1+(t-v)^{-1/2}\bigr)J(v)\,\d v,
 \qquad s\le t\le s+\varepsilon .
\]
Integrating against $\e^{-a(t-s)}$ for large $a$ yields $J(t)=0$ for
almost every $t$, so $X^1=X^2$ on $[s,\sigma]$ by continuity. Applying
this with $\sigma=\nu$, $\mathfrak b^1=b^\circ\ind_{\{\cdot\le\nu\}}$
and $\mathfrak b^2=b^\circ$ gives $\widetilde U=U^\circ$ on $[s,\nu]$;
the corresponding coordinates therefore also coincide on $[s,\nu]$, where
$1+e\lambda_* C_t^e/\sqrt{\varepsilon}\ge1/2$ since $\lambda_*=1/(2D_*)$.
For any two solutions $(\widetilde U^k,C^{e,k},\nu_k)$ ($k=1,2$) of
\eqref{eq:noise}, both coordinates solve the Lipschitz SDE for $C^\circ$
up to $\sigma\coloneqq\nu_1\wedge\nu_2$, so their multipliers agree on
$[s,\sigma]$; the same stopped estimate gives
$\widetilde U^1=\widetilde U^2$ on $[s,\sigma]$, whence $\nu_1=\nu_2$,
and Lemma~\ref{lem:comparison}\ref{item:regular-existence} yields uniqueness on $[s,s+\varepsilon]$.
Finally, since $|b^e_t|\le 2\lambda_* w_\varepsilon/\sqrt{\varepsilon}$
for $t\le\nu$, the second stopping condition yields
\eqref{eq:variation}.

\step{2} We identify the tilted conditional law and deduce that
$(\widetilde U,\mathcal U)$ has the law of $(U^\eta,\mathcal U)$.

Throughout this step, we condition on $\mathcal G_i(s)$, so
that the initial state, the proposal uniforms, and all previously
revealed signs are fixed, while the current sign $e_i$ remains an
independent fair sign. From the same initial state at time $s$, let
$\bar W,\bar C,\bar\nu$ denote the driving white noise, Brownian
coordinate and stopping time under the unperturbed dynamics
($\mathfrak b=0$). For either fixed sign $e\in\{-1,1\}$, the stopped
affine process
\begin{equation}\label{eq:density}
 1+e\lambda_*\bar C_{t\wedge\bar\nu}/\sqrt{\varepsilon}
\end{equation}
is a continuous martingale starting at $1$ and taking values in
$[1/2,3/2]$. Its stochastic logarithm has integrand $\bar b^e$ given by
\eqref{eq:noise} with the barred quantities in place of $(C^e,\nu)$.
Applying Girsanov's theorem to finite orthogonal coordinate families of
$\bar W$ shows that $\bar W-\bar b^e\,\d t\,\d y$ is a space-time
white noise under the measure tilted by \eqref{eq:density}. By the
uniqueness in Step~1, this tilted law coincides with the conditional
law of the perturbed field, its coordinate and its stopping time for
the fixed sign $e$, at each time through the interval. In particular, by
Lemma~\ref{lem:comparison}\ref{item:regular-integrability}
and Remark~\ref{rem:restart}, the state at the next grid time belongs to
$C_b(\R)\cap L^1(\R)$ almost surely. Averaging
the two single-sign densities \eqref{eq:density} over the independent
fair sign $e_i=\pm1$ restores the unperturbed conditional law on
$[s,s+\varepsilon]$ because
\[
 \tfrac12\bigl(1+\lambda_*\bar C_{\bar\nu}/\sqrt{\varepsilon}\bigr)
 +\tfrac12\bigl(1-\lambda_*\bar C_{\bar\nu}/\sqrt{\varepsilon}\bigr)
 =1 .
\]
Because $\mathcal U$ is fixed inside $\mathcal G_i(s)$ and independent
of~$W$, the conditional law of $\widetilde U$ on $[s,s+\varepsilon]$
given $(\mathcal U,\widetilde U|_{[0,s]})$ coincides with that of
$U^\eta$ given $(\mathcal U,U^\eta|_{[0,s]})$. Iterating this
conditional law identity across the grid intervals yields the joint
equality in law $(\widetilde U,\mathcal U)\stackrel{d}{=}(U^\eta,\mathcal U)$,
completing the proof.
\end{proof}

On $\mathcal A_i$, keep the past $\mathcal G_i(s)$ and the white noise
$W$ fixed. Let $F^+$ and $F^-$ denote the sources on $[s,s+\varepsilon]$
corresponding to $e_i=1$ and $e_i=-1$, respectively, and let $X_0$ and
$Y_0$ be the resulting states at time $s+\varepsilon$. Because $F^+\ge0\ge F^-$,
Lemma~\ref{lem:comparison}\ref{item:regular-order} (applied with $\mathfrak b=0$ and
$S=F^\pm$) gives $X_0\ge Y_0$. Set $Z_0\coloneqq X_0-Y_0$ and
$M_0\coloneqq\norm{Z_0}_1$.

\begin{lemma}\label{lem:initial}
For $D_*$ sufficiently large, there exist constants
$a_-,a_+,p_0,b_3>0$ such that on $\mathcal A_i$, with conditional
probability at least $p_0$ given $\mathcal G_i(s)$, we have simultaneously
\begin{equation}\label{eq:initial}
 \begin{aligned}
 a_-\varepsilon\le M_0\le a_+\varepsilon,\qquad
 &\pair{Z_0}{\e^{b_3(\cdot-x)^2/\varepsilon}}\le a_+\varepsilon,\\
 &\sum_{j=0}^k B_j^{b_1}(Y_0,x)\le a_+(k+1),\qquad 0\le k\le N.
 \end{aligned}
\end{equation}
The constants are uniform over
\eqref{eq:screen} whenever $\eta/\sqrt{\varepsilon}$ is sufficiently small.
\end{lemma}

\begin{proof}
Throughout the proof we condition on $\mathcal G_i(s)$, and
write $\bar\PP$ and $\bar\E$ for the unperturbed conditional law and
expectation. Let $\bar U$ denote the unperturbed field on $[s,s+\varepsilon]$ (driven by $\bar W$ as in Lemma~\ref{lem:law}) started from
the screened state at time $s$, and set
\[
 J_\varepsilon\coloneqq \varepsilon^{-3/2}\int_s^{s+\varepsilon}\!\int
  w_\varepsilon(y)\sigma_\eta(\bar U_v(y))\,\d y\,\d v .
\]
Under the parabolic rescaling
$\widehat U_r(y)\coloneqq \varepsilon^{-1/2}\bar U_{s+\varepsilon r}(x+\sqrt{\varepsilon}\,y)$,
the diffusion coefficient becomes $\sigma_{\eta/\sqrt{\varepsilon}}$ and
$J_\varepsilon=\int_0^1\!\int w(y)\sigma_{\eta/\sqrt{\varepsilon}}(\widehat U_r(y))\,\d y\,\d r$.
Writing $v\coloneqq\widehat U_0$, the screening bounds \eqref{eq:screen}
give $v([-1,1])\ge c_0$ and $\pair{v}{\e^{-b\,\cdot^2}}\le C_0$. Using
$z^2\le2(y-z)^2+2y^2$ gives
$\bar\E\widehat U_r(y)=(P_rv)(y)\le Cr^{-1/2}$ for $0<r\le1$ and $|y|\le2$.
Combined with $\sigma_{\eta/\sqrt{\varepsilon}}(z)^2\le z$ and
$p_{r-l}^2\le C(r-l)^{-1/2}p_{r-l}$, the white-noise isometry and
semigroup property give, for $1/2\le r\le1$ and $|y|\le1$,
\[
 \bar\E\widehat U_r(y)^2\le(P_rv(y))^2
 +(P_rv)(y)\int_0^r(2\pi(r-l))^{-1/2}\,\d l\le C .
\]
By the screening bound on $v([-1,1])$, $(P_rv)(y)$ is bounded
away from zero on $[1/2,1]\times[-1,1]$. The Paley--Zygmund inequality
therefore gives a uniform positive lower bound for
$\bar\PP(\widehat U_r(y)\ge\tfrac12(P_rv)(y))$ on this rectangle, while Cauchy--Schwarz bounds $\bar\E J_\varepsilon^2$ via
$\bar\E\widehat U_r(y)$. Together with Doob's inequality for $\bar C$ and
Markov's inequality for $J_\varepsilon^2$, this gives, for sufficiently
small $\eta/\sqrt{\varepsilon}$,
\[
 \bar\E J_\varepsilon\ge c,\qquad \bar\E J_\varepsilon^2\le C,\qquad
 \bar\PP(\bar\nu<s+\varepsilon)\le C D_*^{-2}.
\]

By Cauchy--Schwarz, $\bar\E[J_\varepsilon\ind_{\{\bar\nu<s+\varepsilon\}}]\le C/D_*$;
fix $D_*$ large enough that this error is at most $\tfrac12\bar\E J_\varepsilon$.
Evaluating the signed source mass under the unperturbed law via
\eqref{eq:density}, the martingale density $1+e\lambda_*\bar C_v/\sqrt{\varepsilon}$
cancels the denominator in \eqref{eq:noise} on $\{v\le\bar\nu\}$, giving
\[
 \begin{aligned}
 \E\left[\int_s^{s+\varepsilon}\!\int e F_v(y)\,\d y\,\d v
         \,\Big|\,\mathcal G_i(s),\,e_i=e\right]
 &=\bar\E\left[\int_s^{\bar\nu}\!\int
    \bigl(1+e\lambda_*\bar C_v/\sqrt{\varepsilon}\bigr)
    \frac{\lambda_* w_\varepsilon(y)\,\sigma_\eta(\bar U_v(y))}
         {\sqrt{\varepsilon}\bigl(1+e\lambda_*\bar C_v/\sqrt{\varepsilon}\bigr)}
    \,\d y\,\d v\right]\\
 &\ge \lambda_*\varepsilon\,\bar\E\bigl[J_\varepsilon\ind_{\{\bar\nu=s+\varepsilon\}}\bigr]
 \ge c\varepsilon
 \end{aligned}
\]
for either sign $e=\pm1$. Let $X^+$ and $X^-$
denote the solutions on $[s,s+\varepsilon]$ corresponding to $e_i=1$ and
$e_i=-1$ (so $X^+_{s+\varepsilon}=X_0$ and $X^-_{s+\varepsilon}=Y_0$), and
set $\widetilde Z_v\coloneqq X^+_v-X^-_v\ge0$ and
$\widetilde M_v\coloneqq\norm{\widetilde Z_v}_1$ for $v\in[s,s+\varepsilon]$
(with $\widetilde Z_{s+\varepsilon}=Z_0$ and $\widetilde M_{s+\varepsilon}=M_0$).
Subtracting \eqref{eq:mass} for the two signs yields
\[
 M_0=\int_s^{s+\varepsilon}\!\int(F_v^+-F_v^-)\,\d y\,\d v
     +\int_s^{s+\varepsilon}\!\int\bigl(\sigma_\eta(X_v^+)-\sigma_\eta(X_v^-)\bigr)\,W(\d v,\d y).
\]
By \eqref{eq:variation}, the source integral lies in $[0,2\varepsilon]$,
so the same mass identity on $[s,v]$ gives
$\E[\widetilde M_v\mid\mathcal G_i(s)]\le2\varepsilon$ for every
$v\in[s,s+\varepsilon]$. Using $(a+b)^2\le2a^2+2b^2$ and \eqref{eq:sigma}
in the white-noise isometry (conditionally on $\mathcal G_i(s)$) therefore
gives
\[
 \begin{aligned}
 \E[M_0\mid\mathcal G_i(s)]&\ge 2c\varepsilon,\\
 \E[M_0^2\mid\mathcal G_i(s)]
 &\le 2(2\varepsilon)^2
      +2\int_s^{s+\varepsilon}\E[\widetilde M_v\mid\mathcal G_i(s)]\,\d v
  \le 8\varepsilon^2+2\int_s^{s+\varepsilon}2\varepsilon\,\d v
  =12\varepsilon^2 .
 \end{aligned}
\]
Moreover, since both $F^+$ and $F^-$ are supported in
$[s,s+\varepsilon]\times[x-2\sqrt{\varepsilon},x+2\sqrt{\varepsilon}]$
with total integral at most $2\varepsilon$
by \eqref{eq:variation}, fix $0<b_3<1/8$ and note that the explicit
Gaussian heat flow
\[
 P_u\bigl(\e^{b_3(\cdot-x)^2/\varepsilon}\bigr)(y)
 =\bigl(1-2b_3 u/\varepsilon\bigr)^{-1/2}
  \exp\!\left(\frac{b_3(y-x)^2}{\varepsilon-2b_3 u}\right)
\]
is uniformly bounded for $u\in[0,\varepsilon]$ and
$|y-x|\le2\sqrt{\varepsilon}$. Testing $\widetilde Z=X^+-X^-$ against the backward heat
flow of $\e^{b_3(\cdot-x)^2/\varepsilon}\wedge R$ and letting
$R\to\infty$ by monotone convergence therefore gives
$\E[\pair{Z_0}{\e^{b_3(\cdot-x)^2/\varepsilon}}\mid\mathcal G_i(s)]\le C\varepsilon$.
The Paley--Zygmund and Markov inequalities therefore yield
the first line of \eqref{eq:initial} with conditional probability at
least $2p_0>0$.

For the second line of \eqref{eq:initial}, for
any nonnegative profile $V_{s+\varepsilon}$ at time $s+\varepsilon$,
define the bad endpoint event
\[
 E(V_{s+\varepsilon})
 \coloneqq\left\{\max_{0\le k\le N}
  \frac{1}{k+1}\sum_{j=0}^k B_j^{b_1}(V_{s+\varepsilon},x)>a_+\right\}.
\]
Under $\bar\PP$, test the unperturbed field $\bar U$ on
$[s,s+\varepsilon]$ against the backward heat flow of
$\phi_j(y)\coloneqq\e^{-b_1(y-x)^2/h_j}$. Since $\varepsilon\le h_j$ and
$b\le b_1/(1+2b_1)$, we have $P_\varepsilon\phi_j\le\e^{-b(\cdot-x)^2/h_j}$,
so $B_j^{b_1}(\bar U_{s+\varepsilon},x)\le B_j^b(\bar U_s,x)+N_j$, where
the centered stochastic integral
\[
 N_j\coloneqq h_j^{-1}\int_s^{s+\varepsilon}\!\int(P_{s+\varepsilon-v}\phi_j)(y)\,
             \sigma_\eta(\bar U_v(y))\,\bar W(\d v,\d y)
\]
satisfies $\bar\E N_j^2\le(\varepsilon/h_j)B_j^b(\bar U_s,x)$ by the
isometry, $(P_{s+\varepsilon-v}\phi_j)^2\le P_{s+\varepsilon-v}\phi_j$,
and $\bar\E\bar U_v=P_{v-s}\bar U_s$. Using \eqref{eq:screen}, we obtain
\[
 \bar\E\sum_{j=0}^N\frac{|N_j|}{j+1}
 \le C\sum_{j=0}^N\frac{2^{-(N-j)/2}}{\sqrt{j+1}}\le C .
\]
Since $\sum_{j=0}^k B_j^b(\bar U_s,x)\le C_0(k+1)$ by \eqref{eq:screen}
and $\sum_{j=0}^k|N_j|\le(k+1)\sum_{j=0}^N|N_j|/(j+1)$, we have
\[
 \max_{0\le k\le N}\frac{1}{k+1}\sum_{j=0}^k B_j^{b_1}(\bar U_{s+\varepsilon},x)
 \le C_0+\sum_{j=0}^N\frac{|N_j|}{j+1}.
\]
For $a_+>C_0$, Markov's inequality under $\bar\PP$ yields
\[
 \bar\PP\bigl(E(\bar U_{s+\varepsilon})\bigr)
 \le \frac{1}{a_+-C_0}\,\bar\E\sum_{j=0}^N\frac{|N_j|}{j+1}
 \le \frac{C}{a_+-C_0}.
\]
Let $\PP^-$ denote the conditional probability measure given $\mathcal G_i(s)$
and $e_i=-1$. Since $Y_0$ is obtained by fixing the sign to~$-1$, it is
independent of the random coin $e_i$ given $\mathcal G_i(s)$, so
$\PP(E(Y_0)\mid\mathcal G_i(s))=\PP^-(E(Y_0))$. Because the Girsanov likelihood
\eqref{eq:density} is bounded above by $3/2$, transferring the endpoint
observable event $E$ gives
\[
 \PP\bigl(E(Y_0)\mid\mathcal G_i(s)\bigr)
 =\PP^-\bigl(E(Y_0)\bigr)
 \le \frac32\,\bar\PP\bigl(E(\bar U_{s+\varepsilon})\bigr)
 \le \frac{3C}{2(a_+-C_0)}\le p_0
\]
for $a_+$ sufficiently large. Combining this with the first line by a union
bound yields conditional probability at least $2p_0-p_0=p_0$, completing the
proof.
\end{proof}

We now analyze the growth of the mass difference of two ordered
unperturbed solutions. For $\xi>0$, let $X$ and $Y$ solve
\eqref{eq:regularized} with $\eta=\xi$, $\mathfrak b=S=0$, and the
same white noise $W$, starting from deterministic functions
$X_0,Y_0\in C_b(\R)\cap L^1(\R)$ with $X_0\ge Y_0\ge0$. Set
\[
 \begin{gathered}
 Z\coloneqq X-Y,\qquad g\coloneqq\sigma_\xi(X)-\sigma_\xi(Y),\\
 M_t\coloneqq\pair{Z_t}{1}=\norm{Z_t}_1,\qquad z\coloneqq M_0>0,\qquad A_t\coloneqq M_t/z .
 \end{gathered}
\]
By Lemma~\ref{lem:comparison}\ref{item:regular-order} and \eqref{eq:sigma}, we have $Z\ge0$,
$0\le g^2\le Z$, and
\begin{equation}\label{eq:half}
 0\le\sigma_\xi(Y)g
 =\frac{\sqrt{Y+\xi}-\sqrt\xi}{\sqrt{X+\xi}+\sqrt{Y+\xi}}\,Z
 \le\tfrac12 Z .
\end{equation}
Because $A=(A_t)_{t\ge0}$ is a continuous nonnegative martingale with
$A_0=1$, on every finite horizon we define the size-biased probability
measure $\Q$ by $\d\Q|_{\F_t}\coloneqq A_t\,\d\PP|_{\F_t}$. Under
$\PP$ the mass $M_t$ is absorbed at zero, whereas under $\Q$ it stays
strictly positive on every finite interval almost surely.

\begin{proposition}\label{prop:growth}
Let $\xi=\eta$ and suppose that $X_0,Y_0$ satisfy \eqref{eq:initial}.
For every $\kappa,\delta>0$, there exist constants $c_*,\xi_*>0$,
independent of $\varepsilon,\eta$ and the initial functions, such that whenever
$\eta/\sqrt{\varepsilon}\le\xi_*$,
\begin{equation}\label{eq:growth}
 \Q\bigl\{M_s\ge c_*(\varepsilon+s)^{1+\kappa}\text{ for all }0\le s\le1-\varepsilon\bigr\}
 \ge1-\delta .
\end{equation}
\end{proposition}

The key ingredient in the proof of Proposition~\ref{prop:growth} is the
following single-scale logarithmic lower bound.

\begin{lemma}\label{lem:entropy}
Fix $b_2\in(0,1/8)$. Suppose that $\pair{Y_0}{\e^{-b_2\,\cdot^2}}\le R$ and
$\pair{Z_0}{|\cdot|^2}\le Rz$ for some $R\ge1$. Then
\begin{equation}\label{eq:entropy}
 \E_{\Q}\min\{K,\log A_1\}\ge c_R\log K-C_R
\end{equation}
whenever $K\ge2$, $z\e^{K/2}\le K^{-1}$ and $0<\xi\le K^{-5}$. The
constants $c_R>0$ and $C_R<\infty$ are independent of $K,z,\xi$.
\end{lemma}

\begin{proof}
Set $J\coloneqq[-1,1]$ and choose a nonzero smooth function
$0\le\phi\le1$ supported in $J$ with $|\phi''|\le C\sqrt\phi$, for
instance the fourth power of a smooth bump function. Put
$m_t^\phi\coloneqq \pair{Z_t}{\phi}/z$.

\step{1} We show that for all $1/2\le t\le1$ and $\lambda\ge1$,
\begin{equation}\label{eq:critical}
 \E\bigl[m_t^\phi\e^{-\lambda Y_t(J)}\bigr]
 \ge \frac{c_R}{1+\lambda}-C\sqrt\xi\,\lambda^{3/2}.
\end{equation}

First fix a smooth cutoff $\chi\in C_c^\infty(\R)$ with
$0\le\chi\le\ind_J$, and write $V_u^{\chi}\coloneqq V_u(\lambda\chi)$ as
in \eqref{eq:laplace} and $\psi_u\coloneqq P_u\phi$. Comparison of
$V_u^{\chi}$ with the spatially constant solution
$u\mapsto\lambda/(1+\lambda u/2)$ and with the free heat evolution
$P_u(\lambda\chi)$ yields
\[
 0\le V_u^{\chi}\le\frac{\lambda}{1+\lambda u/2},\qquad
 \int V_u^\chi(y)\,\d y\le2\lambda .
\]
For $0\le l\le t$, put $V\coloneqq V_{t-l}^{\chi}$,
$\psi\coloneqq\psi_{t-l}$, and
$H_l^{\chi}\coloneqq\exp\{-\pair{Y_l}{V}\}\pair{Z_l}{\psi}/z$. Because $V$ and $\psi$
are uniformly bounded in $L^1(\R)\cap L^\infty(\R)$ together with
$(\partial_l+\tfrac12\partial_{xx})V=\tfrac12 V^2$ and
$(\partial_l+\tfrac12\partial_{xx})\psi=0$, integrating the mild
equations for $Y$ and $Z$ via stochastic Fubini gives the continuous
semimartingale decompositions
\[
 \d \pair{Y_l}{V}=\tfrac12 \pair{Y_l}{V^2}\,\d l+\int V\sigma_\xi(Y_l)\,W(\d l,\d y),
 \qquad
 \d \pair{Z_l}{\psi}=\int\psi g_l\,W(\d l,\d y).
\]
By It\^o's product rule, the drift of
$\e^{-\pair{Y_l}{V}}$ combines $-\tfrac12\pair{Y_l}{V^2}$ with the
quadratic-variation term $\tfrac12\pair{\sigma_\xi(Y_l)^2}{V^2}$; using
$\sigma_\xi(Y_l)^2-Y_l=-2\sqrt\xi\,\sigma_\xi(Y_l)$ from \eqref{eq:sigma}
therefore yields the drift of $H_l^\chi$ as
\[
 -\sqrt\xi\,H_l^{\chi}\int\sigma_\xi(Y_l(y))V(y)^2\,\d y
 -\frac{\e^{-\pair{Y_l}{V}}}{z}\int\psi(y)V(y)\sigma_\xi(Y_l(y))g_l(y)\,\d y ,
\]
while its stochastic-integral integrand
$\e^{-\pair{Y_l}{V}}(\psi g_l-\pair{Z_l}{\psi}V\sigma_\xi(Y_l))/z$ has squared spatial
$L^2$-norm bounded by $C_{z,\lambda}(M_l+M_l^2\norm{Y_l}_1)$, which is
integrable on $[0,t]\times\Omega$ by
Lemma~\ref{lem:mass}\ref{item:mass-martingales}--\ref{item:mass-moments}.
By the critical factor $1/2$ in \eqref{eq:half} and
$V\le\lambda/(1+\lambda(t-l)/2)$, the second drift term is bounded below
by $-\tfrac12\norm V_\infty H_l^{\chi}\ge-\frac{\lambda/2}{1+\lambda(t-l)/2}H_l^\chi$.
For the first (regularization-error) term, Cauchy--Schwarz
and $\sigma_\xi(Y_l)^2\le Y_l$ give
\[
 \int\sigma_\xi(Y_l(y))V(y)^2\,\d y
 \le \pair{Y_l}{V}^{1/2}\left(\int V(y)^3\,\d y\right)^{1/2}
 \le C\lambda^{3/2}\pair{Y_l}{V}^{1/2};
\]
since $\sqrt a\,\e^{-a}$ is bounded on $\R_+$ and $\E \pair{Z_l}{\psi}\le z$,
its expected absolute value is at most $C\sqrt\xi\,\lambda^{3/2}$.
Taking expectations therefore yields
\[
 \frac{\d}{\d l}\E H_l^{\chi}
 \ge -\frac{\lambda/2}{1+\lambda(t-l)/2}\,\E H_l^{\chi}
     -C\sqrt\xi\,\lambda^{3/2}.
\]
Computing the integrating factor explicitly,
for every $0\le s\le t$ we have
\[
 \exp\!\left\{-\int_s^t\frac{\lambda/2}{1+\lambda(t-l)/2}\,\d l\right\}
 =\frac{1}{1+\lambda(t-s)/2},
\]
which equals $(1+\lambda t/2)^{-1}$ at $s=0$ and is bounded by~$1$ on
$0\le s\le t$. Applying Gronwall's inequality on $[0,t]$ (with $t\le1$)
therefore preserves the $O(\sqrt\xi\,\lambda^{3/2})$ regularization
error and gives
\[
 \E\bigl[m_t^\phi\e^{-\lambda \pair{Y_t}{\chi}}\bigr]
 =\E H_t^{\chi}
 \ge \frac{\e^{-\pair{Y_0}{V_t(\lambda\chi)}}\pair{Z_0}{P_t\phi}/z}{1+\lambda t/2}
     -C\sqrt\xi\,\lambda^{3/2}.
\]

Now choose $\chi_n\in C_c^\infty(\R)$ with $0\le\chi_n\le\ind_J$ and
$\chi_n\to\ind_J$ almost everywhere. Since $m_t^\phi\le M_t/z$ with
$\E M_t=z$ and
$\norm{V_t(\lambda\chi_n)-V_t(\lambda\ind_J)}_1\le\lambda\norm{\chi_n-\ind_J}_1\to0$
by the proof of Lemma~\ref{lem:measure-laplace}\ref{item:measure-potential},
letting $n\to\infty$ replaces $\chi$
by $\ind_J$ in the inequality above. To bound $V_u(\lambda\ind_J)$
uniformly in $\lambda$, fix $d=3/8\in(1/4,1/2)$ and set
\[
 \overline V(u,y)\coloneqq Cu^{-1}\exp\bigl\{-d\,\mathrm{dist}(y,J)^2/u\bigr\},
 \qquad u>0,\quad y\in\R .
\]
With $r\coloneqq\mathrm{dist}(y,J)/\sqrt u$, we have
$-1+d+(d-2d^2)r^2+(C/2)\e^{-dr^2}\ge0$ outside $J$ for $C\ge2$
sufficiently large, while inside $J$ the same holds for $C\ge2$ and
$\partial_y \overline V$ is continuous across $\pm1$. Comparing
$V_u(\lambda\ind_J)$ with $\overline V(u+\vartheta,\cdot)$ and letting
$\vartheta\downarrow0$ gives $V_u(\lambda\ind_J)\le \overline V(u,\cdot)$. For
$1/2\le t\le1$, $\mathrm{dist}(y,J)^2/t\ge\tfrac12 y^2-1$ yields
$V_t(\lambda\ind_J)(y)\le C\e^{-3y^2/16}$. Because $b_2<3/16$, we have
$\pair{Y_0}{V_t(\lambda\ind_J)}\le CR$, while $\pair{Z_0}{|\cdot|^2}\le Rz$ gives
$Z_0([-\sqrt{2R},\sqrt{2R}])\ge z/2$ and hence
$\pair{Z_0}{P_t\phi}/z\ge c'_R>0$, proving \eqref{eq:critical}.

\step{2} We establish a truncated entropy bound for $A_t$ and a
quadratic-variation estimate for $m_t^\phi$.

Put $B_K\coloneqq\E[A_1\min(K,\log^+ A_1)]$, defining the product at
zero by continuity. Extend $v\mapsto v\log v$ from $[0,\e^K]$ to $\R_+$
by its tangent line at $\e^K$ to obtain a convex function $\Phi_K$. Since
\[
 v\min(K,\log^+v)-\e^{-1}\le \Phi_K(v)\le v\min(K,\log^+v)+v ,
\]
conditional Jensen's inequality gives, for every $t\in[0,1]$,
\begin{equation}\label{eq:tail}
 \E\bigl[A_t\min(K,\log^+ A_t)\bigr]\le B_K+2,\qquad
 \E\bigl[A_t\ind_{\{A_t>\e^{K/2}\}}\bigr]\le \frac{2(B_K+2)}{K} .
\end{equation}
The drift of $m_t^\phi$ is $b_t\coloneqq \pair{Z_t}{\phi''}/(2z)$,
which satisfies
$|b_t|\le C\pair{Z_t}{\sqrt\phi}/z\le C\sqrt{m_t^\phi A_t}$ by
$|\phi''|\le C\sqrt\phi$ and Cauchy--Schwarz, and its quadratic variation rate is
$a_t\coloneqq z^{-2}\int\phi(y)^2 g_t(y)^2\,\d y$.
Because $(v\log v)''=1/v$, applying It\^o's formula to a
regularized, truncated version of $v\log v$ isolates the weighted
bracket $a_t/m_t^\phi$: we claim that
\begin{equation}\label{eq:bracket}
 \E\int_0^1\ind_{\{0<m_t^\phi<\e^K\}}
                     \frac{a_t}{m_t^\phi}\,\d t\le C(1+B_K).
\end{equation}
Indeed, for $0<\alpha<1$ (which regularizes
the singularity at $v=0$, while the linear extension above $\e^K$ bounds
the first derivative and caps the terminal value by $B_K$), define the
$C^1$ convex function
\[
 \Phi_{K,\alpha}(v)\coloneqq
 \begin{cases}
  (v+\alpha)\log(v+\alpha)-\alpha\log\alpha,&0\le v\le\e^K,\\
  (\e^K+\alpha)\log(\e^K+\alpha)-\alpha\log\alpha
   +\bigl(1+\log(\e^K+\alpha)\bigr)(v-\e^K),&v>\e^K .
 \end{cases}
\]
Then $\Phi_{K,\alpha}(m_1^\phi)\le CA_1+A_1\min(K,\log^+A_1)$ and
$\Phi_{K,\alpha}(m_0^\phi)\ge-\e^{-1}$. Moreover, $\Phi'_{K,\alpha}$ is bounded
for fixed $\alpha$ and $K$, while $\Phi''_{K,\alpha}(v)=(v+\alpha)^{-1}\ind_{\{v<\e^K\}}$
and the level $\e^K$ carries zero bracket occupation time. Since
$\E\int_0^1 a_t\,\d t\le1/z$, applying the It\^o formula for
$C^1$ functions with locally absolutely continuous derivative to
$\Phi_{K,\alpha}(m_t^\phi)$ (the occupation time formula handles the kink
in its second derivative) and taking expectations yields
\[
 \frac12\E\int_0^1\ind_{\{m_t^\phi<\e^K\}}\frac{a_t}{m_t^\phi+\alpha}\,\d t
 =\E \Phi_{K,\alpha}(m_1^\phi)-\Phi_{K,\alpha}(m_0^\phi)
  -\E\int_0^1 \Phi'_{K,\alpha}(m_t^\phi)b_t\,\d t .
\]
Using $|b_t|\le C\sqrt{m_t^\phi A_t}$, we have
\[
 \bigl|\Phi'_{K,\alpha}(m_t^\phi)b_t\bigr|
 \le C\sqrt{A_t}\ind_{\{m_t^\phi\le1\}}
    +C A_t\bigl(1+\min(K,\log^+A_t)\bigr)\ind_{\{m_t^\phi>1\}} .
\]
Bounding the right-hand side via \eqref{eq:tail} and $\E\sqrt{A_t}\le1$,
and letting $\alpha\downarrow0$ by Fatou's lemma, we obtain
\eqref{eq:bracket}.

\step{3} We combine \eqref{eq:critical}--\eqref{eq:bracket} to obtain
\eqref{eq:entropy}.

Because $X=Y+Z$ and
$Z=g(\sqrt{X+\xi}+\sqrt{Y+\xi})$, we have
$(\sqrt{X+\xi}+\sqrt{Y+\xi})^2\le 2(Y+Z+\xi)+2(Y+\xi)=4Y+2Z+4\xi$.
Integrating over $J=[-1,1]$ (of length~$2$) and applying Cauchy--Schwarz
to $m_t^\phi=z^{-1}\int_J(\phi g_t)(\sqrt{X_t+\xi}+\sqrt{Y_t+\xi})\,\d y$
gives
\[
 \begin{aligned}
 (m_t^\phi)^2
 &\le \left(z^{-2}\int_J\phi(y)^2g_t(y)^2\,\d y\right)
      \left(\int_J\bigl(\sqrt{X_t(y)+\xi}+\sqrt{Y_t(y)+\xi}\bigr)^2\,\d y\right)\\
 &\le a_t\bigl(4Y_t(J)+2M_t+8\xi\bigr).
 \end{aligned}
\]
On the event $\{A_t\le\e^{K/2}\}$ (where $m_t^\phi\le A_t\le\e^{K/2}<\e^K$),
the assumptions $z\e^{K/2}\le K^{-1}$ and $\xi\le K^{-5}\le K^{-1}$
imply $M_t=zA_t\le K^{-1}$ and hence
$4Y_t(J)+2M_t+8\xi\le10(Y_t(J)+K^{-1})$. Using the elementary inequality
$\int_1^K\e^{-\lambda u}\,\d\lambda=(\e^{-u}-\e^{-Ku})/u\le 2/(u+K^{-1})$
for $u\ge0$, we see that on $\{0<m_t^\phi,\;A_t\le\e^{K/2}\}$,
\[
 \frac{a_t}{m_t^\phi}
 \ge \frac{m_t^\phi}{10(Y_t(J)+K^{-1})}
 \ge \frac{1}{20}\,m_t^\phi\int_1^K\e^{-\lambda Y_t(J)}\,\d\lambda .
\]
Integrating over $t\in[1/2,1]$ and combining with \eqref{eq:bracket}
gives
\[
 \begin{aligned}
 C(1+B_K)
 &\ge \int_{1/2}^1\!\int_1^K
      \E\bigl[\ind_{\{A_t\le\e^{K/2}\}}m_t^\phi\e^{-\lambda Y_t(J)}\bigr]
      \,\d\lambda\,\d t\\
 &= \int_{1/2}^1\!\int_1^K\E\bigl[m_t^\phi\e^{-\lambda Y_t(J)}\bigr]\,\d\lambda\,\d t
    -\int_{1/2}^1\!\int_1^K
      \E\bigl[\ind_{\{A_t>\e^{K/2}\}}m_t^\phi\e^{-\lambda Y_t(J)}\bigr]
      \,\d\lambda\,\d t .
 \end{aligned}
\]
By \eqref{eq:critical}, the first integral on the right-hand side is
bounded below by
\[
 \frac12\int_1^K\left(\frac{c_R}{1+\lambda}-C\sqrt\xi\,\lambda^{3/2}\right)\d\lambda
 \ge \tilde c_R\log K-C-C\sqrt\xi\,K^{5/2}.
\]
For the truncation error (the second integral), using $m_t^\phi\le A_t$,
$\int_1^K\e^{-\lambda Y_t(J)}\,\d\lambda\le K$, and \eqref{eq:tail}
gives
\[
 \int_{1/2}^1\!\int_1^K
  \E\bigl[\ind_{\{A_t>\e^{K/2}\}}m_t^\phi\e^{-\lambda Y_t(J)}\bigr]
  \,\d\lambda\,\d t
 \le \frac K2\sup_{t\in[1/2,1]}\E\bigl[A_t\ind_{\{A_t>\e^{K/2}\}}\bigr]
 \le B_K+2 .
\]
Combining these bounds and using $\sqrt\xi\,K^{5/2}\le1$ (since
$\xi\le K^{-5}$), we arrive at
\[
 C(1+B_K)\ge \tilde c_R\log K-C-(B_K+2).
\]
Rearranging gives $(C+1)B_K\ge\tilde c_R\log K-C'$, so
$B_K\ge c'_R\log K-C''_R$. Finally, since $a\log^-a\le\e^{-1}$ for all
$a>0$, we have
$\E_{\Q}\min\{K,\log A_1\}=\E[A_1\min(K,\log^+A_1)]-\E[A_1\log^-A_1]\ge B_K-\e^{-1}$,
which proves \eqref{eq:entropy}.
\end{proof}

\begin{remark}\label{rem:half}
The exact constant $1/2$ in \eqref{eq:half} produces the exponent $1$
on $1+\lambda t/2$ in Step~1 of Lemma~\ref{lem:entropy}. Replacing
$1/2$ by $1/2+\vartheta$ would raise this exponent to $1+2\vartheta$,
rendering the integral over $\lambda\in[1,K]$ in Step~3 bounded as
$K\to\infty$.
\end{remark}

Iterating Lemma~\ref{lem:entropy} across the dyadic scales $h_j=2^{-j}$
now yields Proposition~\ref{prop:growth}.

\begin{proof}[Proof of Proposition~\ref{prop:growth}]
\emph{Step 1.}\enspace We describe the dynamics under $\Q$ and establish a
prefix bound on the dyadic averages and second moments.

By spatial translation, assume $x=0$. Under $\Q$, set
$\rho_t\coloneqq Z_t/M_t$. For every nonnegative Borel function
$\varphi$ and $0\le s<t$, we have
\begin{equation}\label{eq:tilt}
 \begin{aligned}
 \E_{\Q}[\pair{\rho_t}{\varphi}\mid\F_s]&=\pair{\rho_s}{P_{t-s}\varphi},\\
 \partial_t Y&=\tfrac12\partial_{xx}Y+\sigma_\eta(Y)\dot W^{\Q}
                   +\sigma_\eta(Y)\frac{g}{M},\qquad
           0\le\sigma_\eta(Y)\frac{g}{M}\le\frac{\rho}{2} .
 \end{aligned}
\end{equation}
The first identity follows from
$\E[\pair{Z_t}{\varphi}\mid\F_s]=\pair{Z_s}{P_{t-s}\varphi}$ together with $Z_t=0$ on
$\{M_t=0\}$. For the second, stop at $M\le1/n$ and observe that
$\int (g_s(y)/M_s)^2\,\d y\le1/M_s$. Since $\inf_{s\le t}M_s>0$ almost surely under
$\Q$, the shifted noise $W^{\Q}\coloneqq W-(g/M)\,\d t\,\d x$ is a
space-time white noise under $\Q$. By localization and Fatou's lemma,
$\E_{\Q}\norm{Y_t}_1\le\norm{Y_0}_1+t/2$.
For every Borel set $I\subset\R$, \eqref{eq:tilt} at $s=0$
gives $\E_{\Q}[\rho_t(I)]=\pair{\rho_0}{P_t\ind_I}$, which we denote
by $(\rho_0 P_t)(I)$.

Set $t_j\coloneqq h_j-\varepsilon$, so that $t_N=0$ and $t_{j-1}-t_j=h_j$. Define
\[
 Y_j^*\coloneqq B_j^{b_2}(Y_{t_j},0),\qquad
 R_j\coloneqq h_j^{-1}\pair{\rho_{t_j}}{|\cdot|^2}.
\]
We claim that outside an event of $\Q$-probability at most $\delta/3$,
\begin{equation}\label{eq:prefix}
 \sum_{j=0}^k(Y_j^*+R_j)\le C_1(k+1),\qquad 0\le k\le N ,
\end{equation}
for a constant $C_1$ independent of $N$. To verify \eqref{eq:prefix},
test \eqref{eq:tilt} against the backward heat flow of
$\psi_j(y)\coloneqq\e^{-b_2 y^2/h_j}$. Since $t_j\le h_j$ and
$b_1\le b_2/(1+2b_2)$, we have $P_{t_j}\psi_j\le\e^{-b_1\cdot^2/h_j}$,
which yields $Y_j^*\le B_j^{b_1}(Y_0,0)+1/2+N_j$, where
\[
 N_j\coloneqq h_j^{-1}\int_0^{t_j}\!\int
      (P_{t_j-v}\psi_j)(y)\,\sigma_\eta(Y_v(y))\,W^{\Q}(\d v,\d y).
\]
For $i\ge j$ (so $t_i\le t_j$ and $h_i\le h_j$), bounding $P_{t_j-v}\psi_j\le1$, $\sigma_\eta(Y_v)^2\le Y_v$, and using
$\E_{\Q}\pair{Y_v}{P_{t_i-v}\psi_i}\le \pair{Y_0}{P_{t_i}\psi_i}+v/2\le h_i(B_i^{b_1}(Y_0,0)+\tfrac12)$ for $v\le t_i\le h_i$, the
isometry gives
\[
 |\E_{\Q}[N_iN_j]|
 \le\frac{1}{h_ih_j}\int_0^{t_i}\E_{\Q}\pair{Y_v}{P_{t_i-v}\psi_i}\,\d v
 \le C\frac{h_i}{h_j}(1+B_i^{b_1}(Y_0,0)),
\]
and summing over $0\le j\le i\le k$ using $\sum_{j=0}^i h_i/h_j=\sum_{j=0}^i 2^{j-i}\le2$ and \eqref{eq:initial} yields
\[
 \E_{\Q}\left(\sum_{j=0}^k N_j\right)^2\le C(k+1).
\]
Similarly, by \eqref{eq:tilt},
\[
 \E_{\Q}[R_j\mid\F_{t_i}]=\frac{h_i}{h_j}R_i+1-\frac{h_i}{h_j},\qquad
 \E_{\Q}R_i^2\le h_i^{-2}\pair{\rho_0}{P_{t_i}(|\cdot|^4)}\le C ,
\]
so $\mathrm{Var}_{\Q}(\sum_{j\le k}R_j)\le C(k+1)$. Setting
$S_k\coloneqq\sum_{j=0}^k(Y_j^*+R_j)$, we have
$S_k\le C_0'(k+1)+\sum_{j=0}^k N_j+\sum_{j=0}^k(R_j-\E_{\Q}R_j)$ for a
constant $C_0'$ independent of $N$ by \eqref{eq:initial} and
$\E_{\Q}R_j\le C$. For every block length
$L\in\{2^m:m\ge0,\;2^m\le N+1\}\cup\{N+1\}$ and any $C_1'>C_0'$, Chebyshev's
inequality yields
\[
 \Q\bigl(S_{L-1}>C_1'L\bigr)
 \le\frac{2\E_{\Q}\bigl(\sum_{j=0}^{L-1}N_j\bigr)^2
          +2\mathrm{Var}_{\Q}\bigl(\sum_{j=0}^{L-1}R_j\bigr)}
         {(C_1'-C_0')^2 L^2}
 \le\frac{C}{(C_1'-C_0')^2 L}.
\]
Summing over these block lengths bounds the total failure probability by
$3C/(C_1'-C_0')^2\le\delta/3$ for $C_1'$ large enough. On the
complementary event, for any $0\le k\le N$, choosing the smallest such
block length $L\ge k+1$ gives $L\le2(k+1)$ and hence, by nonnegativity,
$S_k\le S_{L-1}\le C_1'L\le 2C_1'(k+1)$, proving \eqref{eq:prefix} with
$C_1\coloneqq2C_1'$.

\step{2} We rescale Lemma~\ref{lem:entropy} across the dyadic steps and
control the martingale fluctuations.

Set $\Gamma_j\coloneqq\log(M_{t_j}/h_j)$ and, for $1\le j\le N$,
\[
 \Lambda_j\coloneqq\min\bigl\{K,\log(M_{t_{j-1}}/M_{t_j})\bigr\},\qquad
 \mu_j\coloneqq\E_{\Q}[\Lambda_j\mid\F_{t_j}].
\]
By the conditional change of measure,
$\Q(\Lambda_j<-u\mid\F_{t_j})\le\e^{-u}$ for all $u\ge0$, whence
$\mu_j\ge-1$. Fix $\vartheta,\vartheta'>0$ such that
$5\vartheta+\vartheta'<\min\{1,\kappa\log2/3\}$. On the event
\eqref{eq:prefix}, setting $R\coloneqq\max\{1,C_1/\vartheta\}$, we have
\[
 \#\bigl\{0\le j\le k:Y_j^*+R_j>R\bigr\}\le\vartheta(k+1),
 \qquad 0\le k\le N .
\]
Choose $K\ge2$ large enough that $c_R\log K-C_R\ge4$ in
Lemma~\ref{lem:entropy}, and put $z_*\coloneqq\e^{-K/2}/K$ and
$\xi_*\coloneqq K^{-5}$.

\medskip\noindent\emph{Claim.}\enspace
For every $1\le j\le N$, we have
\[
 \mu_j\ge4\qquad\text{$\Q$-almost surely on }
 \{\Gamma_j\le\log z_*,\;Y_j^*+R_j\le R\}.
\]
\emph{Proof of Claim.}\enspace
Under $\Q$, $M_{t_j}>0$ almost surely and the conditional expectation of
any $\Q$-integrable $\F_{t_{j-1}}$-measurable random variable~$H$ given
$\F_{t_j}$ satisfies
\[
 \E_{\Q}[H\mid\F_{t_j}]
 =\E_{\PP}\!\left[\frac{M_{t_{j-1}}}{M_{t_j}}\,H\,\Big|\,\F_{t_j}\right].
\]
For $M\ge1$, localize to the $\F_{t_j}$-measurable event
\[
 G_{j,M}\coloneqq\bigl\{\Gamma_j\le\log z_*,\;Y_j^*+R_j\le R,\;
  M_{t_j}\ge M^{-1},\;\norm{X_{t_j}}_\infty+\norm{X_{t_j}}_1\le M\bigr\}.
\]
By the initial assumption (when $j=N$, so $t_N=0$),
Lemma~\ref{lem:comparison}\ref{item:regular-integrability} (when
$1\le j<N$, so $t_j>0$), and
Remark~\ref{rem:restart}, conditionally on $\F_{t_j}$ under $\PP$, on
$G_{j,M}$ the unperturbed pair $(X,Y)$ restarts on $[t_j,t_{j-1}]$
(of length $t_{j-1}-t_j=h_j$) from the deterministic $C_b(\R)\cap L^1(\R)$
profiles $(X_{t_j},Y_{t_j})$ with fresh independent white noise, while
the conditional $\Q$-measure is tilted by $M_{t_{j-1}}/M_{t_j}$.
Under the parabolic rescaling
\[
 \widehat X_r(y)\coloneqq h_j^{-1/2}X_{t_j+h_j r}(\sqrt{h_j}\,y),\qquad
 \widehat Y_r(y)\coloneqq h_j^{-1/2}Y_{t_j+h_j r}(\sqrt{h_j}\,y),
 \qquad 0\le r\le1,
\]
the driving noise retains unit intensity, the diffusion coefficient
becomes $\sigma_{\eta/\sqrt{h_j}}$ with
$\xi\coloneqq\eta/\sqrt{h_j}\le\eta/\sqrt{\varepsilon}\le\xi_*=K^{-5}$,
and the rescaled initial profiles satisfy
\[
 \widehat M_0=\frac{M_{t_j}}{h_j}=\e^{\Gamma_j}\le z_*,\qquad
 \pair{\widehat Y_0}{\e^{-b_2\,\cdot^2}}=Y_j^*\le R,\qquad
 \frac{\pair{\widehat Z_0}{|\cdot|^2}}{\widehat M_0}=R_j\le R .
\]
Moreover, the terminal mass ratio is
$\widehat A_1=\widehat M_1/\widehat M_0=M_{t_{j-1}}/M_{t_j}$, so
$\Lambda_j=\min\{K,\log\widehat A_1\}$. Applying Lemma~\ref{lem:entropy}
to the rescaled pair $(\widehat X,\widehat Y)$ under the conditional law
given $\F_{t_j}$ therefore yields $\mu_j\ge c_R\log K-C_R\ge4$ almost
surely on $G_{j,M}$. Since
$\bigcup_{M\ge1}G_{j,M}=\{\Gamma_j\le\log z_*,\;Y_j^*+R_j\le R\}$
up to a $\Q$-null set, the Claim follows.\par\medskip

Since $\Lambda_j\le K$ and
$\Q(\Lambda_j<-u\mid\F_{t_j})\le\e^{-u}$ for $u\ge0$, Taylor's formula
gives, for all sufficiently small $\zeta>0$,
\[
 \E_{\Q}\bigl[\exp\{-\zeta(\Lambda_j-\mu_j)\}\mid\F_{t_j}\bigr]
 \le\exp(C_K\zeta^2).
\]
For $1\le i\le k\le N$, successive conditioning
at $t_i,\ldots,t_k$ gives
\[
 \E_{\Q}\!\left[\exp\!\left\{-\zeta\sum_{j=i}^k(\Lambda_j-\mu_j)\right\}
                 \,\middle|\,\F_{t_k}\right]
 \le \exp\!\left(C_K\zeta^2(k-i+1)\right).
\]
Choose $\zeta>0$ sufficiently small that $C_K\zeta\le\vartheta'/2$.
Since $k-i+1\le k$, Markov's inequality gives
\[
 \Q\left(\sum_{j=i}^k(\Lambda_j-\mu_j)<-\vartheta' k-C_2\right)
 \le\exp\bigl(-\zeta(C_2+\vartheta' k/2)\bigr).
\]
For each $k$ there are $k$ choices of $i$. The
probability that any interval violates the lower bound is therefore at most
\[
 \sum_{k=1}^N k\,\e^{-\zeta(C_2+\vartheta'k/2)}
 \le \e^{-\zeta C_2}\sum_{k=1}^{\infty} k\,\e^{-\zeta\vartheta'k/2}.
\]
The series is finite, so we can choose $C_2$ independently of $N$ to make
this probability at most $\delta/3$. On the complementary event,
\begin{equation}\label{eq:segments}
 \sum_{j=i}^k(\Lambda_j-\mu_j)\ge-\vartheta' k-C_2,
 \qquad 1\le i\le k\le N .
\end{equation}

\step{3} We deduce the lower bound \eqref{eq:growth} for all
$s\in[0,1-\varepsilon]$.

Assume that both \eqref{eq:prefix} and \eqref{eq:segments} hold. If
$i<N$ and $\Gamma_i\le\log z_*$, let $k>i$ be the least index with
$\Gamma_k>\log z_*$, or $k=N$ if no such index exists. Then
$\Gamma_k\ge\min\{\log a_-,\log z_*\}$, and along the steps from $k$
down to $i+1$, only the first step can start above $\log z_*$. Because
$\Gamma_{j-1}-\Gamma_j=\log(M_{t_{j-1}}/M_{t_j})-\log2\ge\Lambda_j-\log2$,
telescoping from $k$ down to $i$ gives
\[
 \Gamma_i
 \ge\Gamma_k+\sum_{j=i+1}^k(\Lambda_j-\mu_j)
    +\sum_{j=i+1}^k\mu_j-(k-i)\log2 .
\]
Among $j\in\{i+1,\ldots,k\}$, the initial index $j=k$ has $\mu_k\ge-1$
(losing at most $5$ relative to~$4$), and by \eqref{eq:prefix} at most
$\vartheta(k+1)$ indices $j\le k$ satisfy $Y_j^*+R_j>R$ (each also
satisfying $\mu_j\ge-1$), while every other index has
$\Gamma_j\le\log z_*$ and $Y_j^*+R_j\le R$, hence $\mu_j\ge4$ by the
Claim. Thus $\sum_{j=i+1}^k\mu_j\ge4(k-i)-5-5\vartheta(k+1)$. Combining
this with $\Gamma_k\ge\min\{\log a_-,\log z_*\}$ and \eqref{eq:segments},
and writing $k=(k-i)+i$ (using $5\vartheta+\vartheta'<1<4-\log2$ and
$5\vartheta+\vartheta'<\tfrac13\kappa\log2$), we obtain
\[
 \Gamma_i\ge-C_3+(4-\log2-5\vartheta-\vartheta')(k-i)
         -(5\vartheta+\vartheta')i
       \ge-C_3-\tfrac13(\kappa\log2)i .
\]
Increasing $C_3$ if necessary, this lower bound also holds at $i=N$ and
whenever $\Gamma_i>\log z_*$.

Finally, conditionally on $\F_{t_j}$, let
$\sigma_j\coloneqq t_{j-1}\wedge\inf\{s\ge t_j:M_s\le M_{t_j}\e^{-u}\}$.
Since $M_s/M_{t_j}$ is a nonnegative continuous $\PP$-martingale on
$[t_j,t_{j-1}]$, optional stopping under $\PP$ gives
\[
 \begin{aligned}
 \Q\left(\inf_{s\in[t_j,t_{j-1}]}M_s<M_{t_j}\e^{-u}\,\Big|\,\F_{t_j}\right)
 &\le\E_{\PP}\!\left[\frac{M_{t_{j-1}}}{M_{t_j}}\ind_{\{\sigma_j<t_{j-1}\}}\,\Big|\,\F_{t_j}\right]\\
 &=\E_{\PP}\!\left[\frac{M_{\sigma_j}}{M_{t_j}}\ind_{\{\sigma_j<t_{j-1}\}}\,\Big|\,\F_{t_j}\right]
  \le\e^{-u},\qquad u>0 .
 \end{aligned}
\]
Setting $u=C_4+\tfrac13(\kappa\log2)j$ with $C_4$ large enough that
$\sum_{j\ge1}\e^{-u}\le\delta/3$, on the
intersection of the three good events (of $\Q$-probability at least
$1-\delta$), for every $1\le j\le N$ and $s\in[t_j,t_{j-1}]$ we have
$h_j\le\varepsilon+s\le2h_j\le1$ and
\[
 M_s\ge M_{t_j}\e^{-u}=h_j\e^{\Gamma_j-u}
 \ge\e^{-C_3-C_4}h_j^{1+2\kappa/3}
 \ge\e^{-C_3-C_4}2^{-1-\kappa}(\varepsilon+s)^{1+\kappa},
\]
which gives \eqref{eq:growth}.
\end{proof}

\section{Separation and pathwise nonuniqueness}\label{sec:proof}

We now show that the single-sign separation of
Section~\ref{sec:growth} persists under subsequent perturbations and
passes to a common-noise limit, completing the proof of
Theorem~\ref{thm:main}.

With $\beta\in(2,4-2\ell)$ as in Section~\ref{sec:growth}
(where $\ell\in(1/2,1)$ is given by Lemma~\ref{lem:kernel}),
choose $\theta$ and $\kappa$ such that
\begin{equation}\label{eq:exponents}
 \frac{1}{\beta}<\theta<\frac{1}{2},\qquad
 0<\kappa<\min\{1,\theta\beta-1\}.
\end{equation}
The choice of these parameters is motivated
by two competing requirements. On the one hand, the spatial cutoff radius
$h^\theta$ should be large compared with the diffusive scale $\sqrt{h}$.
On the other hand, the contribution of subsequent perturbations within this
radius, controlled by the packing estimate of Section~\ref{sec:select},
should be small compared with the lower bound for the mass difference
established in Section~\ref{sec:growth}. Our choice ensures that
\[
 \sqrt{h}=o(h^\theta),\qquad h^{\theta\beta}=o(h^{1+\kappa})
\]
as $h\downarrow0$. Let
$X^{1,\varepsilon}$ and $X^{2,\varepsilon}$ be two copies of the process $\widetilde U$
from Section~\ref{sec:growth}, constructed with the same $(W,\mathcal U)$
and independent sequences of fair signs, and denote their sources by
$F^{1,\varepsilon}$ and $F^{2,\varepsilon}$. Set $\mathcal D\coloneqq[1,3]\times[-3,3]$ and
$V^j\coloneqq X^{j,\varepsilon}|_{\mathcal D}\in L^2(\mathcal D)$ for $j=1,2$.

\begin{proposition}\label{prop:separation}
There exists a constant $c_2>0$ such that for all sufficiently small
$\varepsilon$ and all sufficiently small $\eta>0$ depending on $\varepsilon$,
\begin{equation}\label{eq:finite}
 \E\norm{V^1-V^2}_{L^2(\mathcal D)}^2\ge c_2 .
\end{equation}
\end{proposition}

To prove Proposition~\ref{prop:separation}, we first analyze the effect
of flipping a single sign $e_i$. On the event $\mathcal A_i$, condition
on $\mathcal G_i(s_i+\varepsilon)$ and shift $(s_i+\varepsilon,x_i)$ to $(0,0)$. Starting
from the ordered pair $X_0\ge Y_0$ of Lemma~\ref{lem:initial}
(via Remark~\ref{rem:restart}), let
$X,Y$ solve \eqref{eq:regularized} with $\mathfrak b=S=0$, and let
$\widetilde X,\widetilde Y$ continue according to the construction of
Section~\ref{sec:growth}, each with its own selection history. All four
processes are driven by the same future white noise; our estimates are
uniform in the subsequent signs and uniform variables, which may be
fixed independently of this noise.

With $\beta,\theta,\kappa$ as in \eqref{eq:exponents}, define
\[
 M_t\coloneqq\norm{X_t-Y_t}_1,\qquad h(t)\coloneqq \varepsilon+t,\qquad
 r(t)\coloneqq h(t)^\theta,\qquad \omega\coloneqq\theta\beta-1-\kappa>0 .
\]
Choose $\chi\in C_c^\infty(\R)$ with $0\le\chi\le1$, equal to $1$ on
$[-1,1]$ and vanishing outside $[-2,2]$, and set
$\chi_t(y)\coloneqq\chi(y/r(t))$ and
$I_t\coloneqq\{y\in\R:r(t)\le|y|\le2r(t)\}$. Taking $\delta=1/10$ in
Proposition~\ref{prop:growth} and fixing $0<c_\tau<\min\{c_*,a_-\}$, define
the stopping time
\[
 \tau\coloneqq\inf\bigl\{t\in[0,1-\varepsilon]:M_t\le c_\tau h(t)^{1+\kappa}\bigr\},
\]
and set $E_t\coloneqq\{t<\tau\}$. Note that the stopping time
$\tau$ and the event $E_t$ are determined entirely by the unforced pair
$(X,Y)$, and hence do not depend on the subsequent signs or proposal
uniforms once the initial profiles and the driving white noise are fixed.
Write
$\rho_t\coloneqq(X_t-Y_t)/M_t$ on $\{M_t>0\}$ and retain the tilted
measure $\Q$ of Section~\ref{sec:growth}. The following proposition
shows that the parabolic packing bound of
Proposition~\ref{prop:select}(iii) prevents subsequent perturbations
from eroding the multiscale growth established in
Proposition~\ref{prop:growth}.

\begin{proposition}\label{prop:later}
Suppose that \eqref{eq:initial} holds and $\eta/\sqrt{\varepsilon}\le\xi_*$ as in
Proposition~\ref{prop:growth}. Then there exist deterministic constants
$H\in(0,1/3)$ and $C_H>0$, independent of $\varepsilon$, $\eta$, the
selected point $P_i$, the past history $\mathcal G_i(s_i+\varepsilon)$,
and the subsequent signs and uniform variables, such that for all
$\varepsilon<H$ and $H\le t\le2H$,
\begin{equation}\label{eq:response}
 \E\bigl[\ind_{E_t}\pair{\widetilde X_t-\widetilde Y_t}{\chi_t}\bigr]
 \ge \frac{a_-\varepsilon}{2},
 \qquad \PP(E_t)\le C_H \varepsilon .
\end{equation}
\end{proposition}

\begin{proof}
\emph{Step 1.}\enspace\emph{A nonnegative error process and
pathwise bounds on the subsequent sources.}

Let $F^X$ and $F^Y$ be the sources of $\widetilde X$ and $\widetilde Y$.
Let $\widehat X$ and $\widehat Y$ solve \eqref{eq:regularized} with
$\mathfrak b=0$ and prescribed nonnegative sources $(F^X)^+$ and
$(F^Y)^+$, respectively, from the same initial functions $X_0,Y_0$ and
with the same white noise $W$. By
Lemma~\ref{lem:comparison}\ref{item:regular-order}, we have
$\widehat X\ge X\vee\widetilde X$ and $\widehat Y\ge Y\vee\widetilde Y$.
Setting
\[
 D\coloneqq(\widehat X-\widetilde X)+(\widehat Y-Y),\qquad
 S\coloneqq(F^X)^-+(F^Y)^+ ,
\]
we obtain $\widetilde X-\widetilde Y\ge Z-D$ and
\begin{equation}\label{eq:comparison}
 \partial_t D=\tfrac12\partial_{xx}D+k\dot W+S,\qquad
 D_0=0,\qquad D\ge0,\qquad 0\le k\le\sqrt{2D},
\end{equation}
where
$k\coloneqq\sigma_\eta(\widehat X)-\sigma_\eta(\widetilde X)
+\sigma_\eta(\widehat Y)-\sigma_\eta(Y)$, and the final bound follows
from \eqref{eq:sigma}. For every $0\le t\le1-\varepsilon$ and $L\ge1$,
\begin{equation}\label{eq:budget}
 \int_0^{1-\varepsilon}\!\int S_v(y)\,\d y\,\d v\le C,\qquad
 \int_0^t\!\int_{|y|\le Lr(t)}S_v(y)\,\d y\,\d v
                                      \le C_L h(t)^{\theta\beta}.
\end{equation}
Indeed, each selected interval contributes at most $\varepsilon$ by
\eqref{eq:variation}. For the second bound, in the original
(unshifted) coordinates, the region $[0,t]\times[-Lr(t),Lr(t)]$
corresponds to
$[s_i+\varepsilon,s_i+\varepsilon+t]\times[x_i-Lr(t),x_i+Lr(t)]$. Any
later selected point $P_j=(s_j,x_j)$ whose source intersects this region
satisfies $s_j-s_i\le t+\varepsilon=h(t)$ (hence
$\sqrt{s_j-s_i}\le\sqrt{h(t)}\le r(t)$ since $\theta<1/2$ and
$h(t)\le1$) and $|x_j-x_i|\le Lr(t)+2\sqrt{\varepsilon}\le(L+2)r(t)$
(since the local source is supported within $2\sqrt{\varepsilon}$ of $x_j$
and $\sqrt{\varepsilon}\le r(t)$). Thus $d(P_j,P_i)\le(L+2)r(t)$. Since
the two selection histories share the selected point $P_i$, applying the
packing estimate \eqref{eq:packing} to each history separately gives
\[
 \int_0^t\!\int_{|y|\le Lr(t)}(F_v^X(y))^-\,\d y\,\d v
 \le C_{K_0}(L+2)^\beta h(t)^{\theta\beta}
\]
and
\[
 \int_0^t\!\int_{|y|\le Lr(t)}(F_v^Y(y))^+\,\d y\,\d v
 \le C_{K_0}(L+2)^\beta h(t)^{\theta\beta}.
\]
Summing these two bounds yields the second inequality in \eqref{eq:budget}.

Under $\PP$, combining the four mass identities
\eqref{eq:mass} for $\widehat X,\widetilde X,\widehat Y,Y$ gives, for all
$0\le t\le1-\varepsilon$,
\[
 \norm{D_t}_1=\int_0^t\!\int S_v(y)\,\d y\,\d v
              +\int_0^t\!\int k_v(y)\,W(\d v,\d y).
\]
For fixed $\varepsilon,\eta$, the stochastic integrals in \eqref{eq:mass}
are square integrable by Lemma~\ref{lem:comparison}\ref{item:regular-existence}
and the Lipschitz bound on $\sigma_\eta$. Thus $t\mapsto\norm{D_t}_1$ is
finite and continuous. Taking expectations and using \eqref{eq:budget} gives
\[
 \sup_{0\le t\le1-\varepsilon}\E_{\PP}\norm{D_t}_1
 \le \E_{\PP}\int_0^{1-\varepsilon}\!\int S_v(y)\,\d y\,\d v
 \le C .
\]

\step{2}\emph{Estimating the annular mass of the error process
under the size-biased measure $\Q$.}

We show that
\begin{equation}\label{eq:annulus}
 \E_{\Q}\bigl[\ind_{E_t}D_t(I_t)\bigr]\le C_{c_\tau} h(t)^{\theta\beta}.
\end{equation}

Under $\Q$, $W^{\Q}=W-(g/M)\,\d t\,\d x$ is a space-time white noise as
in \eqref{eq:tilt}, so \eqref{eq:comparison} rewrites up to
$(1-\varepsilon)\wedge\tau$ as
\[
 \partial_t D=\tfrac12\partial_{xx}D+k\dot W^{\Q}+S+\frac{kg}{M}.
\]
Since $k^2\le2D$ and $\int g_v(y)^2\,\d y\le M_v$,
the additional drift satisfies the Cauchy--Schwarz bound
\[
 \int \frac{|k_v(y)g_v(y)|}{M_v}\,\d y
 \le\sqrt{2\norm{D_v}_1/M_v}.
\]
Stop at
$\tau_n\coloneqq\tau\wedge\inf\{v\ge0:\norm{D_v}_1\ge n\}$ and put
$d_n\coloneqq\sup_{t\le1-\varepsilon}\E_{\Q}\norm{D_{t\wedge\tau_n}}_1$. On
$\{v\le\tau_n\}$, we have $\norm{D_v}_1\le n$,
$\int k_v^2\,\d y\le2\norm{D_v}_1\le2n$, and $M_v\ge c_\tau h(v)^{1+\kappa}$, so the
drift mass is integrable on $[0,(1-\varepsilon)\wedge\tau_n]$ since
$\kappa<1$. Testing against smooth spatial cutoffs
$\chi(\cdot/R)\uparrow1$ up to $t\wedge\tau_n$ (as in
Lemma~\ref{lem:mass}\ref{item:mass-balance}; the heat-cutoff error is at most $CnR^{-2}\to0$)
therefore gives the total-mass identity
\[
 \norm{D_{t\wedge\tau_n}}_1
 =\int_0^{t\wedge\tau_n}\!\int
  \left(S_v(y)+\frac{k_v(y)g_v(y)}{M_v}\right)\d y\,\d v
  +\int_0^{t\wedge\tau_n}\!\int k_v(y)\,W^{\Q}(\d v,\d y).
\]
Since the stopped stochastic integral has quadratic variation rate at
most $2n$, it is a mean-zero $\Q$-martingale. Taking expectations under
$\Q$ and using \eqref{eq:budget}, Jensen's inequality, and
$M_v\ge c_\tau h(v)^{1+\kappa}$ on $\{v<\tau\}$ yields
\[
 d_n\le C+C_{c_\tau}\sqrt{d_n}\int_0^{1-\varepsilon}h(v)^{-(1+\kappa)/2}\,\d v
      \le C+C'_{c_\tau}\sqrt{d_n},
\]
since $\kappa<1$. Step~1 and
$\Q\ll\PP$ on $\F_{1-\varepsilon}$ give
$\sup_{v\le1-\varepsilon}\norm{D_v}_1<\infty$ $\Q$-almost surely. Hence
$t\wedge\tau_n=t\wedge\tau$ for all sufficiently large $n$.
Fatou's lemma as $n\to\infty$ yields
$\sup_{t\le1-\varepsilon}\E_{\Q}\norm{D_{t\wedge\tau}}_1\le C_{c_\tau}$, ensuring that
the stopped stochastic integrals against bounded test functions are
square integrable.

Choose $\varphi_t\in C_c^\infty(\R)$ with $0\le\varphi_t\le1$,
$\varphi_t=1$ on $I_t$, and
$\operatorname{supp}\varphi_t\subset\{3r(t)/4\le|y|\le3r(t)\}$, and set
$\psi_{t,v}\coloneqq P_{t-v}\varphi_t$ for $0\le v\le t$. Testing
\eqref{eq:comparison} under $\Q$ against $\psi_{t,v}$ up to
$t\wedge\tau$ and discarding the nonnegative terminal term on
$\{\tau\le t\}$ yields
\[
 \E_{\Q}\bigl[\ind_{E_t}D_t(I_t)\bigr]
 \le\E_{\Q}\int_0^{t\wedge\tau}\pair{S_v}{\psi_{t,v}}\,\d v
   +\E_{\Q}\int_0^{t\wedge\tau}\!\int\psi_{t,v}(y)\frac{k_vg_v}{M_v}\,\d y\,\d v .
\]
For $S_v$ on $\{|y|\le4r(t)\}$, \eqref{eq:budget} gives a contribution
at most $Ch(t)^{\theta\beta}$. Whenever $|y|>4r(t)$ or
$|y|\le r(t)/2$, we have
$\mathrm{dist}(y,\operatorname{supp}\varphi_t)\ge r(t)/4$, so
$\psi_{t,v}(y)\le C\e^{-c'r(t)^2/h(t)}$. Combining this bound with
\eqref{eq:budget} for $S_v$ on $\{|y|>4r(t)\}$ and with the total mass
estimate for $k_vg_v/M_v$ on $\{|y|\le r(t)/2\}$ yields an error of
order $C_{c_\tau}\e^{-c'r(t)^2/h(t)}$. On the remaining region
$|y|>r(t)/2$, for $v\le t$, using
$k_v^2\le2D_v$ and $g_v^2\le Z_v=M_v\rho_v$, Cauchy--Schwarz in space
followed by Cauchy--Schwarz under $\Q$ (with
$M_v\ge c_\tau h(v)^{1+\kappa}$ on $E_v$ and
$\E_{\Q}\norm{D_{v\wedge\tau}}_1\le C_{c_\tau}$) yields
\[
 \begin{aligned}
 \E_{\Q}\left[\ind_{E_v}\int_{|y|>r(t)/2}\frac{k_vg_v}{M_v}\,\d y\right]
 &\le\E_{\Q}\left[\ind_{E_v}\left(\frac{2\norm{D_v}_1}{M_v}\right)^{1/2}
      \rho_v\bigl(\{y:|y|>r(t)/2\}\bigr)^{1/2}\right]\\
 &\le C_{c_\tau} h(v)^{-(1+\kappa)/2}
     \bigl(\E_{\Q}\rho_v\bigl(\{y:|y|>r(t)/2\}\bigr)\bigr)^{1/2}.
 \end{aligned}
\]
Moreover, since $\E_{\Q}\rho_v=\rho_0 P_v$, splitting the initial
variable at $|z|=r(t)/4$ and using Markov's inequality with
$\pair{\rho_0}{\e^{b_3\,\cdot^2/\varepsilon}}\le a_+/a_-$ (together with
$\varepsilon\le h(t)$ and $v\le t<h(t)$) gives
\[
 \begin{aligned}
 (\rho_0 P_v)\bigl(\{y:|y|>r(t)/2\}\bigr)
 &\le\rho_0\bigl(\{z:|z|>r(t)/4\}\bigr)
    +\sup_{|z|\le r(t)/4}\int_{|y-z|>r(t)/4}p_v(y-z)\,\d y\\
 &\le C\e^{-c'r(t)^2/h(t)},
 \end{aligned}
\]
and hence
\[
 \E_{\Q}\left[\ind_{E_v}\int_{|y|>r(t)/2}\frac{k_vg_v}{M_v}\,\d y\right]
 \le C'_{c_\tau} h(v)^{-(1+\kappa)/2}\e^{-c'r(t)^2/h(t)} .
\]
Since $\kappa<1$ and $2\theta<1$ (so $r(t)^2/h(t)=h(t)^{2\theta-1}$),
integrating over $v\in[0,t]$ gives \eqref{eq:annulus}.

\step{3}\emph{Returning to the original measure $\PP$ and
controlling the interior error.}

Under $\PP$, test \eqref{eq:comparison} against $\chi_v$ up to
$t\wedge\tau$. Since
$\partial_v\chi_v(y)=-\theta h(v)^{-1}(y/r(v))\chi'(y/r(v))$ and
$\partial_{xx}\chi_v(y)=r(v)^{-2}\chi''(y/r(v))$, both derivatives are
supported on $I_v$, and because $\theta<1/2$ and $h(v)\le1$ we have
$r(v)^{-2}=h(v)^{-2\theta}\le h(v)^{-1}$, hence
$|(\partial_v+\tfrac12\partial_{xx})\chi_v|\le C h(v)^{-1}\ind_{I_v}$.
By Step~1 and $k^2\le2D$,
the stopped stochastic integral has mean zero.
Since $\d\Q|_{\F_v}=(M_v/M_0)\,\d\PP|_{\F_v}$ with
$M_v>0$ on $E_v$, every nonnegative $\F_v$-measurable random variable
$H_v$ satisfies the inverse change-of-measure identity
\[
 \frac{1}{M_0}\E_{\PP}[\ind_{E_v}H_v]=\E_{\Q}[\ind_{E_v}H_v/M_v].
\]
Applying this identity at each time $v\in[0,t]$ gives
\[
 \begin{aligned}
 \frac{\E[\ind_{E_t}\pair{D_t}{\chi_t}]}{M_0}
 &\le \frac1{M_0}\E\int_0^t\ind_{E_v}
      \bigl\{\pair{S_v}{\chi_v}+Ch(v)^{-1}D_v(I_v)\bigr\}\,\d v\\
 &=\E_{\Q}\int_0^t\frac{\ind_{E_v}}{M_v}
      \bigl\{\pair{S_v}{\chi_v}+Ch(v)^{-1}D_v(I_v)\bigr\}\,\d v .
 \end{aligned}
\]
For $a=2^{-j}h(t)\ge \varepsilon$ the slice $a/2<h(v)\le a$ lies before
$u=a-\varepsilon$, and the support of $\chi_v$ is contained in
$[-2r(u),2r(u)]$. The budget \eqref{eq:budget} at time $u$ therefore
bounds the integrated source on that slice by $Ca^{\theta\beta}$.
On it, before $\tau$, $1/M_v\le c_\tau^{-1}(a/2)^{-1-\kappa}$. Applying
\eqref{eq:annulus} to the second term and summing over
$a_j\coloneqq2^{-j}h(t)$ gives
\begin{equation}\label{eq:inside}
 \frac{\E[\ind_{E_t}\pair{D_t}{\chi_t}]}{M_0}
 \le C_{c_\tau}\sum_{j\ge0} a_j^{\theta\beta-1-\kappa}
       +C_{c_\tau}\int_0^t h(v)^{\theta\beta-2-\kappa}\,\d v
 \le C'_{c_\tau} h(t)^\omega .
\end{equation}
Since $\chi_t=1$ on $[-r(t),r(t)]$, \eqref{eq:tilt} and
\eqref{eq:growth} (with $c_\tau<c_*$ and $\delta=1/10$) give
\[
 1-\E_{\Q}\bigl[\ind_{E_t}\pair{\rho_t}{\chi_t}\bigr]
 \le \Q(E_t^c)+(\rho_0 P_t)\bigl(\{y:|y|>r(t)\}\bigr)
 \le \frac{1}{10}+C\e^{-c'h(t)^{2\theta-1}},
\]
where the tail bound on $\rho_0 P_t$ follows from
$\pair{\rho_0}{\e^{b_3\,\cdot^2/\varepsilon}}\le a_+/a_-$ and the Gaussian tail
of $p_t$. Combining this with $\widetilde X-\widetilde Y\ge Z-D$ and
\eqref{eq:inside}, we obtain
\[
 \begin{aligned}
 \E\bigl[\ind_{E_t}\pair{\widetilde X_t-\widetilde Y_t}{\chi_t}\bigr]
 &\ge M_0\E_{\Q}[\ind_{E_t}\pair{\rho_t}{\chi_t}]-\E[\ind_{E_t}\pair{D_t}{\chi_t}]\\
 &\ge M_0\bigl(1-\tfrac{1}{10}-C\e^{-c'h(t)^{2\theta-1}}-C'_{c_\tau} h(t)^\omega\bigr).
 \end{aligned}
\]
Since $h(t)=\varepsilon+t\le3H$ for $\varepsilon<H\le t\le2H$,
$2\theta<1$, and $\omega>0$, choosing $H\in(0,1/3)$ sufficiently small
(depending only on the universal constants above) yields the first
inequality in \eqref{eq:response} for all $\varepsilon<H\le t\le2H$. Finally, Markov's
inequality gives
$\PP(E_t)\le\E M_t/(c_\tau H^{1+\kappa})\le a_+\varepsilon/(c_\tau H^{1+\kappa})=C_H \varepsilon$.
\end{proof}

\begin{proof}[Proof of Proposition~\ref{prop:separation}]
Set $V\coloneqq\widetilde U|_{\mathcal D}$,
$\mathcal H\coloneqq\sigma(W,\mathcal U)$, and
$\mathcal H_i\coloneqq\mathcal H\vee\sigma(e_1,\ldots,e_i)$ with
$\mathcal H_0\coloneqq\mathcal H$. Denote by $V^{i,\pm}$ the field
obtained by fixing $e_i=\pm1$. With conditional expectations
taking values in $L^2(\mathcal D)$, put
\[
 \Delta_i\coloneqq\E[V^{i,+}-V^{i,-}\mid\mathcal H_{i-1}],\qquad
 \E[V\mid\mathcal H_i]-\E[V\mid\mathcal H_{i-1}]=\tfrac12 e_i\Delta_i .
\]
Let $m\coloneqq(4\varepsilon)^{-1}$ and write
$V^{i,\pm,\mathbf a}$ for $V^{i,\pm}$ with the remaining signs
$(e_{i+1},\ldots,e_m)$ fixed at $\mathbf a$. Given $\mathcal H_{i-1}$,
these signs are independent and fair, so $\Delta_i$ has the representative
\[
 \Delta_i(s,y)=2^{-(m-i)}
 \sum_{\mathbf a\in\{-1,1\}^{m-i}}
 \bigl(V^{i,+,\mathbf a}_s(y)-V^{i,-,\mathbf a}_s(y)\bigr),
 \qquad (s,y)\in\mathcal D .
\]
This finite sum of continuous fields defines $(\Delta_i)_s$ at every
$s\in[1,3]$.
Because $V^1$ and $V^2$ are conditionally independent and identically
distributed given $\mathcal H$, mean-square orthogonality of martingale differences
gives
\begin{equation}\label{eq:orthogonal}
 \E\norm{V^1-V^2}_{L^2(\mathcal D)}^2
  =2\E\norm{V-\E[V\mid\mathcal H]}_{L^2(\mathcal D)}^2
  =\tfrac12\sum_i\E\norm{\Delta_i}_{L^2(\mathcal D)}^2 .
\end{equation}

On $\mathcal A_i$, let $B_i$ denote the good initial event
\eqref{eq:initial} at time $s_i+\varepsilon$, and let $\tau_i$ and
$E_{i,t}\coloneqq\{t<\tau_i\}$ denote the stopping time and event of
Proposition~\ref{prop:later} associated with the unperturbed pair
$(X,Y)$ started from $(s_i+\varepsilon,x_i)$. For $H\le t\le2H$, define
\[
 G_{i,t}(y)\coloneqq\ind_{\mathcal A_i}\ind_{B_i}\ind_{E_{i,t}}\chi_t(y-x_i),
\]
setting $G_{i,t}\coloneqq0$ off $\mathcal A_i$.
Recall that $\mathcal H_{i-1}$ contains the
entire white noise $W$, the shared proposal uniforms $\mathcal U$, and the
signs $e_1,\ldots,e_{i-1}$. Both endpoint profiles $X_0$ and $Y_0$ are
obtained by fixing the $i$th sign to $+1$ and $-1$, respectively. The
unforced pair $(X,Y)$ is then uniquely determined by these profiles and the
shared white noise. Consequently, $\mathcal A_i$, $B_i$, $E_{i,t}$, and
$G_{i,t}$ are all $\mathcal H_{i-1}$-measurable. Moreover, since
$x_i\in[-1,1]$ and $2r(t)=2(\varepsilon+t)^\theta\le2$, the function
$G_{i,t}$ is supported in $[-3,3]$. By
Lemma~\ref{lem:initial}, $\PP(B_i\mid\mathcal G_i(s_i))\ge p_0$ on
$\mathcal A_i$. Because $G_{i,t}$ is
$\mathcal H_{i-1}$-measurable and bounded, pulling it inside the
conditional expectation given $\mathcal H_{i-1}$ (which averages over the
subsequent signs $(e_k)_{k>i}$) gives, for
$l_i(t)\coloneqq s_i+\varepsilon+t\in[1,3]$,
\[
 \begin{aligned}
 \E\pair{G_{i,t}}{(\Delta_i)_{l_i(t)}}
 &=\E\pair{G_{i,t}}{\E\bigl[(V^{i,+}-V^{i,-})_{l_i(t)}\mid\mathcal H_{i-1}\bigr]}\\
 &=\E\pair{G_{i,t}}{(V^{i,+}-V^{i,-})_{l_i(t)}}.
 \end{aligned}
\]
Applying \eqref{eq:response} conditionally on $\mathcal G_i(s_i+\varepsilon)$
on $\mathcal A_i\cap B_i$ (for each fixed realization of the subsequent
signs) and taking expectations therefore yields
\[
 \E\pair{G_{i,t}}{(\Delta_i)_{l_i(t)}}\ge c\varepsilon\PP(\mathcal A_i),
 \qquad
 \E\norm{G_{i,t}}_2^2\le 4C_H\varepsilon\PP(\mathcal A_i),
\]
where the second bound uses $\norm{\chi_t}_2^2\le 4r(t)\le 4$.
By Cauchy--Schwarz, whenever $\PP(\mathcal A_i)>0$,
\begin{equation}\label{eq:one-sign}
 \E\norm{\Delta_i}_{L^2(\mathcal D)}^2
 \ge\int_H^{2H}\frac{(c\varepsilon\PP(\mathcal A_i))^2}{4C_H\varepsilon\PP(\mathcal A_i)}\,\d t
 \ge c'_H \varepsilon\PP(\mathcal A_i),
\end{equation}
and the inequality holds trivially when $\PP(\mathcal A_i)=0$.
Combining \eqref{eq:orthogonal}, \eqref{eq:one-sign},
Lemma~\ref{lem:law} and \eqref{eq:frequency} proves \eqref{eq:finite}.
\end{proof}

For $\varphi\in C_c^\infty(\R)$ and $j=1,2$, set
$R^{j,\varepsilon}_t(\varphi)\coloneqq\int_0^t \pair{F^{j,\varepsilon}_v}{\varphi}\,\d v$.

\begin{lemma}\label{lem:vanish}
For every $\varphi\in C_c^\infty(\R)$, there exists a constant
$C_\varphi<\infty$ independent of $\varepsilon$ and $\eta$ such that,
for $j=1,2$,
\begin{equation}\label{eq:vanish}
 \E\sup_{t\ge0}\bigl|R_t^{j,\varepsilon}(\varphi)\bigr|^2
 \le C_\varphi \varepsilon .
\end{equation}
\end{lemma}

\begin{proof}
Let $\mathcal G_i^*$ be the $\sigma$-field generated by $\mathcal U$,
$W|_{[0,s_i]\times\R}$, and the signs with index strictly less than $i$
in both copies. Fix $j\in\{1,2\}$ and denote by $e_i^j$ the $i$th sign of
$X^{j,\varepsilon}$. Under the unperturbed conditional law $\bar\PP$ (with expectation $\bar\E$) of
Lemma~\ref{lem:law} Step~2, on the selection event of
$X^{j,\varepsilon}$ at $s_i$ the Girsanov density \eqref{eq:density}
cancels the denominator in \eqref{eq:noise} on $\{v\le\bar\nu\}$,
giving
\[
 \E\bigl[R^{j,\varepsilon}_{s_i+\varepsilon}(\varphi)
         -R^{j,\varepsilon}_{s_i}(\varphi)\mid\mathcal G_i^*,\,e_i^j=e\bigr]
 =e\,\frac{\lambda_*}{\sqrt{\varepsilon}}\,\bar\E\left[
   \int_{s_i}^{\bar\nu}\!\int w_\varepsilon(y)\varphi(y)
   \sigma_\eta(\bar U_v(y))\,\d y\,\d v\right]
\]
for $e=\pm1$. Since $e_i^j$ and the white noise
after time $s_i$ are independent of $\mathcal G_i^*$ and $\E e_i^j=0$,
while $F^{j,\varepsilon}=0$ off the selection event of $X^{j,\varepsilon}$
at~$s_i$, averaging over $e_i^j=\pm1$ yields
\[
 \E\bigl[R^{j,\varepsilon}_{s_i+\varepsilon}(\varphi)
         -R^{j,\varepsilon}_{s_i}(\varphi)\mid\mathcal G_i^*\bigr]=0 .
\]
Because $s_i+\varepsilon<s_{i+1}$, the increments
$\xi_i\coloneqq R^{j,\varepsilon}_{s_i+\varepsilon}(\varphi)-R^{j,\varepsilon}_{s_i}(\varphi)$
($1\le i\le(4\varepsilon)^{-1}$) form a martingale difference sequence
with respect to $(\mathcal G_{i+1}^*)_i$, and
$|\xi_i|\le\varepsilon\norm\varphi_\infty$ almost surely by
\eqref{eq:variation}. Since $F^{j,\varepsilon}$ vanishes outside
$\bigcup_i[s_i,s_i+\varepsilon]$ and
$|R_t^{j,\varepsilon}(\varphi)-R_{s_i}^{j,\varepsilon}(\varphi)|\le\varepsilon\norm\varphi_\infty$
for $t\in[s_i,s_i+\varepsilon]$, Doob's maximal inequality yields
\[
 \E\sup_{t\ge0}\bigl|R_t^{j,\varepsilon}(\varphi)\bigr|^2
 \le 2\E\max_{1\le k\le(4\varepsilon)^{-1}}
       \left|\sum_{i=1}^k\xi_i\right|^2
     +2\varepsilon^2\norm\varphi_\infty^2
 \le 8\sum_{i=1}^{(4\varepsilon)^{-1}}\E\xi_i^2
     +2\varepsilon^2\norm\varphi_\infty^2
 \le 4\varepsilon\norm\varphi_\infty^2,
\]
which proves \eqref{eq:vanish}.
\end{proof}

Next, let $(e_l^*)_{l\ge1}$ be a real orthonormal basis of $L^2(\R)$,
and encode $W$ via the
independent Brownian motions
\[
 B_l(t)\coloneqq\int_0^t\!\int e_l^*(y)\,W(\d s,\d y),\qquad l\ge1 .
\]

\begin{lemma}\label{lem:limit}
Let $\varepsilon=2^{-N}\downarrow0$ and $\eta=\eta_\varepsilon\to0$. The laws of
$(X^{1,\varepsilon},X^{2,\varepsilon},(B_l)_{l\ge1})$ are tight in
$C(\R_+;\tem)^2\times C(\R_+;\R)^{\mathbb N}$. Moreover, for every
subsequential limit $(u^1,u^2,(B_l)_{l\ge1})$, the processes $u^1$ and
$u^2$ are solutions of \eqref{eq:spde} in the sense of
Definition~\ref{def:solution}, driven by the same space-time white
noise $W$ determined by $(B_l)_{l\ge1}$ in the joint filtration.
Each $u^j$ has the law of $U$ and hence satisfies the moment
bounds of Lemma~\ref{lem:regular}\ref{item:regular-moments}.
\end{lemma}

\begin{proof}
\emph{Step 1.}\enspace We check joint tightness and record the pre-limit
martingale identities.

By Lemmas~\ref{lem:regular}\ref{item:regular-limit} and~\ref{lem:law}, the marginal laws of
$X^{1,\varepsilon}$ and $X^{2,\varepsilon}$ coincide with the law of
$U^{\eta_\varepsilon}$ and are therefore tight in $C(\R_+;\tem)$, while
the Brownian coordinates $(B_l)_{l\ge1}$ have a fixed law on
$C(\R_+;\R)^{\mathbb N}$. Joint tightness follows immediately.

Fix $\varphi\in C_c^\infty(\R)$ and $j\in\{1,2\}$, and set
\[
 L_t^{j,\varepsilon}(\varphi)\coloneqq \pair{X_t^{j,\varepsilon}}{\varphi}-\pair{u_0}{\varphi}
 -\tfrac12\int_0^t \pair{X_s^{j,\varepsilon}}{\varphi''}\,\d s,\qquad
 N_t^{j,\varepsilon}(\varphi)\coloneqq L_t^{j,\varepsilon}(\varphi)
 -R_t^{j,\varepsilon}(\varphi).
\]
For fixed $t$, $L_t^{j,\varepsilon}(\varphi)$ is a continuous
functional of the field path up to $t$, and $R_t^{j,\varepsilon}(\varphi)$
is the accumulated source term.
Integrating the mild equation for $X^{j,\varepsilon}$ against $\varphi$
via stochastic Fubini identifies $N_t^{j,\varepsilon}(\varphi)$ with the
stochastic integral
$\int_0^t\!\int\varphi(y)\sigma_{\eta_\varepsilon}(X_s^{j,\varepsilon}(y))\,W(\d s,\d y)$.
Consequently, for all $l,k\ge1$, the five processes
\[
 \begin{gathered}
  N_t^{j,\varepsilon}(\varphi),\qquad B_l(t),\qquad
  B_l(t)B_k(t)-\ind_{\{l=k\}}t,\\
  \bigl(N_t^{j,\varepsilon}(\varphi)\bigr)^2
   -\int_0^t\norm{\varphi\sigma_{\eta_\varepsilon}(X_s^{j,\varepsilon})}_2^2\,\d s,
  \qquad
  N_t^{j,\varepsilon}(\varphi)B_l(t)
   -\int_0^t\pair{\varphi\sigma_{\eta_\varepsilon}(X_s^{j,\varepsilon})}{e_l^*}\,\d s
 \end{gathered}
\]
are continuous square-integrable martingales on every finite time
horizon.

\step{2} We pass the martingale identities to the limit filtration.

Let $(u^1,u^2,(B_l)_{l\ge1})$ be any subsequential limit in law. By
Lemmas~\ref{lem:regular}\ref{item:regular-limit}--\ref{item:regular-moments} and~\ref{lem:law}, each $u^j$ has the law of
$U$, so it is nonnegative with paths in $C(\R_+;\tem)$ almost surely and
satisfies the stated moment bounds. Set
\[
 N^j_t(\varphi)\coloneqq \pair{u_t^j}{\varphi}-\pair{u_0}{\varphi}
 -\tfrac12\int_0^t \pair{u_s^j}{\varphi''}\,\d s .
\]
Fix $0\le s<t$ and test the increments over $[s,t]$ of the five
pre-limit martingales above against a bounded continuous cylinder
function of the joint paths on $[0,s]$. Replacing
$N_r^{j,\varepsilon}(\varphi)$ by the continuous path functional
$L_r^{j,\varepsilon}(\varphi)$ ($r\in\{s,t\}$) and replacing
$\sigma_{\eta_\varepsilon}(X_v^{j,\varepsilon})$ by
$\sqrt{X_v^{j,\varepsilon}}$ in the compensators produces errors tending
to zero: indeed, by \eqref{eq:vanish}, \eqref{eq:sigma}, and
Cauchy--Schwarz,
\begin{gather*}
 \E\bigl|\bigl(N_r^{j,\varepsilon}(\varphi)\bigr)^2
         -\bigl(L_r^{j,\varepsilon}(\varphi)\bigr)^2\bigr|
 \le \norm{R_r^{j,\varepsilon}(\varphi)}_{L^2(\PP)}
      \bigl(2\norm{L_r^{j,\varepsilon}(\varphi)}_{L^2(\PP)}
            +\norm{R_r^{j,\varepsilon}(\varphi)}_{L^2(\PP)}\bigr)
 \longrightarrow0,\\
 \E\int_0^t\bigl|\norm{\varphi\sigma_{\eta_\varepsilon}(X_v^{j,\varepsilon})}_2^2
                -\norm{\varphi\sqrt{X_v^{j,\varepsilon}}}_2^2\bigr|\,\d v
 \le 2\sqrt{\eta_\varepsilon}\int_0^t
      \E\pair{\sqrt{X_v^{j,\varepsilon}}}{\varphi^2}\,\d v
 \longrightarrow0,
\end{gather*}
with
$\E\bigl|N_r^{j,\varepsilon}(\varphi)B_l(r)-L_r^{j,\varepsilon}(\varphi)B_l(r)\bigr|
\le\norm{R_r^{j,\varepsilon}(\varphi)}_{L^2(\PP)}\sqrt r\to0$ likewise.
Similarly, using
$0\le\sqrt z-\sigma_{\eta_\varepsilon}(z)\le\sqrt{\eta_\varepsilon}$
and $\norm{e_l^*}_2=1$, we obtain
\[
 \E\int_0^t\bigl|\pair{\varphi\bigl(\sigma_{\eta_\varepsilon}(X_v^{j,\varepsilon})
  -\sqrt{X_v^{j,\varepsilon}}\bigr)}{e_l^*}\bigr|\,\d v
 \le t\sqrt{\eta_\varepsilon}\norm{\varphi}_2\longrightarrow0 .
\]
Since $\varphi$ is compactly supported and $e_l^*\in L^2(\R)$, the functional
\[
 v\longmapsto\int_0^t\pair{\varphi\sqrt{v_s}}{e_l^*}\,\d s
\]
is continuous on $C(\R_+;\tem^+)$. By the uniform higher-moment
bounds of Lemma~\ref{lem:regular}\ref{item:regular-moments}, the functionals
$L_r^{j,\varepsilon}(\varphi)$, $(L_r^{j,\varepsilon}(\varphi))^2$,
$L_r^{j,\varepsilon}(\varphi)B_l(r)$, $B_l(r)B_k(r)$, and
the limiting compensators are uniformly integrable. Weak convergence and
a monotone class argument therefore show that in the raw joint
filtration
$\mathcal G_t^0\coloneqq\sigma(u_r^1,u_r^2,B_l(r):0\le r\le t,\,l\ge1)$,
the five processes
\[
 \begin{gathered}
  N_t^j(\varphi),\qquad B_l(t),\qquad
  B_l(t)B_k(t)-\ind_{\{l=k\}}t,\\
  \bigl(N_t^j(\varphi)\bigr)^2
   -\int_0^t\norm{\varphi\sqrt{u_v^j}}_2^2\,\d v,\qquad
  N_t^j(\varphi)B_l(t)
   -\int_0^t\pair{\varphi\sqrt{u_v^j}}{e_l^*}\,\d v
 \end{gathered}
\]
are continuous martingales; by $L^1(\PP)$ continuity along rational
times $s_n\downarrow s$, the same holds in the usual augmentation
$(\F_t)_{t\ge0}$ of $(\mathcal G_t^0)_{t\ge0}$.

\step{3} We identify the common driving white noise.

By L\'evy's characterization, $(B_l)_{l\ge1}$ are independent
$(\F_t)$-Brownian motions, defining a space-time Gaussian white noise
$W$ with intensity $\d t\,\d x$ relative to $(\F_t)_{t\ge0}$. Moreover,
the quadratic and cross variations read
\[
 \d[N^j(\varphi)]_t=\norm{\varphi\sqrt{u_t^j}}_2^2\,\d t,\qquad
 \d[N^j(\varphi),B_l]_t=\pair{\varphi\sqrt{u_t^j}}{e_l^*}\,\d t .
\]
By Parseval's identity,
\[
 \E\left|N^j_t(\varphi)-\sum_{l=1}^{n}\int_0^t
       \pair{\varphi\sqrt{u_s^j}}{e_l^*}\,\d B_l(s)\right|^2
 =\E\int_0^t\sum_{l>n}\bigl|\pair{\varphi\sqrt{u_s^j}}{e_l^*}\bigr|^2\,\d s
 \longrightarrow0
\]
as $n\to\infty$. Since both $N^j(\varphi)$ and
$\int_0^\cdot\!\int_\R\varphi(x)\sqrt{u_s^j(x)}\,W(\d s,\d x)$ are
continuous $(\F_t)$-martingales, they are indistinguishable. Thus
\eqref{eq:weak} holds almost surely for all $t\ge0$, and both $u^1$ and
$u^2$ are solutions of \eqref{eq:spde} in the sense of
Definition~\ref{def:solution}, driven by the same white noise $W$.
\end{proof}

\begin{proof}[Proof of Theorem~\ref{thm:main}]
Take the fixed initial function $u_0(x)=(1-|x|)^+$ from the statement.
For each sufficiently small $\varepsilon=2^{-N}$, choose
$0<\eta_\varepsilon\le\varepsilon$ small enough that
Proposition~\ref{prop:separation} applies, and let
$(u^1,u^2,(B_l)_{l\ge1})$ be a subsequential limit in law given by
Lemma~\ref{lem:limit}. By the uniform fourth-moment bound in
Lemmas~\ref{lem:regular}\ref{item:regular-moments} and~\ref{lem:law},
\[
 \E\norm{V^1-V^2}_{L^2(\mathcal D)}^4
 \le |\mathcal D|\,\E\int_{\mathcal D}
     \bigl|X^{1,\varepsilon}_t(x)-X^{2,\varepsilon}_t(x)\bigr|^4\,\d x\,\d t
 \le C,
\]
so the family $\norm{V^1-V^2}_{L^2(\mathcal D)}^2$ is uniformly integrable.
Since restriction to $\mathcal D$ is continuous from $C(\R_+;\tem)$ into
$L^2(\mathcal D)$, passing along this subsequence gives
\[
 \E\norm{u^1-u^2}_{L^2(\mathcal D)}^2
 =\lim_{\varepsilon\downarrow0}\E\norm{V^1-V^2}_{L^2(\mathcal D)}^2\ge c_2>0 .
\]
This establishes \eqref{eq:main} and completes the proof of
Theorem~\ref{thm:main}.
\end{proof}

\section*{Acknowledgements}
The authors used OpenAI's GPT LLMs (Sol 6.2 and Astra 6.2) for
mathematical exploration and derivations, and to generate a Lean
formalization of the main result. The resulting Lean code is available at
\url{https://github.com/zhenyao-sun/SBM-Nonuniqueness-Lean}. The authors
have checked and revised the arguments and take responsibility for the
final manuscript.

Pei-Sen Li acknowledges support from the National Natural Science
Foundation of China (Grant Nos.~12271029 and 12671166). Zhenyao Sun
acknowledges support from the National Key R\&D Program of China (Grant
No.~2023YFA1010102) and the National Natural Science Foundation of China
(Grant Nos.~12301173 and 12671171).

\Needspace{30\baselineskip}

\end{document}